\documentclass[11pt]{article}

\usepackage{silence}
\usepackage[left=1in,top=1in,right=1in,bottom=1in,head=.1in]{geometry}

\usepackage{mystyle}
\usepackage{tikz}
\usetikzlibrary{arrows.meta}
\usepackage[most]{tcolorbox}

\renewcommand{\bm}[1]{#1}

\renewcommand{\mathbf}[1]{#1}

\newcommand{\eff}{\mathrm{eff}}

\newcommand{\pow}{\text{poly}}
\newcommand{\gau}{\text{Gaussian}}
\newcommand{\fin}{\text{finite}}
\newcommand{\str}{\text{latent}}
\newcommand{\per}{\text{noise}}

\newcommand{\spec}{\mathrm{spec}}

\newcommand{\KL}{\operatorname{KL}}

\usepackage{tocbibind}
\usepackage{microtype}
\usepackage{titletoc}
\usepackage{placeins}
\usepackage{float}

\newcommand{\titletext}[1][\space]{High-Dimensional Prediction with Covariate Measurement Error:#1Minimax Rates and Spectral Instance Optimality}

\title{\titletext[\\]}

\author{
    Hien Dang\thanks{Department of Statistics and Data Sciences, University of Texas, Austin, TX 78712, USA.}\\
    {\footnotesize\href{mailto:hiendang@utexas.edu}{\texttt{hiendang@utexas.edu}}}
    \and
    Pratik Patil\footnotemark[2]\\
    {\footnotesize\href{mailto:pratikpatil@utexas.edu}{\texttt{pratikpatil@utexas.edu}}}
    \and
    Alessandro Rinaldo\footnotemark[2]\\
    {\footnotesize\href{mailto:alessandrorinaldo@utexas.edu}{\texttt{alessandrorinaldo@austin.utexas.edu}}}
}

\date{\vspace{-15pt}}

\begin{document}
\maketitle

\begin{abstract}
We study prediction in high-dimensional Gaussian linear regression when the covariates are measured with additive noise whose per-coordinate variance vanishes as both the sample size and covariate dimension grow. Motivated by the practice of averaging repeated measurements to improve covariate precision, we ask how quickly the measurement error variance must decrease with the sample size to yield the same learning rate in the absence of any measurement error. Specifically, we consider the proportional regime in which the observed feature covariance is of the form $\Sigma_n = D_n + c_n I_p$, where $c_n \to 0$ as $n, p \to \infty$ and the latent covariance $D_n$ has an unrestricted, unknown eigenbasis and exhibits various eigenvalue-decay profiles, including polynomial decay, exponential decay, and finite rank spectra. The latent signal $\theta$ generating the response is assumed to satisfy a source condition with smoothness parameter $\nu \ge 1$, analogous to the smoothness conditions in nonparametric regression and statistical inverse problems. We derive sharp minimax rates for learning the Bayes predictor from noisy covariates that reveal how measurement error impacts the classical learning rates in the error-free setting through the additional cost of learning unknown population eigendirections. We show that a thresholded iterated Tikhonov estimator with sufficiently high qualification is minimax optimal. Beyond minimax optimality, we consider a fixed covariance--signal sequence satisfying a two-sided source condition and study optimal rates over the class of all deterministic spectral shrinkage estimators. For every such instance, the same estimator attains the spectral instance-optimal rate. For latent covariances with polynomially or exponentially decaying spectra, we also identify a saturation phenomenon at $\nu = 2$ in both the minimax and spectral instance rates: beyond this threshold, additional signal smoothness no longer improves the measurement error contribution to the optimal learning rate.

\smallskip

\noindent Lean 4 proofs of all theoretical results are available at \href{https://pratikpatil.io/lean/measurement-error/}{pratikpatil.io/lean/measurement-error/}.

\end{abstract}

\section{Introduction}
\label{sec:intro}

Prediction in supervised learning is hindered not only by noise in the response but also by noise in the observed features, or more generally, by unstructured variation in the feature covariance. Classical analyses of nonparametric regression and statistical inverse problems encode benign feature geometry through conditions on eigenvalue decay or effective dimension, known as capacity conditions, together with smoothness of the signal relative to that geometry, known as a source condition \cite{caponnetto2007optimal, bauer2007regularization}. Under suitable source and capacity conditions, learning is uniformly consistent in the sense that the minimax excess prediction risk vanishes asymptotically, with its optimal rate determined by the interplay between source smoothness and feature capacity \citep{caponnetto2007optimal,blanchard2018optimal}.

We study a generalization of the source-capacity framework by assuming that the covariates are observed with additive isotropic measurement error, within the classical errors-in-variables framework \citep{fuller1987measurement,carroll2006measurement,yi2021handbook}. Specifically, we consider a linear regression model in which the response--covariate pair $(y_i, x_i) \in \mathbb{R} \times \mathbb{R}^p$ satisfies
\begin{equation*}
    y_i = z_i^\top \theta + \varepsilon_i, \qquad
    x_i = z_i + u_i, \qquad
    z_i \sim \mathcal N(0, D_n), \qquad
    u_i \sim \mathcal N(0, c_n I_p),
\end{equation*}
where $\varepsilon$ is the centered response noise with second moment $\sigma_0^2 > 0$. Throughout the paper, we use the terms covariates and features interchangeably.

The data consist of $n$ observed pairs $(x_i, y_i)$ of noisy features and responses. The covariance of the observed features is therefore $\Sigma_n = D_n + c_n I_p \in \RR^{p \times p}$ where $D_n = \EE(z z^{\top})$ is the latent (or clean) feature covariance. In our analysis, we assume that the latent covariance $D_n$ has uniformly bounded operator norm and consider two regularity conditions on its spectrum (\Cref{ass:effective_dimension,ass:latent_complexity}) and source conditions on the latent signal $\theta$ (see \eqref{eq:latent_source_ball}). For brevity, we suppress the dependence of $\Sigma_n$ and $D_n$ on $n$ in what follows. Our objective is to predict the response for a new noisy feature vector measured in the same manner as the training features \citep{carroll2009nonparametric}.

By \Cref{prop:measurement_error_reduction}, the regression function based on the noisy covariate $x$ is
\begin{equation*}
    f(x) = x^\top \beta, \qquad \text{where} \quad \beta = (D + c_n I_p)^{\dagger} D \theta.
\end{equation*}
Here $A^\dagger$ denotes the Moore--Penrose inverse of $A$ and $\theta$ is the regression coefficient for the clean feature. Estimating $\beta$ from the training data gives the fitted predictor $\widehat f(x) = x^\top \widehat\beta$.

For an independent test sample $(y_{\mathrm{test}}, x_{\mathrm{test}})$, we measure prediction risk relative to the clean oracle, which knows $z_{\mathrm{test}}$ and $\theta$ and attains risk $\sigma_0^2$. By \eqref{eq:excess_risk_clean_oracle}, the resulting excess risk decomposes as
\begin{equation}\label{eq:risk}
    \E\bigl(y_{\mathrm{test}} - \widehat f(x_{\mathrm{test}})\bigr)^2 - \sigma_0^2
    = \underbrace{c_n \, \theta^{\top} D (D + c_n I_p)^{\dagger} \theta}_{=: \Delta, \:\text{measurement loss}}
      + \underbrace{\E\|\widehat\beta - \beta\|_{\Sigma}^2}_{\text{excess risk}}.
\end{equation}
Here $\sigma_0^2$ is the clean oracle risk, and $\Delta$ is the additional irreducible loss due to measurement error. The optimal predictor based on the noisy covariate therefore has risk $\sigma_0^2 + \Delta$. Throughout, \emph{excess risk} refers to prediction risk above this benchmark unless we specify the clean oracle benchmark. It measures the cost of estimating the optimal predictor from the training data.

We consider isotropic noise model as a canonical setting that isolates the interaction between the measurement error scale $c_n$ and the spectral geometry of the latent covariance $D$. We study the regime in which measurement error vanishes with the scale of the problem: $c_n \to 0$ as $n, p \to \infty$, while the aspect ratio $p / n$ remains bounded away from zero and infinity. One way to improve measurement accuracy is to average repeated measurements \citep{liu1992efficacy, delaigle2008deconvolution}. For example, suppose we observe $m_n$ measurements $x^{(r)} = z + u^{(r)}$ of the same latent feature vector $z$, where $r = 1, \ldots, m_n$. The errors $u^{(r)} \sim \mathcal N(0, \omega^2 I_p)$ are independent across measurements and independent of $z$, with $\omega > 0$ fixed. Averaging the repeated measurements gives
\begin{equation}\label{eq:repeated.meas.model}
    \bar x
    =
    \frac{1}{m_n} \sum_{r = 1}^{m_n} x^{(r)}
    =
    z + \bar u,
    \qquad
    \bar u \sim \mathcal N\biggl(0, \frac{\omega^2}{m_n} I_p\biggr).
\end{equation}
Hence, with our notation, $c_n = \omega^2 / m_n$, so the measurement error level vanishes as the number of repeated measurements $m_n$ grows. The number of repeated measurements therefore directly controls the measurement accuracy of the observed features.

If $c_n$ does not vanish and instead remains of constant order, our minimax lower bound (\Cref{thm:general_lower_bound}) shows that uniform consistency is not possible for latent covariance $D$ with decayed eigenvalues. For example, if $D$ has polynomial decay spectra $d_j \asymp j^{-a}$ with $a > 1$, our result implies the minimax excess risk remains bounded away from zero, and hence so does the excess risk relative to the clean oracle. Under the source and capacity conditions on the latent signal and covariance, both the measurement loss and the minimax excess risk vanish as $c_n \to 0$ (see \Cref{sec:polynomial-rates} for examples).

Our main question goes beyond consistency:

\begin{tcolorbox}[
    colback=gray!10,
    colframe=gray!50,
]
\centering
How does measurement error affect the optimal learning rate, and how quickly must $c_n$ decrease as $n$ and $p$ grow to preserve the rate achievable with error-free covariates?
\end{tcolorbox}

We study this question both for the excess risk $\EE \|\widehat\beta - \beta\|_{\Sigma}^2$ of estimating $f$ from noisy features and for the excess risk relative to the clean oracle, which also includes the irreducible measurement loss $\Delta$ (see \eqref{eq:risk}). We characterize the optimality of learning in two complementary formulations. The first is the minimax formulation over a family of latent covariances $D$ with standard eigenvalue-decay profiles and unknown and unrestricted eigenbases. The latent signal $\theta$ lies in a source ball parametrized by the smoothness parameter $\nu \ge 1$, with the Euclidean ball as a special case at $\nu = 1$ (see \Cref{sec:problem_formulation} for the setup). A minimax lower bound and a matching upper bound are provided (\Cref{sec:minimax_result}). The second is an instance-wise formulation in which we fix a covariance in the same covariance family and a latent signal whose smoothness is characterized by a two-sided source condition (see \Cref{ass:two-sided-source}). We derive the optimal rate in this instance-wise setting over the class of all deterministic spectral estimators (\Cref{sec:pointwise_spectral}).

We additionally show that a thresholded iterated Tikhonov estimator (\Cref{sec:proposed_estimator}) attains the optimal learning rates in both formulations. Iterated Tikhonov regularization is known to attain minimax rates under classical source and polynomial decay conditions \citep{blanchard2018optimal, lin2020optimal,beugnot2021beyond}. However, we show that introducing a thresholding step to it is crucial to control the variance arising from the nearly isotropic bulk within $\Sigma$, where the latent covariance eigenvalues of $D$ are dominated by the measurement error scale $c_n$. Although thresholding introduces additional bias, we find that this bias cost is controlled and does not affect the optimal learning rate. The suboptimality of the original unthresholded iterated Tikhonov in this setting is demonstrated through \Cref{prop:unthresholded_lower_bound} for polynomial decay spectra.

We then specialize our main results to standard covariance families for the latent covariance, including polynomial, exponential, Gaussian decay spectra and finite rank matrices (\Cref{sec:comparison_optimality}). As a representative case with polynomial decay (also known as power-law decay), suppose that the eigenvalues of $D$ satisfy $d_j \asymp j^{-a}$ for $a > 1$. Polynomial eigenvalue decay is widely used in kernel learning and spectral regularization \citep{caponnetto2007optimal,zhang2002effective,bauer2007regularization}. It is also observed approximately in empirical data and learned feature representations \citep{bordelon2022learning,paquette2026power,cui2021generalization}, and provides a prevalent theoretical framework for neural scaling laws \citep{cui2021generalization,lin2024scaling,bordelon2024dynamical,atanasov2026scaling,defilippis2024dimension,wu2026improved}. In this case, \Cref{cor:polynomial-learning} gives the following minimax rate for the excess risk $\E\|\widehat\beta - \beta\|_{\Sigma}^2$:
\begin{equation*}
    n^{-\frac{a \nu}{a \nu + 1}}
    +
    \begin{cases}
        c_n^\nu, & 1 \le \nu < 2,\\
        c_n^2, & \nu \ge 2
    \end{cases},
\end{equation*}
where $\nu \ge 1$ is the source-capacity smoothness parameter to be defined later. The first term is the classical source-capacity minimax rate for polynomial decay spectra in the error-free setting \citep{caponnetto2007optimal, blanchard2018optimal}, while the second term captures the additional statistical cost induced by measurement error. Hence, if the measurement error scale $c_n$ does not decay sufficiently fast as the problem size grows, the minimax rate is then governed by the measurement noise scale.

Under the repeated measurement model~\eqref{eq:repeated.meas.model}, $c_n = \omega^2 / m_n$, so we can express the condition for retaining the error-free minimax rate in terms of either $c_n$ or $m_n$.
\begin{equation*}
    c_n = O\bigl(n^{-\gamma_\star}\bigr)
    \quad\Longleftrightarrow\quad
    m_n \gtrsim n^{\gamma_\star},
    \qquad \gamma_\star = \frac{a \nu}{(a \nu + 1) \min\{\nu, 2\}}.
\end{equation*}

\subsection{Summary of results}
\label{sec:contributions}
Our main contributions are as follows.
\begin{itemize}
    \item \textbf{Minimax rates over the source ball.} We derive a general minimax lower bound for the excess risk over source balls (see \eqref{eq:latent_source_ball}) that holds for all measurable estimators. The lower bound separates the latent source–capacity learning complexity from the additional difficulty of learning the unknown population eigendirections in the presence of measurement error (\Cref{thm:general_lower_bound}). Under additional covariance spectral conditions (\Cref{ass:effective_dimension,ass:latent_complexity}) and the assumption that $c_n \to 0$, we show that the proposed estimator (defined in \Cref{sec:proposed_estimator}) attains the matching minimax rate (\Cref{thm:minimax_matching}).

    In the special case $c_n = 0$, our results recover previously known minimax rates in the error-free setting for standard covariance families (e.g., those with polynomially or exponentially decaying spectra) and address, in our setting, the question of sharp rates under stronger source smoothness ($\nu > 1$) for exponentially decaying spectra discussed in \citep{blanchard2020kernel,dicker2017kernel}.

    \item \textbf{Spectral instance-optimal rates.} For a fixed covariance and latent signal satisfying the two-sided source condition \eqref{eq:me_two_sided_source} that characterizes its smoothness, we derive the optimal learning rate over the class of all deterministic spectral estimators and show that the proposed estimator attains this rate (\Cref{thm:optimal_spectral_rate}).

    \item \textbf{Consequences for covariance families and measurement precision.} We specialize our general results to polynomial, exponential, Gaussian decay, and finite rank covariance families, deriving explicit optimal learning rates in both minimax and spectral instance settings (\Cref{sec:comparison_optimality}). As a result, we determine how fast $c_n$ must decay to retain the learning rates achievable in the absence of measurement error. For polynomially and exponentially decaying spectra, we also show that increasing the signal smoothness beyond $\nu=2$ does not improve the measurement error contribution to the optimal learning rate.

\end{itemize}

The paper is structured as follows. \Cref{sec:related_work} reviews related work. In \Cref{sec:problem_formulation}, we introduce the measurement error model, define the minimax and spectral instance benchmarks, and present the proposed estimator. Our main results in \Cref{sec:main_results} establish the optimal rates for both benchmarks. We then apply these results to several common covariance families in \Cref{sec:comparison_optimality}. \Cref{sec:proof_outlines} outlines the main proof ideas (with detailed proofs in the supplement). Finally, we discuss possible extensions in \Cref{sec:discussion}.

\subsection{Notation}

For a positive integer $m$, write $[m] = \{1, \ldots, m\}$ and let $I_m$ denote the $m \times m$ identity matrix. We use $\|v\|_2$ for the Euclidean norm of a vector and $\|A\|_{\op}$ for the operator norm of a matrix. For a positive semidefinite matrix $\Sigma$, we write $\|v\|_\Sigma = (v^\top \Sigma v)^{1 / 2}$ for the induced seminorm. We use $\preceq$ for the Loewner order on symmetric matrices and $\mathsf O(p)$ for the group of $p \times p$ orthogonal matrices.

For nonnegative sequences, we write $a_n \lesssim b_n$ if there is a constant $C > 0$ such that $a_n \le C b_n$ for all sufficiently large $n$. We write $a_n \gtrsim b_n$ if $b_n \lesssim a_n$, and $a_n \asymp b_n$ if both $a_n \lesssim b_n$ and $b_n \lesssim a_n$. We write $a_n \ll b_n$, or equivalently $b_n \gg a_n$, when $a_n = o(b_n)$. Unless otherwise stated, all implicit constants are independent of $n$ and $p$ but may depend on fixed model parameters.

\section{Related work}
\label{sec:related_work}

\textbf{Source-capacity learning and saturation effects.} In the absence of measurement error, our setting is closely related to kernel learning under source--capacity conditions. \cite{caponnetto2007optimal} establish minimax optimal rates for kernel ridge regression under a source condition with smoothness parameter $1 \le \nu \le 2$ and polynomial decay of the kernel spectrum. In the related setting of statistical inverse learning, \cite{bauer2007regularization} develop upper bounds for a broad class of spectral regularization methods under a general source condition and characterize the role of the regularization qualification. Building on the framework of \citep{bauer2007regularization}, \cite{blanchard2018optimal} establish matching upper and lower minimax rates for spectral regularization under polynomial spectral decay for $\nu > 1$. Later works relax the standard polynomial spectral decay assumptions \cite{blanchard2020kernel, lin2020optimal, rastogi2017optimal}. \cite{blanchard2020kernel} characterize minimax rates under weaker spectral conditions that allow for more complex eigenvalue behavior. Apart from the borderline case corresponding to $\nu^* = 1$ in their notation, spectra satisfying their dyadic regularity conditions are also covered by our results. Our results additionally allow for faster than polynomial decay spectra such as exponential and Gaussian decay, which is not covered in \cite{blanchard2020kernel} (see their discussion in Section 4). \cite{lin2020optimal} further extend the upper bounds for spectral regularization to the non-attainable regime, corresponding to $\nu < 1$ in our parameterization. \cite{dicker2017kernel} derive minimax-optimal upper bounds for spectral regularization methods under polynomial, exponential, and Gaussian-type spectral decay, although their minimax results for the latter two families are stated only at the baseline RKHS smoothness $\nu = 1$. Our setting thus studies a more general version of the source--capacity framework, in which measurement error acts as a perturbation of the covariance spectrum. Our spectral conditions cover a broad range of covariance spectra, including polynomial, exponential, Gaussian decay, and finite rank spectra. On the source side, we consider the range $\nu \ge 1$, where $\nu = 1$ corresponds to a Euclidean ball for the latent signal.

In the source--capacity framework without measurement noise, the saturation effect of kernel ridge regression (KRR) at smoothness $\nu = 2$ is well known and recently established in \citep{li2023saturation, zhang2025optimal,lu2024saturation}. Specifically, \cite{li2023saturation} show that for polynomial spectral decay, while KRR is minimax optimal for $1 \le \nu \le 2$, it fails to achieve the information theoretical lower bound for $\nu > 2$. This algorithmic saturation can be overcome by using spectral regularization methods with higher qualification, such as principal component regression (PCR) or iterated Tikhonov (also known as iterated ridge) \citep{blanchard2018optimal,beugnot2021beyond}. In the presence of measurement error, we identify a different saturation phenomenon, also occurring at $\nu = 2$. In contrast to the classical KRR saturation, this effect is information theoretic: for polynomially and exponentially decaying spectra, the minimax contribution from the measurement error saturates at order $c_n^2$ for $\nu \ge 2$, so additional source smoothness beyond $\nu = 2$ cannot improve this component in the optimal learning rate.

\textbf{Minimax analysis in (functional) linear regression.} Our minimax formulation relates to the optimal prediction problem over ellipsoidal parameter classes. \cite{goldenshluger2003optimal} construct an asymptotically minimax Pinsker-type predictor for isotropic linear regression with infinitely many parameters. \cite{dicker2016ridge} show that ridge regression is asymptotically minimax over Euclidean spheres in proportional isotropic Gaussian regression. Closer to our work, \cite{pathak2024noisy} derive sharp minimax rates for noisy random linear observations under general elliptical constraints, with the parameter ellipsoid, the loss geometry, and the law of the random observation operator fixed in the minimax formulation. Their minimax risk is therefore parameterized by these fixed geometries, and the optimal estimator is allowed to depend on these quantities.

In the context of covariate measurement error, \cite{cai2026cost} characterize minimax prediction rates in functional linear regression when the covariate trajectories are observed through finitely many noisy point evaluations. While their work also investigates the measurement precision required to preserve the error-free minimax rate, they consider prediction with respect to \textit{clean covariates} and assume a \textit{known and fixed} trigonometric population eigenbasis, which their estimator directly exploits. In contrast, our minimax formulation considers prediction from \textit{noisy covariates} over covariance families with \textit{unknown and unrestricted} population eigenbases, with signal smoothness defined relative to the latent covariance. Our estimator does not require knowledge of the population eigenbasis. In the presence of measurement error, we show that learning the unknown eigendirections comes at an additional statistical cost and characterize this cost explicitly.
This cost disappears from the minimax rate when the estimator can use both $D$ and $c_n$ (see \Cref{prop:known_covariance_minimax}).

\textbf{Instance-wise optimality in linear regression.} A complementary line of recent work studies instance-wise optimality, asking how well an estimator can perform on a fixed problem instance relative to some class of estimators \citep{lecoiu2026self, wu2026risk, kim2026principal}. \cite{lecoiu2026self} show that, under spiked covariance models in the proportional regime, self-distillation of ridge regression can attain the asymptotically optimal prediction risk within the spectral shrinkage class. \cite{wu2026risk} provide finite-sample instance-wise risk comparisons among gradient descent (GD), ridge regression, and stochastic gradient descent, showing in particular that GD dominates ridge regression up to constant factors and can achieve polynomially smaller risk on some problem instances. More recently, \cite{kim2026principal} show that, for random design linear regression problem, suitably tuned PCR dominates all monotone spectral filters up to constant factors: with high probability over the training design, its conditional prediction risk is bounded by a constant multiple of the expected risk of any competing monotone spectral filter. Our spectral instance result, on the other hand, considers the class of all deterministic spectral shrinkage estimators, including non-monotone and discontinuous filters. Since PCR belongs to our considered class and our proposed optimal estimator is itself a monotone filter, the result of \cite{kim2026principal} suggests that PCR may be another optimal estimator alongside the thresholded iterated Tikhonov. However, their result applies generally to linear regression problems and does not provide an explicit rate characterization or a tuning rule for PCR specialized to our setting.

\textbf{Measurement error.} Classical work on measurement error studies regression when covariates are observed with noise \citep{carroll2006measurement,fuller1987measurement,yi2021handbook}. Much of this literature concerns recovering the latent regression parameter or prediction relative to the clean covariates. In the high-dimensional setting, \cite{loh2012high,belloni2017linear} develop estimators for sparse latent regression coefficients under noisy or missing covariates, with prediction error measured relative to the clean design. Our prediction target is instead aligned with the setting of \citep{carroll2009nonparametric}, where both training and test covariates are observed through the same measurement mechanism. Repeated measurements provide one natural mechanism for improving measurement accuracy \citep{delaigle2008deconvolution,liu1992efficacy}, corresponding in our model to a measurement error scale $c_n$ that decreases with the number of replicates. In density deconvolution, estimation rates improve when the measurement error variance decreases as the sample size grows \citep{delaigle2008alternative}. For discretely sampled curves, the minimax rate for estimating the mean function matches the rate for fully observed curves once the number of observations per curve reaches a threshold \citep{cai2011optimal}. More recently, \cite{song2026another} study measurement error in fixed-design regression under sparsity in the principal component space and show that the clean-data minimax prediction rate for in-sample prediction can be attained when the covariate dimension is sufficiently large relative to the sample size.

\textbf{Theory of scaling laws.} Scaling laws that characterize generalization error as a function of sample size and model dimension have been extensively studied under the framework of source and capacity conditions. In particular, the scaling of the excess risk has been characterized for KRR \citep{caponnetto2007optimal,cui2021generalization} and random feature models \citep{rudi2017generalization}. More recently, motivated by the empirical scaling laws observed in neural networks \citep{kaplan2020scaling}, a growing body of work has studied analogous scaling behavior in tractable high-dimensional models. These include ridge and random feature regression \citep{bahri2024explaining,atanasov2026scaling}, as well as models trained by (stochastic) gradient descent under power-law spectral structure \citep{bordelon2022learning,bordelon2024dynamical,lin2024scaling,paquette2024phases}. Related work also studies scaling laws in high-dimensional ridgeless regression and knowledge distillation \citep{ildiz2025high, wu2026improved}. Beyond linear settings with power-law structure, \cite{paquette2026power, wortsman2025kernel} study how the power-law structure changes when the data is passed through a random feature model or polynomial inner product kernels. Our work complements this literature by characterizing how the scaling of covariate measurement error with sample size affects the optimal learning rates.

\section{Problem setup}
\label{sec:problem_formulation}

In this section, we study prediction from noisy covariates under squared error loss. In \Cref{sec:regression_model}, we first decompose the prediction risk of a fitted predictor into the Bayes risk (the minimum risk achievable using the noisy covariate) and the excess risk (the mean squared difference between the fitted and optimal predictions at a new noisy covariate). In \Cref{sec:optimality_benchmarks}, we define minimax and spectral instance benchmarks for this excess risk. In \Cref{sec:proposed_estimator}, we introduce the thresholded iterated Tikhonov estimator that we evaluate against both benchmarks.

\subsection{Measurement error model and prediction risk}
\label{sec:regression_model}

For each sample size $n$, let $p = p_n$ and unless otherwise stated, suppose that $0 < \phi_- \le p / n \le \phi_+ < \infty$ for fixed constants $\phi_-, \phi_+$. Let $D = D_n$ be a nonzero positive semidefinite matrix and let $c_n \ge 0$ denote the measurement error variance per coordinate.

The latent features and measurement errors are mutually independent Gaussian vectors with
\begin{equation}
    z_i \overset{\mathrm{iid}}{\sim} \mathcal N(0, D)
    \qquad \text{and} \qquad
    u_i \overset{\mathrm{iid}}{\sim} \mathcal N(0, c_n I_p),
    \qquad i \in [n].
    \label{eq:me_gaussian_design}
\end{equation}
We observe $n$ pairs $\{(x_1, y_1), \ldots, (x_n, y_n)\}$ with
\begin{equation}
    x_i = z_i + u_i
    \qquad \text{and \qquad }
    y_i = z_i^\top \theta + \varepsilon_i,
    \label{eq:me_latent_model}
\end{equation}
where $\theta = \theta_n \in \mathbb R^p$ is the latent regression coefficient. Write $Z, U, X \in \mathbb R^{n \times p}$ for the matrices with rows $z_i^\top, u_i^\top, x_i^\top$, respectively, and let $\varepsilon = (\varepsilon_1, \ldots, \varepsilon_n)^\top$. Fix $\sigma_0^2 > 0$ and let $\mathcal E_n(\sigma_0^2)$ denote the class of conditional distributions of $\varepsilon$ for which
\begin{equation}
    \E[\varepsilon \mid Z, U] = 0
    \qquad \text{and} \qquad
    \E[\varepsilon \varepsilon^\top \mid Z, U] = \sigma_0^2 I_n
    \quad\text{a.s.}
    \label{eq:me_response_moments}
\end{equation}

We note that the response noise is not restricted to be Gaussian.

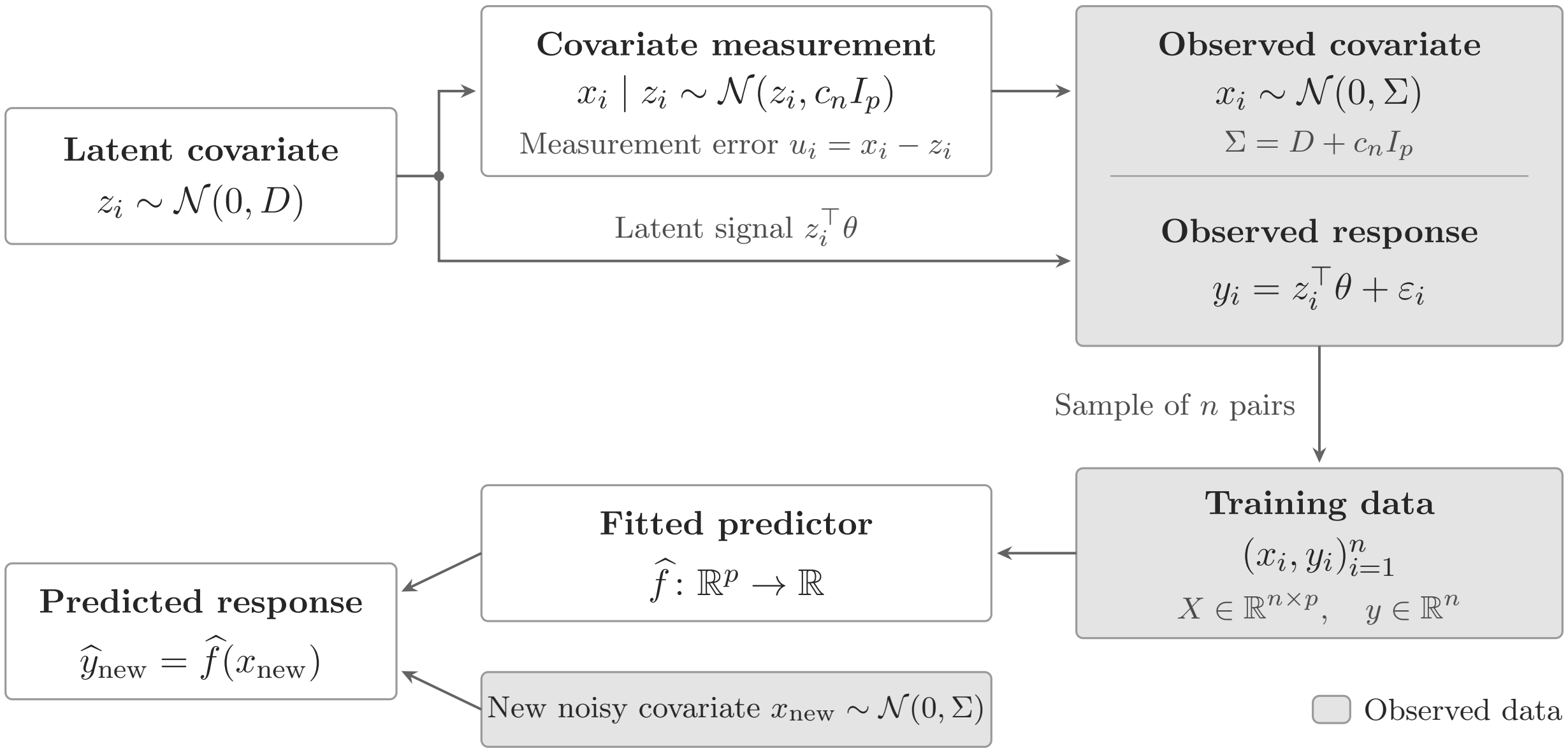
\begin{figure}[!t]
    \centering
\begingroup
\definecolor{ink}{HTML}{262626}
\definecolor{muted}{HTML}{4A4A4A}
\definecolor{edge}{HTML}{646464}
\definecolor{observed}{HTML}{262626}
\definecolor{observedfill}{HTML}{E4E4E4}
\definecolor{observededge}{HTML}{9A9A9A}

\begin{tikzpicture}[
    x=1bp,y=1bp,inner sep=0pt,outer sep=0pt,text=ink,
    heading/.style={font=\fontsize{10}{12}\selectfont\bfseries},
    formula/.style={font=\fontsize{11}{13}\selectfont},
    detail/.style={font=\fontsize{9.5}{11.5}\selectfont,text=muted},
    wire/.style={draw=edge,line width=.75bp},
    arrow/.style={wire,-{Stealth[length=4.5bp,width=4bp]},shorten >=1.6bp},
    model box/.style={draw=edge!65,line width=.6bp,rounded corners=2bp},
    observed box/.style={draw=observededge,fill=observedfill,line width=.6bp,
                         rounded corners=2bp},
]
\path[use as bounding box] (0,0) rectangle (468,228);

\node[model box,minimum width=115bp,minimum height=40bp] (latent) at (62.5,173) {};
\node[heading] at (62.5,181) {Latent covariate};
\node[formula] at (62.5,165) {$z_i \sim \mathcal N(0,D)$};

\node[model box,minimum width=150bp,minimum height=50bp] (measurement) at (220,198) {};
\node[heading] at (220,212) {Covariate measurement};
\node[formula] at (220,197) {$x_i\mid z_i \sim \mathcal N(z_i,c_n I_p)$};
\node[detail] at (220,182) {Measurement error $u_i=x_i-z_i$};

\node[observed box,minimum width=143bp,minimum height=100bp] (pair) at (391.5,173) {};
\draw[draw=observededge,line width=.45bp] (330,173) -- (453,173);
\node[heading,text=observed] at (391.5,212) {Observed covariate};
\node[formula] at (391.5,197) {$x_i\sim\mathcal N(0,\Sigma)$};
\node[detail] at (391.5,182) {$\Sigma=D+c_n I_p$};
\node[heading,text=observed] at (391.5,156) {Observed response};
\node[formula] at (391.5,140) {$y_i=z_i^\top\theta+\varepsilon_i$};

\coordinate (fork) at (132.5,173);
\draw[wire] (latent.east) -- (fork);
\draw[arrow] (fork) |- (measurement.west);
\draw[arrow] (measurement.east) -- ([yshift=25bp]pair.west);
\draw[arrow] (fork) |- ([yshift=-25bp]pair.west);
\fill[edge] (fork) circle[radius=1.5bp];
\node[detail] at (220,158) {Latent signal $z_i^\top\theta$};

\node[observed box,minimum width=143bp,minimum height=50bp] (training) at (391.5,62) {};
\node[heading,text=observed] at (391.5,76) {Training data};
\node[formula] at (391.5,61) {$(x_i,y_i)_{i=1}^{n}$};
\node[detail] at (391.5,46) {$X\in\mathbb R^{n\times p},\quad y\in\mathbb R^n$};
\draw[arrow] (pair.south) -- (training.north);
\node[detail,anchor=east] at (384.5,105) {Sample of $n$ pairs};

\node[model box,minimum width=150bp,minimum height=40bp] (predictor) at (220,62) {};
\node[heading] at (220,70) {Fitted predictor};
\node[formula] at (220,54) {$\widehat f\colon \mathbb R^p\to\mathbb R$};
\draw[arrow] (training.west) -- (predictor.east);

\node[observed box,minimum width=150bp,minimum height=22bp] (test) at (220,16) {};
\node[detail,text=observed] at (test.center) {New noisy covariate $x_{\rm new} \sim \mathcal{N}(0, \Sigma)$};
\node[detail,text=observed,anchor=east] (observed key)
    at (training.east |- test.center) {Observed data};
\node[observed box,minimum width=11bp,minimum height=8bp,anchor=east]
    at ([xshift=-4bp]observed key.west) {};
\node[model box,minimum width=115bp,minimum height=40bp] (prediction) at (62.5,39) {};
\node[heading] at (62.5,47) {Predicted response};
\node[formula] at (62.5,31) {$\widehat y_{\rm new}=\widehat f(x_{\rm new})$};
\draw[arrow] (predictor.west) -- ([yshift=11bp]prediction.east);
\draw[arrow] (test.west) -- ([yshift=-11bp]prediction.east);

\end{tikzpicture}
\endgroup
    \caption{Prediction with covariate measurement error.
    The latent covariate $z_i$ gives rise to both the measured feature $x_i$ and the response $y_i$.
    We study linear predictors $\widehat f(x) = x^\top \widehat\beta$, with $\widehat\beta$ fitted to the observed pairs $(x_i, y_i)_{i = 1}^n$.}
    \label{fig:data_model}
\end{figure}

The observed feature covariance is thus $\Sigma = D + c_n I_p \succeq 0$ and $x \sim \mathcal N(0, \Sigma)$. \Cref{fig:data_model} shows how the observed pairs form the training sample and where a fresh noisy covariate enters at prediction time.

\paragraph{Regression on the observed covariates.} To express the response in terms of the observed covariates $X$, we define
\begin{equation}
    \beta :=  (D + c_n I_p)^{\dagger} D \theta,
    \qquad
    \Delta := c_n \theta^\top D(D + c_n I_p)^{\dagger} \theta.
    \label{eq:me_predictive_coefficient}
\end{equation}

Let $d_1 \ge \cdots \ge d_p \ge 0$ denote the eigenvalues of $D$, counted with multiplicity, and $(v_1, \ldots, v_p)$ a corresponding orthonormal eigenbasis. For each $d_j > 0$, the coefficient along $v_j$ satisfies $\langle\beta, v_j\rangle = [d_j / (d_j + c_n)]\langle\theta, v_j\rangle$. Measurement error therefore attenuates the signal more strongly in directions with smaller eigenvalues.

\begin{proposition}[Regression under measurement error]
\label{prop:measurement_error_reduction}
Under \eqref{eq:me_gaussian_design}--\eqref{eq:me_predictive_coefficient}, the data model can be written as
\begin{equation}
    y = X \beta + \xi,
    \qquad
    \E[\xi \mid X] = 0,
    \qquad
    \operatorname{Cov}(\xi \mid X) = ( \underbrace{\sigma_0^2 + \Delta}_{=: \tau^2}) I_n.
    \label{eq:me_observed_regression}
\end{equation}
\end{proposition}

\paragraph{Bayes predictor and risk decomposition.} Let $(z_{\mathrm{test}}, u_{\mathrm{test}}, \varepsilon_{\mathrm{test}})$ be independent of the training data, with independent $z_{\mathrm{test}} \sim \mathcal N(0, D)$ and $u_{\mathrm{test}} \sim \mathcal N(0, c_n I_p)$, and with
\begin{equation}
    \E[\varepsilon_{\mathrm{test}} \mid z_{\mathrm{test}}, u_{\mathrm{test}}] = 0,
    \qquad
    \E[\varepsilon_{\mathrm{test}}^2 \mid z_{\mathrm{test}}, u_{\mathrm{test}}] = \sigma_0^2
    \quad\text{a.s.}
    \label{eq:me_test_moments}
\end{equation}
Set $x_{\mathrm{test}} = z_{\mathrm{test}} + u_{\mathrm{test}}$ and $y_{\mathrm{test}} = z_{\mathrm{test}}^\top \theta + \varepsilon_{\mathrm{test}}$. Training and test features therefore use the same measurement mechanism. The regression function ${f(x) := \E[y_{\mathrm{test}} \mid x_{\mathrm{test}} = x] = x^\top \beta}$ is the Bayes predictor under squared error loss.

For any measurable estimator $\widehat\beta = \widehat\beta(X, y)$ with finite prediction risk, write $\widehat f(x) = x^\top \widehat\beta$ for the fitted predictor in \Cref{fig:data_model}. Its prediction risk decomposes as
\begin{equation}
    \E\bigl(y_{\mathrm{test}} - \widehat f(x_{\mathrm{test}})\bigr)^2
    = \underbrace{
        \overbrace{\sigma_0^2}^{\mathclap{\text{clean oracle risk}}}
        + \Delta\vphantom{\|\widehat\beta - \beta\|_\Sigma^2}
      }_{\substack{\text{Bayes risk given}\\\text{the noisy covariate}}}
      + \underbrace{\E\|\widehat\beta - \beta\|_\Sigma^2}_{\text{excess risk }R_n}.
    \label{eq:me_prediction_decomposition}
\end{equation}

Our main results concern the excess risk relative to the optimal predictor based on the noisy covariate, given by
\begin{equation*}
    R_n(\widehat\beta; D, \theta, c_n)
    := \E\|\widehat\beta - \beta\|_\Sigma^2
    = \E\bigl(\widehat f(x_{\mathrm{test}}) - f(x_{\mathrm{test}})\bigr)^2.
\end{equation*}
The expectation averages over the training data and, in the last expression, the independent test covariate. We suppress the dependence of $R_n$ on the conditional response noise law $P_\varepsilon \in \mathcal E_n(\sigma_0^2)$.

The quantity $\sigma_0^2$ is the clean oracle risk when the feature is not contaminated and the latent regression function $\theta$ is known. Similarly, the additional loss $\Delta$ is irreducible in the presence of measurement noise. Therefore, we have the following two natural notions of excess risk:
\begin{itemize}
    \item The excess risk relative to the optimal predictor based on the observed noisy feature
    \begin{equation}
        \label{eq:excess_risk_bayes}\mathbb{E}\bigl(y_{\mathrm{test}} - \widehat f(x_{\mathrm{test}})\bigr)^2
            - \inf_g \mathbb{E}\bigl(y_{\mathrm{test}} - g(x_{\mathrm{test}})\bigr)^2
            = R_n(\widehat{\beta}; D, \theta, c_n).
    \end{equation}

    \item The excess risk relative to the clean oracle
    \begin{equation}
        \label{eq:excess_risk_clean_oracle}
             \mathbb{E}\bigl(y_{\mathrm{test}} - \widehat f(x_{\mathrm{test}})\bigr)^2
        - \sigma_0^2
        =
        \Delta + R_n(\widehat{\beta}; D, \theta, c_n).
    \end{equation}
\end{itemize}

\subsection{Minimax and spectral instance benchmarks}
\label{sec:optimality_benchmarks}

We now ask what rates are attainable for the excess risk in \eqref{eq:excess_risk_bayes} when the covariates are measured with error. In \Cref{sec:minimax_benchmark}, we seek the best rate that a single estimator can guarantee uniformly over certain classes of covariances, latent signals, and response noise laws. In \Cref{sec:spectral_setup}, we fix a sequence of covariances and latent signals and ask how well a deterministic spectral estimator can perform on that sequence.

\subsubsection{Minimax benchmark over source balls}
\label{sec:minimax_benchmark}
We first formalize the class of admissible latent signals. Fix a smoothness parameter $\nu \ge 1$ and a radius $R > 0$, both independent of $n$, and define the source ball
\begin{equation}
    \label{eq:latent_source_ball}
    \mathcal B_\nu(R, D)
    := \bigl\{\theta = D^{(\nu - 1) / 2} w : \|w\|_2 \le R\bigr\}.
\end{equation}
If $\nu = 1$, this is the usual Euclidean ball $\mathcal B_1(R) = \{ \theta : \| \theta \|_2 \le R\}$. This condition is imposed on the latent coefficient $\theta$ relative to $D$, the covariance of the clean feature. It describes regularity of the latent regression function, following the source condition in nonparametric regression and statistical inverse problems \citep{caponnetto2007optimal,bauer2007regularization} (see more about this connection in \Cref{app:source_condition}).

In the eigenbasis of $D$, the source ball representation gives $\langle \theta, v_j \rangle = d_j^{(\nu - 1) / 2} \langle w, v_j\rangle$. Therefore, larger values of $\nu$ impose stronger alignment with the leading eigendirections of the latent covariance.

Fix $\bar d > 0$ and let $\cD_0$ be the class of nonzero covariance matrices with operator norm at most $\bar d$:
\begin{equation}
    \mathcal D_0
    :=
    \bigl\{
    D = V \diag(d_1, \ldots, d_p) V^\top :
    V \in \mathsf O(p),\quad
    \bar d \ge d_1 \ge \cdots \ge d_p \ge 0, \quad d_1 > 0
    \bigr\}.
    \label{eq:general_covariance_class}
\end{equation}

\paragraph{Minimax risk.} For fixed $\nu \geq 1$ and $R > 0$, consider a covariance class $\cD \subseteq \cD_0$ that is closed under orthogonal conjugation, i.e., $VD V^\top \in \cD$ for every $D \in \cD$ and $V \in \mathsf O(p)$. We define the minimax risk over the source ball by
\begin{equation}
    \label{eq:minimax_risk}
    \mathcal R_n^*(\mathcal D, c_n, \nu, R)
    := \inf_{\widehat\beta}
    \sup_{\substack{D \in \mathcal D, \ \theta \in \mathcal B_\nu(R, D),\\
        P_\varepsilon \in \mathcal E_n(\sigma_0^2)}}
    R_{n}(\widehat\beta; D, \theta, c_n),
\end{equation}
where the infimum ranges over all measurable coefficient estimators based on $(X, y)$. By requiring $\cD$ to be closed under orthogonal conjugation, we allow for arbitrary and unknown population eigenbases for each admissible spectrum $(d_1, \ldots, d_p)$. Consequently, an estimator must perform well uniformly over all possible orientations of the latent covariance. For this minimax object, \Cref{thm:general_lower_bound} gives a general lower bound and \Cref{thm:minimax_matching} gives a matching rate under additional assumptions on the eigenvalues of $D \in \cD$.

\subsubsection{Spectral benchmark at a fixed instance}
\label{sec:spectral_setup}

\paragraph{Spectral shrinkage estimators.}

We first introduce the class of spectral shrinkage estimators and then formulate the notion of spectral instance optimality. Let $S := X^\top X / n$ denote the sample covariance matrix. Given a deterministic, measurable scalar function $f_n : [0, \infty) \to \mathbb R$, the spectral shrinkage estimator is of the form
\begin{equation}
    \widehat\beta_{f_n} := f_n(S) \frac{X^\top y}{n}.
    \label{eq:spectral_estimator}
\end{equation}
For a positive semidefinite matrix $A \in \mathbb R^{p \times p}$, let $U$ be an orthogonal matrix whose columns are eigenvectors of $A$. We define $f_n(A)$ by applying $f_n$ to the eigenvalues of $A$:
\begin{equation*}
    A = U\operatorname{diag}(a_1, \ldots, a_p) U^\top,
    \qquad
    f_n(A) := U\operatorname{diag}(f_n(a_1), \ldots, f_n(a_p)) U^\top.
\end{equation*}

Let $\mathcal S$ denote the class of all deterministic, measurable, finite-valued functions $f_n : [0, \infty) \to \mathbb R$. In particular, the class $\mathcal S$ imposes no monotonicity, continuity, or smoothness condition on the spectral filter. 

Common estimators of the form \eqref{eq:spectral_estimator} include ridge regression, iterated Tikhonov regularization, PCR with a deterministic spectral threshold, early-stopped gradient descent and gradient flow for least squares regression with zero initialization \citep{ali2019continuous,lin2020optimal,lecoiu2026self,kim2026principal}.

\paragraph{Optimal spectral risk.} For a fixed covariance--signal sequence $(D_n, \theta_n)$ and measurement error level $c_n$, define
\begin{equation}
    \label{eq:spectral_instance_risk}
    \mathcal R_{\spec, n}^*(D, \theta, c_n)
    := \inf_{f_n \in \mathcal S}
    R_n(\widehat\beta_{f_n}; D, \theta, c_n),
\end{equation}
where the response noise law may be any element of $\mathcal E_n(\sigma_0^2)$. By \Cref{prop:measurement_error_reduction}, the excess risk of each fixed spectral estimator is the same under all admissible response noise laws, since it depends on these laws only through the conditional first and second moments of $y$ given $X$. At this fixed instance, \Cref{thm:optimal_spectral_rate} uses the shorthand $R_n(f_n) := R_n(\widehat\beta_{f_n}; D, \theta, c_n)$.

\subsection{Thresholded iterated Tikhonov estimator}
\label{sec:proposed_estimator}

Both optimality results use the same filter construction. Choose a fixed integer $q \ge 1$ and define the iterated Tikhonov response function \cite{riley1955solving,beugnot2021beyond} by
\begin{equation*}
    H_{q, \lambda}(t)
    := 1 - \biggl(\frac{\lambda}{t + \lambda}\biggr)^q,
    \qquad t \ge 0,\quad\lambda > 0.
\end{equation*}
For $q = 1$, this is the ridge response function with ridge penalty $\lambda$. The order $q$ determines the qualification of the regularization method, which characterizes its ability to exploit higher source smoothness (see \cite{bauer2007regularization}). We choose $q$ according to the source smoothness $\nu$ and throughout the paper require $2q > \nu$ for the proposed estimator.

To control the variance arising from the noise-dominated part of the empirical covariance spectrum, we incorporate a thresholding step into iterated Tikhonov regularization. For a spectral filter $f_n$ in \eqref{eq:spectral_estimator}, define its response function as $G_n(t) := t f_n(t)$ for $t \geq 0$. We define the thresholded response function
\begin{equation*}
    G_n^*(t)
    := \ind_{\{t \ge b c_n\}} H_{q, \lambda_n}(t),
    \qquad t \ge 0,
\end{equation*}
where $b > 2(2 + \sqrt{\phi_+})^2$ is a fixed cutoff constant and $\lambda_n > 0$ is a regularization parameter. The cutoff $b c_n$ determines which empirical eigendirections are retained, while $\lambda_n$ controls shrinkage along the retained directions.

The resulting spectral filter and estimator are
\begin{equation}
    f_n^*(t) :=
    \begin{cases}
        G_n^*(t) / t,&t > 0,\\
        0,&t = 0,
    \end{cases}
    \qquad
    \widehat\beta_n^* := f_n^*(S) \frac{X^\top y}{n}.
    \label{eq:me_proposed_estimator}
\end{equation}

If $c_n = 0$, there is no thresholding step and the estimator reduces to the ordinary iterated Tikhonov estimator.

\section{Main results}
\label{sec:main_results}
In this section, we establish optimal rates for excess prediction risk under both the minimax and spectral instance benchmarks. In \Cref{sec:minimax_result}, we first derive a general minimax lower bound over source balls (\Cref{thm:general_lower_bound}) and then show that the thresholded iterated Tikhonov estimator attains a matching rate when $c_n \to 0$ and the covariance class satisfies two additional spectral conditions (\Cref{thm:minimax_matching}). In \Cref{sec:pointwise_spectral}, we turn to a fixed sequence of latent covariances and signals. Under the corresponding spectral assumptions and the two-sided source condition, the same estimator attains the optimal rate among all deterministic spectral estimators (\Cref{thm:optimal_spectral_rate}).

\subsection{Minimax optimality over source balls}
\label{sec:minimax_result}

\subsubsection{General lower bound}

Consider a latent covariance $D \in \cD_0$, where $\cD_0$ is the general class of covariance with bounded operator norm by a fixed $\bar d > 0$ (see \eqref{eq:general_covariance_class}). We use two spectral counting functions:
\begin{equation*}
    N_D(t) := \bigl|\{j : d_j \ge t\}\bigr|,
    \qquad
    \alpha_k(t) := \min\biggl\{1, \frac{|\{j \ne k : d_j \le t\}|}{n}\biggr\}.
\end{equation*}

Our general lower bound for the minimax risk in \eqref{eq:minimax_risk} separates the classical source--capacity difficulty from the additional uncertainty created by the measurement error.

\begin{theorem}[General minimax lower bound]
\label{thm:general_lower_bound}
Fix the source smoothness $\nu \geq 1$ and source ball radius $R > 0$. For any fixed $\bar c \geq 0$, there exists a constant $C > 0$ depending only on $(\nu, R, \sigma_0^2, \bar d, \bar c)$ such that the following bound holds for all positive integers $n, p$, every covariance class $\cD \subseteq \cD_0$ closed under orthogonal conjugation, and every $0 \leq c_n \leq \bar c$:
\begin{align*}
    \mathcal R_n^*(\mathcal D, c_n, \nu, R)
    \ge C \sup_{D \in \mathcal D}
    \Bigg[
    &\sup_{t > 0}
    \min\biggl\{
    R^2 \frac{t^{\nu + 1}}{t + c_n},
    \frac{\sigma_0^2 N_D(t)}{n}
    \biggr\}
    +
    \max_{k : d_k > 0}
    \alpha_k(c_n) R^2 \frac{c_n^2 d_k^{\nu + 1}}{(c_n + d_k)^3}
    \Bigg].
\end{align*}
\end{theorem}

The first term captures the source--capacity tradeoff associated with the latent covariance $D$. A smaller eigenvalue threshold $t$ allows more eigendirections to be learned and reduces the approximation bound $R^2 t^{\nu + 1} / (t + c_n)$, while a larger $t$ reduces the variance bound $\sigma_0^2 N_D(t) / n$ by retaining fewer eigendirections. When $c_n = 0$, the first term reduces to the usual source--capacity contribution for learning without measurement error. Related results in nonparametric regression characterize the same source--capacity tradeoff in the absence of covariate measurement error through the effective dimension or related spectral counting quantities \cite{caponnetto2007optimal,blanchard2020kernel,zhang2002effective}.

The second term is specific to learning with measurement error and reflects the cost of learning the unknown population eigendirections. Although adding $c_n I_p$ preserves the eigenspaces of $D$, it makes the observed covariance nearly isotropic along the weak eigendirections, where $d_j \lesssim c_n$, making it harder to learn the latent directions on which the signal depends. The factor $\alpha_k(c_n)$ is the number of affected directions $j \ne k$ with $d_j \le c_n$, divided by $n$ and capped at one. In the nonvanishing measurement error regime, if $c_n \asymp 1$ and the covariance class contains a spectrum with $|\{j \ne k : d_j \le c_n\}|\asymp n$ (as is the case for any uniformly decaying spectrum), then $\alpha_k(c_n) \asymp 1$. Consequently, the second term in the lower bound remains of constant order when $d_1 \asymp 1$, ruling out uniform consistency.

\subsubsection{Matching minimax rate}
\label{sec:minimax_upper_bound}

We now consider a vanishing measurement error regime where $c_n \to 0$. We identify a broad class of latent covariance matrices with decaying spectra for which the proposed thresholded iterated Tikhonov estimator attains the lower bound in \Cref{thm:general_lower_bound} up to constant factors.

We first define the following latent and noise functionals:
\begin{equation}
    \label{eq:r_clean_noisy_def}
    r_{\str}(D, c_n)
    :=
    \sup_{t > 0}
    \min\biggl\{
    R^2 \frac{t^{\nu + 1}}{t + c_n},
    \frac{\sigma_0^2 N_D(t)}{n}
    \biggr\},
    \qquad
    r_{\per}(D, c_n)
    :=
    R^2 \max_{k : d_k > 0}
    \frac{c_n^2 d_k^{\nu + 1}}{(c_n + d_k)^3}.
\end{equation}
The latent functional is the first term in the lower bound of \Cref{thm:general_lower_bound}. We obtain the noise functional from the second term by omitting the factor $\alpha_k(c_n)$, which does not affect the minimax rate under the conditions below. Here ``latent'' refers to the contribution associated with the latent covariance $D$, and ``noise'' refers to the contribution induced by the isotropic measurement error $c_n I_p$.

When $c_n = 0$, the first term in the lower bound of \Cref{thm:general_lower_bound} motivates the following crossover scale:
\begin{equation}
    N_{\mathcal D}(t) := \sup_{D \in \mathcal D} N_D(t),
    \qquad
    t_n
    :=
    \sup\biggl\{
    t > 0 :
    R^2 t^\nu
    \le
    \frac{\sigma_0^2 N_{\mathcal D}(t)}{n}
    \biggr\}.
    \label{eq:clean-crossover-scale}
\end{equation}

The quantity $R^2 t^\nu$ is increasing in $t$, whereas $\sigma_0^2 N_{\mathcal D}(t) / n$ is nonincreasing, so $t_n$ identifies the scale at which the approximation error and variance contributions balance, thereby determining the order of the latent functional in the absence of measurement error.

For each $n$, let $\mathcal D \subseteq \mathcal D_0$ be the class of covariance matrices that satisfies two assumptions to be defined below. For each admissible spectrum $(d_1, \ldots, d_p)$, the class $\cD$ contains $V \operatorname{diag}(d_1, \ldots, d_p) V^\top$ for every orthogonal $V \in \mathsf O(p)$.

\begin{assumption}[Latent covariance complexity]
\label{ass:latent_complexity}
As $n \to \infty$, ${\sup_{D \in \mathcal D}\operatorname{tr}(D) / p \to 0}$.
\end{assumption}

This mild condition on the latent spectrum holds whenever $d_j \to 0$ uniformly over the covariance class, regardless of the rate of decay. Under bounded aspect ratio setting, it is equivalent to $t_n \to 0$ (see \Cref{lem:crossover_properties}). Since $\sup_{D \in \cD} r_{\str}(D, 0) \asymp t_n^\nu$ (see \Cref{lem:clean-crossover}) and $t_n \to 0$, this condition ensures consistency for the learning problem in the absence of measurement noise.

\begin{assumption}[Effective dimension regularity]
\label{ass:effective_dimension}
    There exist fixed constants $t_1 > 0$ and $C_{\mathrm{eff}} < \infty$ such that, for all $D \in \mathcal D$,
    \begin{equation}
        \label{eq:effective_regularity}
        d_{\mathrm{eff}, D}(t) := \tr(D(D + t I_p)^{-1})
        \le
        C_{\mathrm{eff}} N_D(t),
        \qquad
        0 < t \le t_1.
    \end{equation}
\end{assumption}

The effective dimension accounts for the contribution of both strong and weak eigendirections at a given spectral scale $t$. Specifically, we have (see \Cref{app:covariance_verification})
\begin{equation*}
    d_{\mathrm{eff}, D}(t)
    \asymp
    \underbrace{\vphantom{\frac{1}{t} \sum_{d_i < t} d_i} N_D(t)}_{\text{strong directions}}
    +
    \underbrace{\frac{1}{t} \sum_{d_i < t} d_i}_{\text{weak directions}}.
\end{equation*}
\Cref{ass:effective_dimension} ensures that the cumulative contribution of weak eigendirections does not dominate that of strong eigendirections. Indeed, \eqref{eq:effective_regularity} is equivalent to
\begin{equation*}
    \sum_{d_i < t} d_i \lesssim t N_D(t),
    \qquad 0 < t \leq t_1.
\end{equation*}
For polynomially decaying spectra $d_j \asymp j^{-a}$, the assumption holds in the trace-class regime $a > 1$ and fails for $0 < a \leq 1$. The assumption also holds for standard spectral profiles with faster decay rate, such as exponential or Gaussian decay (see \Cref{app:covariance_verification}).

Under these assumptions, the thresholded iterated Tikhonov estimator attains the minimax lower bound, as shown in the following theorem.

\begin{theorem}[Matching minimax rate]
\label{thm:minimax_matching}
Fix $\nu \ge 1$, $R > 0$, and consider a covariance class ${\cD \subseteq \cD_0}$ closed under orthogonal conjugation and satisfying \Cref{ass:latent_complexity,ass:effective_dimension}. Suppose that $c_n \to 0$ as $n, p \to \infty$. Let $\widehat\beta_n^\star$ be the estimator in \eqref{eq:me_proposed_estimator} with order $q$ satisfying $2q > \nu$ and tuning parameter ${\lambda_n = A \max\{t_n, c_n\}}$ for a sufficiently large fixed constant $A \ge 2$.

Then there exists a constant $C > 0$, depending only on the fixed parameters, such that the following bound holds for all sufficiently large $n$:
\begin{align*}
    \sup_{\substack{D \in \mathcal D, \ \theta \in \mathcal B_\nu(R, D)\\
    P_\varepsilon \in \mathcal E_n(\sigma_0^2)}}
    &\; R_n(\widehat\beta_n^*; D, \theta, c_n)
    \le
    C \sup_{D \in \mathcal D}
    \Big[
    r_{\str}(D, c_n) + r_{\per}(D, c_n)
    \Big].
\end{align*}
The minimax risk over $\cD$ therefore satisfies
\begin{align*}
    \mathcal R_n^*(\mathcal D, c_n, \nu, R) \asymp
    \sup_{D \in \mathcal D}
    \Big[
    r_{\str}(D, c_n) + r_{\per}(D, c_n)
    \Big].
\end{align*}
\end{theorem}

\Cref{thm:minimax_matching} characterizes the minimax learning rate through two distinct contributions: the classical source--capacity tradeoff associated with the latent covariance and the difficulty of learning the unknown population eigenspaces in the presence of measurement error. To isolate the effect of not knowing the population eigenbasis, consider a covariance family with a fixed spectrum and an unrestricted eigenbasis.
When $D$ is fixed and the estimator may use both $D$ and $c_n$, the minimax risk is of order $r_{\mathrm{latent}}(D, c_n)$ without requiring \Cref{ass:latent_complexity,ass:effective_dimension} (see~\Cref{prop:known_covariance_minimax}).
The additional contribution $r_{\mathrm{noise}}(D, c_n)$ therefore arises from the difficulty of learning the unknown population eigendirections, even when the entire spectrum is known. Perhaps surprisingly, knowing the population eigenbasis in the error-free setting does not improve the order of the minimax rate under \Cref{ass:latent_complexity,ass:effective_dimension}. In contrast, in the presence of measurement error, uncertainty about the population eigenbasis can fundamentally alter the optimal learning rate.

The factor $\alpha_k(c_n)$ appearing in the general lower bound of \Cref{thm:general_lower_bound} does not affect the matching minimax rate. This is because, under effective dimension regularity (\Cref{ass:effective_dimension}), whenever the noise contribution is comparable to or dominates the latent contribution, the number of latent eigenvalues above the measurement error scale is sublinear in $n$, so $\alpha_k(c_n) \asymp 1$. Otherwise, the latent contribution dominates and determines the minimax rate.

\subsection{Spectral instance optimality}
\label{sec:pointwise_spectral}

In \Cref{sec:minimax_result}, we established the minimax rate for learning the Bayes predictor over a class of latent covariances and signals. For a fixed covariance $D$ and signal $\theta$, how well can any spectral estimator perform? We now derive a lower bound on the optimal spectral risk in \eqref{eq:spectral_instance_risk} and show that the thresholded iterated Tikhonov estimator matches this bound up to constant factors when tuned to the spectrum of $D$.

For the fixed covariance $D$, we retain \Cref{ass:latent_complexity,ass:effective_dimension}. The counterparts of the crossover scale in \eqref{eq:clean-crossover-scale} and the latent and noise functionals in \eqref{eq:r_clean_noisy_def} are
\begin{align*}
    t_{D, n} &:= \sup\biggl\{t > 0 : t^\nu \le \frac{\sigma_0^2 N_D(t)}{n}\biggr\},\\
    \bar r_{\str}(D, c_n) &:= \sup_{t > 0} \min \biggl\{ \frac{t^{\nu + 1}}{t + c_n}, \frac{\sigma_0^2 N_D(t)}{n} \biggr\},
     \\
    \bar r_{\per}(D, c_n, \theta) &:=
    c_n^2 \beta^{\top} (D + c_n I_p)^{\dagger} \beta
    =
    c_n^2 \sum_{i :\,d_i > 0} \frac{d_i^2 \langle\theta, v_i\rangle^2}{(c_n + d_i)^3}.
\end{align*}

\begin{assumption}[Two-sided source condition]
\label{ass:two-sided-source}
Fix $\nu > 1$ and assume $\sup_n\|\theta_n\|_2 < \infty$. Assume further that there exists an orthonormal eigenbasis $(v_1, \ldots, v_p)$ of $D$ such that
\begin{equation}
    \label{eq:me_two_sided_source}
    C_-\frac{d_j^{\nu - 1}}{N_D(d_j)}
    \le \langle\theta, v_j\rangle^2
    \le C_+\frac{d_j^{\nu - 1}}{N_D(d_j)},
    \qquad d_j > 0,
\end{equation}
for fixed constants $0 < C_-\le C_+< \infty$.
\end{assumption}

Unlike a source ball condition $\theta \in \cB_{\nu}(R, D)$ that imposes only an upper bound on the signal complexity, the two-sided source condition imposes both upper and lower bounds on the signal energy in each spectral direction. For the polynomial, exponential, and Gaussian decay covariance families studied in \Cref{sec:comparison_optimality}, the two-sided source condition identifies $\nu$ as the critical smoothness exponent, with the latent signal belonging to a fixed radius source ball at every smoothness level below $\nu$ (by the upper bound) but not at or above $\nu$ (by the lower bound), see \Cref{lem:critical_smoothness}. In contrast, a one-sided source condition like the source ball only guarantees that the signal is at least $\nu$-smooth and allows it to have any higher smoothness level $\nu' > \nu$.

The normalization by $N_D(d_j)$ in \eqref{eq:me_two_sided_source} ensures that the signal energy in the weak eigendirections satisfies the same decay bound as under the source ball condition. Under either \eqref{eq:me_two_sided_source} or $\theta \in \cB_{\nu}(R, D)$, we have ${\sum_{j : 0 < d_j \le t} d_j \langle\theta, v_j\rangle^2 \lesssim t^\nu}$ for every $t > 0$. Thus both conditions yield the same upper bound on the approximation error at smoothness $\nu$.

For polynomially decaying spectra $d_j \asymp j^{-a}$ with $a > 1$, the two-sided source condition \eqref{eq:me_two_sided_source} implies $d_j \langle\theta, v_j\rangle^2 \asymp j^{-(a \nu + 1)}$, a power-law signal condition widely used in theoretical studies of scaling laws \cite{cui2021generalization,lin2024scaling,bordelon2024dynamical,defilippis2024dimension,atanasov2026scaling,wu2026improved}. Such power-law behavior is also supported by empirical observations of feature spectra and signal on real datasets \cite{cui2021generalization,bordelon2022learning,bordelon2024dynamical}.

We restrict to $\nu > 1$ in the instance-wise analysis while allowing $\nu = 1$ in the minimax formulation. Indeed, when $\nu = 1$ and the positive eigenvalues are distinct, the two-sided source condition implies $\langle\theta, v_j\rangle^2 \asymp 1 / j$ when $\{ d_i \}$ is strictly decreasing, and hence $\|\theta\|_2^2 \gtrsim \log r$ where $r := \operatorname{rank}(D)$, which diverges when the rank $r$ grows. For $\nu > 1$, the two-sided source condition ensures that the signal component in the range of $D$ has uniformly bounded norm for the covariance families considered in \Cref{sec:comparison_optimality} (see \Cref{app:two-sided_source}).

We are now ready to state the spectral instance theorem.

\begin{theorem}[Spectral instance optimality]
\label{thm:optimal_spectral_rate}
Fix $\nu > 1$. Suppose that $\Sigma = D + c_n I_p$ with $c_n \to 0$ as $n, p \to \infty$, and that the latent covariance matrix $D$ satisfies \Cref{ass:effective_dimension,ass:latent_complexity} with $\cD = \{D\}$. Assume that the latent signal satisfies \Cref{ass:two-sided-source}.

Then the optimal risk over all deterministic measurable spectral filters satisfies
\begin{equation*}
    \inf_{f_n \in \mathcal S} R_n(f_n)
    \gtrsim
    \bar r_{\str}(D, c_n) + \bar r_{\per}(D, c_n, \theta).
\end{equation*}
Moreover, the spectral filter $f_n^\star$ in \eqref{eq:me_proposed_estimator} with order $q$ satisfying $2q > \nu$ and tuning parameter ${\lambda_n = A \max\{t_{D, n}, c_n\}}$ for a sufficiently large fixed constant $A \ge 2$ satisfies
\begin{equation*}
    R_n(f_n^\star)
    \lesssim
    \bar r_{\str}(D, c_n) + \bar r_{\per}(D, c_n, \theta).
\end{equation*}
Therefore we have
\begin{equation*}
    \inf_{f_n \in \mathcal S} R_n(f_n)
    \asymp
    \bar r_{\str}(D, c_n) + \bar r_{\per}(D, c_n, \theta).
\end{equation*}
\end{theorem}

An analogous optimal rate characterization therefore holds in the instance-wise setting under a two-sided source condition. For spectral estimators, the difficulty of learning the unknown population eigendirections persists even at a fixed covariance--signal pair, since these estimators operate on the empirical covariance. By orthogonal equivariance, any spectral estimator has the same risk at the original instance and at all its jointly rotated versions. Therefore, a lower bound on its worst-case risk over these rotated instances also gives a lower bound on its risk at the original instance. This allows us to use a rotation-based testing construction analogous to that used in the minimax analysis. In fact, the minimax noise functional is precisely the supremum of the instance noise functional over the source ball:
\begin{equation*}
    r_{\per}(D, c_n)
    = \sup_{\theta \in \mathcal B_\nu(R, D)}
    \bar r_{\per}(D, c_n, \theta).
\end{equation*}

We note that the minimax noise functional involves a maximum over the latent eigendirections, whereas its instance-wise counterpart involves a sum weighted by the signal energy along these directions. Even at the same smoothness level $\nu$, the two functionals can therefore have different rates. For example, for polynomially
decaying spectra, the summation gives rise to an additional logarithmic factor at $\nu=2$ in the instance-wise rate (\Cref{cor:polynomial-learning}).

\section{Examples of covariance classes and measurement precision}
\label{sec:comparison_optimality}

We specialize the general optimality results to four standard covariance families: polynomial, exponential, Gaussian decay, and finite rank spectra, summarized in \Cref{tab:covariance_class}. The verification of \Cref{ass:effective_dimension,ass:latent_complexity} for these families is in \Cref{app:covariance_verification}. For each family, we characterize the optimal learning rates under the minimax and spectral instance formulations and derive the measurement precision required to preserve the corresponding error-free learning rates, both relative to the noisy-feature Bayes predictor (see \eqref{eq:excess_risk_bayes}) and relative to the clean oracle (see \eqref{eq:excess_risk_clean_oracle}). Throughout this section, we assume $c_n \to 0$.

In \Cref{tab:covariance_class}, $d_j \asymp \rho_j$ means that $C_d^-\rho_j \le d_j \le C_d^+\rho_j$ for fixed constants ${0 < C_d^-\le C_d^+< \infty}$, uniformly over $n$ and all matrices in the same class. For the finite rank family, write $r(D) := \operatorname{rank}(D) \ge 1$ and set $d_j = 0$ for $j > r(D)$. We assume that the maximum rank is uniformly bounded over $n$:
\begin{equation*}
    \bar r_n := \sup_{D \in \cD_{\fin}} r(D),
    \qquad
    r_{\max} := \sup_n \bar r_n < \infty.
\end{equation*}

\begin{table}[!t]
\centering
\caption{Examples of covariance families that satisfy
\Cref{ass:effective_dimension,ass:latent_complexity}.}
\begin{tabular}{@{}lllll@{}}
    \toprule
    Covariance spectra & Class & Positive eigenvalues & Fixed parameter & Index range \\
    \midrule
    Polynomial
        & $\mathcal D_{\pow}$
        & $d_j \asymp j^{-a}$
        & $a > 1$
        & $1 \le j \le p$ \\
    Exponential
        & $\mathcal D_{\exp}$
        & $d_j \asymp e^{-\eta j}$
        & $\eta > 0$
        & $1 \le j \le p$ \\
    Gaussian decay
        & $\mathcal D_{\gau}$
        & $d_j \asymp e^{-\eta j^2}$
        & $\eta > 0$
        & $1 \le j \le p$ \\
    Finite rank
        & $\mathcal D_{\fin}$
        & $d_j \asymp 1$
        & $r_{\max}$
        & $1 \le j \le r(D)$ \\
    \bottomrule
\end{tabular}
\label{tab:covariance_class}
\end{table}

\subsection{Polynomial decay spectra}
\label{sec:polynomial-rates}

First, consider the polynomial covariance family with ${C_d^-j^{-a} \le d_j \le C_d^+j^{-a}}$ for a fixed $a > 1$. For this family, we obtain the following specialization from \Cref{thm:minimax_matching,thm:optimal_spectral_rate}.

\begin{corollary}[Rates for polynomial decay]
\label{cor:polynomial-learning}
For the polynomial covariance family, the minimax risk and the optimal spectral risk for a fixed $D \in \cD_{\pow}$ and signal $\theta$ that follows the two-sided source condition \eqref{eq:me_two_sided_source} satisfy, respectively,
\begin{align*}
    \cR_n^\star(\cD_{\pow}, c_n, \nu, R)
    &\asymp
    n^{-\frac{a \nu}{a \nu + 1}}
    +
    \begin{cases}
        c_n^\nu, & 1 \leq \nu < 2,\\
        c_n^2, \hphantom{\log(e / c_n)} & \nu \geq 2,
    \end{cases}
    \\*[4pt]
    \cR_{\spec, n}^\star(D, \theta, c_n)
    &\asymp
    n^{-\frac{a \nu}{a \nu + 1}}
    +
    \begin{cases}
        c_n^\nu, & 1 < \nu < 2,\\
        c_n^2 \log(e / c_n), & \nu = 2,\\
        c_n^2, & \nu > 2.
    \end{cases}
\end{align*}

For a sufficiently large fixed $A$, the estimator in \eqref{eq:me_proposed_estimator} attains both rates with
\begin{equation*}
    \lambda_n = A \max\biggl\{\Bigl(\frac{\sigma_0^2}{n}\Bigr)^{a / (a \nu + 1)},\,c_n\biggr\}.
\end{equation*}
\end{corollary}

We briefly explain how these rates follow from \Cref{sec:main_results}, with the full proof in \Cref{app:proof_covariance_corollaries}. For small $t$ before the count $N_{D}(t)$ saturates at $p$, we have ${N_D(t) \asymp t^{-1 / a}}$. Consequently, the crossover scales satisfy ${t_n \asymp t_{D, n} \asymp n^{-a / (a \nu + 1)}}$ (see \eqref{eq:clean-crossover-scale}).

When $c_n \le t_n$, \Cref{lem:clean-crossover} shows that $r_{\str}(D, c_n) \asymp t_n^\nu \asymp n^{-a \nu / (a \nu + 1)}$, which is the classical source-capacity minimax rate in the nonparametric regression literature for polynomial decay covariance without measurement noise \citep{caponnetto2007optimal, blanchard2018optimal}. When $c_n > t_n$, $r_{\str}(D, c_n)$ is bounded above by the error-free learning rate $n^{-a \nu / (a \nu + 1)}$, but the noise functional already dominates the latent functional. In this regime, the minimax noise functional $r_{\mathrm{noise}}(D, c_n)$ is of order $c_n^{\min\{\nu, 2\}}$. Thus, increasing the signal smoothness beyond $\nu = 2$ does not improve this contribution.

For spectral instance learning, the two-sided source condition implies $d_i \langle\theta, v_i\rangle^2 \asymp i^{-(a \nu + 1)}$. The resulting optimal rate agrees with the minimax rate except for an additional logarithmic factor in the measurement error contribution at $\nu = 2$. At $\nu=2$, the contribution of each eigendirection with $d_j>c_n$ to the instance noise functional is of order $c_n^2/j$. The logarithmic factor thus arises from summing over these eigendirections.

\paragraph{Role of thresholding.} In the absence of measurement error, ordinary iterated Tikhonov regularization with sufficient qualification achieves the minimax rate $n^{-a \nu / (a \nu + 1)}$ for polynomially decaying spectra \cite{blanchard2018optimal, lin2020optimal}. However, with the presence of measurement error, the following proposition shows that it can be suboptimal even with optimal deterministic tuning for each $D$.

\begin{proposition}[Lower bound for unthresholded iterated Tikhonov]
\label{prop:unthresholded_lower_bound}
Consider the polynomial decay family with $a > 1$ and fix $\nu \ge 1$ and $R > 0$. For fixed $q \ge 1$, let $\widehat\beta_{q, \lambda}$ denote the unthresholded iterated Tikhonov estimator with response function ${H_{q, \lambda}(t) = 1 - [\lambda / (t + \lambda)]^q}$. Then, uniformly over $D \in \mathcal D_{\pow}$,
\begin{equation*}
    \inf_{\lambda > 0}
    \sup_{\substack{
        \theta \in \mathcal B_\nu(R, D),\\
        P_\varepsilon \in \cE_n(\sigma_0^2)}}\;
     R_n(
        \widehat\beta_{q, \lambda};
        D, \theta, c_n)
    \gtrsim
    n^{-\frac{a \nu}{a \nu + 1}}
    + c_n^{\frac{2 \nu}{\nu + 2}}.
\end{equation*}
\end{proposition}

Since $2 \nu / (\nu + 2) < \min\{\nu, 2\}$, the unthresholded estimator is rate-suboptimal whenever $c_n^{2 \nu / (\nu + 2)}$ dominates the clean learning rate. The suboptimality comes from the variance contributed by the nearly isotropic spectral bulk of $\Sigma$, where the latent covariance eigenvalues are dominated by the measurement error scale $c_n$. Thresholding suppresses this variance contribution at the expense of additional bias, but this bias cost is sufficiently small to preserve the optimal learning rate.

\subsection{Measurement precision to retain clean learning rates for polynomial decay}
\label{sec:total-prediction}

\begin{figure}[!t]
    \centering
    \includegraphics[width=0.9\linewidth]{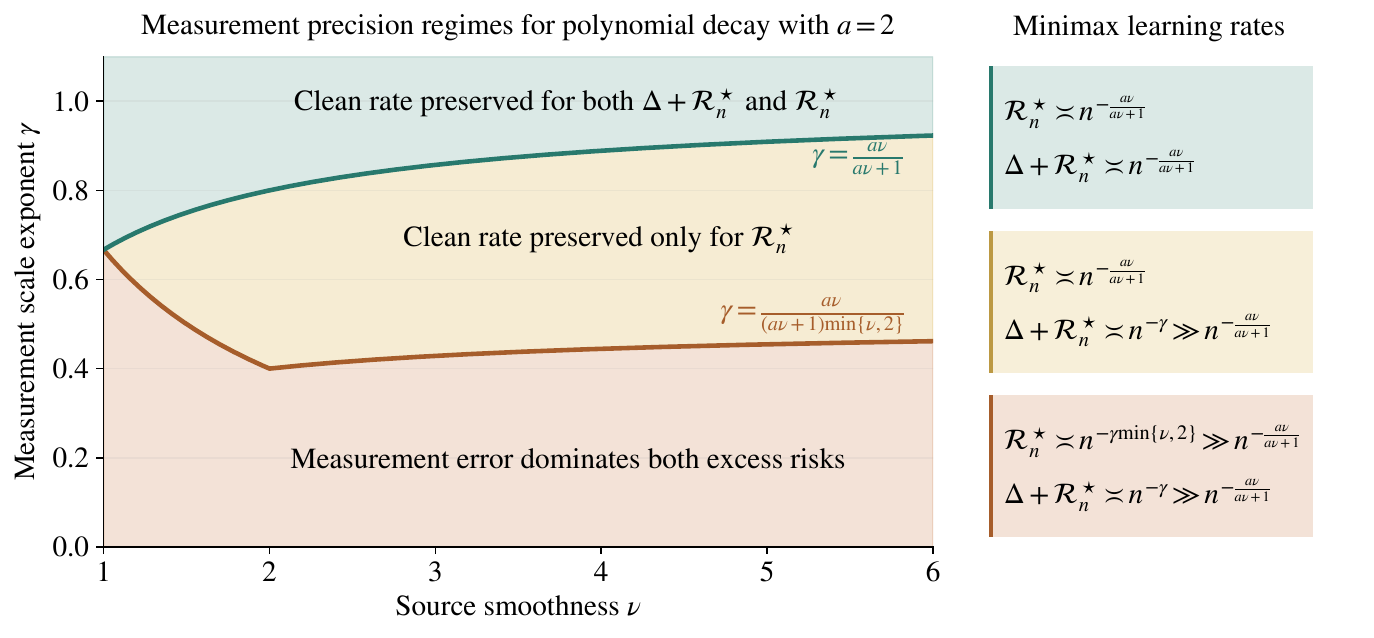}
    \caption{Phase transitions in minimax learning rates for
    polynomially decaying spectra $d_j \asymp j^{-a}$ with $a = 2$
    and measurement error level $c_n \asymp n^{-\gamma}$ where $\gamma \ge 0$ is the noise scale exponent.}
    \label{fig:precision_phase}
\end{figure}

By \eqref{eq:me_prediction_decomposition} and \eqref{eq:excess_risk_clean_oracle}, the excess risk relative to the clean oracle decomposes as
\begin{equation*}
    \E\bigl(y_{\mathrm{test}} - x_{\mathrm{test}}^\top \widehat\beta\bigr)^2 - \sigma_0^2
    = \underbrace{c_n \theta^\top D(D + c_n I_p)^\dagger \theta\vphantom{\|\widehat\beta - \beta\|_\Sigma^2}}_{\Delta}
    + \underbrace{\E\|\widehat\beta - \beta\|_\Sigma^2}_{R_n(\widehat\beta; D, \theta, c_n)}.
\end{equation*}

For polynomial spectra, the irreducible loss term $\Delta$ has order $\Theta(c_n)$ in both the worst-case source ball and two-sided instance setting. Thus from \Cref{cor:polynomial-learning}, the irreducible measurement loss dominates the noise contribution $\tilde O(c_n^{\min(\nu, 2)})$ in the optimal excess risk $R_n^{*}$, except when $\nu = 1$ where they are at the same order.

\begin{corollary}[Excess risk relative to the clean oracle]
\label{cor:polynomial-total}
Under the respective assumptions of \Cref{cor:polynomial-learning}, the minimax and spectral instance rates relative to the clean oracle coincide.
\begin{equation*}
    \begin{aligned}
        \inf_{\widehat\beta}
        \sup_{\substack{
            D \in \mathcal D_{\pow}\\
            \theta \in \mathcal B_\nu(R, D),\;
            P_\varepsilon \in \mathcal E_n(\sigma_0^2)
        }}\;
        \bigl\{
            \Delta +
            R_n(\widehat\beta; D, \theta, c_n)
        \bigr\}
        &\asymp
        n^{-a \nu / (a \nu + 1)} + c_n, \\*[4pt]
        \inf_{f_n \in \mathcal S}
        \bigl\{
            \Delta +
            R_n(\widehat\beta_{f_n}; D_n, \theta_n, c_n)
        \bigr\}
        &\asymp
        n^{-a \nu / (a \nu + 1)} + c_n.
    \end{aligned}
\end{equation*}
The estimator and tuning from \Cref{cor:polynomial-learning} attain both rates.
\end{corollary}

By \Cref{cor:polynomial-learning,cor:polynomial-total}, the error-free minimax rate is preserved if and only if $c_n = O(n^{-\gamma_\star})$. The critical exponent depends on the benchmark.
\begin{equation*}
    \gamma_\star =
    \begin{cases}
    \dfrac{a \nu}{(a \nu + 1) \min\{\nu, 2\}}, & \text{for the Bayes predictor based on noisy covariates}, \\[13pt]
    \dfrac{a \nu}{a \nu + 1}, & \text{for the clean oracle}.
    \end{cases}
\end{equation*}
When $c_n \asymp n^{-\gamma}$, the condition becomes $\gamma \ge \gamma_\star$. \Cref{fig:precision_phase} shows both boundaries for $a = 2$. The lower boundary decreases up to the saturation threshold $\nu = 2$ and increases thereafter.

\subsection{Other covariance families}
\label{sec:other-covariance-rates}

Similarly, we study the consequences of our main results in \Cref{sec:main_results} to other covariance families, including exponential, Gaussian decay, and finite rank. The measurement noise contributions to the rates below are understood to be zero at $c_n = 0$.

\paragraph{Exponential decay.} Consider the exponential decay covariance class $\cD_{\exp}$ with $d_j \asymp e^{-\eta j}$ for a fixed $\eta > 0$. We have the following specialization.

\begin{corollary}[Rates for exponential decay]
\label{cor:exponential-learning}
For the exponential covariance family, the minimax risk and the optimal spectral risk for a fixed $D \in \cD_{\exp}$ and signal $\theta$ that follows the two-sided source condition \eqref{eq:me_two_sided_source} satisfy, respectively,
\begin{align*}
    \cR_n^\star(\cD_{\exp}, c_n, \nu, R)
    &\asymp
    \frac{\log n}{n}
    +
    \begin{cases}
        c_n^\nu, & 1 \leq \nu < 2,\\
        c_n^2, \hphantom{\log\!\bigl(e + \log(e / c_n)\bigr)} & \nu \geq 2,
    \end{cases}
    \\*[4pt]
    \cR_{\spec, n}^\star(D, \theta, c_n)
    &\asymp
    \frac{\log n}{n}
    +
    \begin{cases}
        c_n^\nu / \log(e / c_n), & 1 < \nu < 2,\\
        c_n^2 \log\!\bigl(e + \log(e / c_n)\bigr), & \nu = 2,\\
        c_n^2, & \nu > 2.
    \end{cases}
\end{align*}
For a sufficiently large fixed $A$, the estimator in \eqref{eq:me_proposed_estimator} attains both rates with
\begin{equation*}
    \lambda_n = A \max\biggl\{\Bigl(\frac{\sigma_0^2 \log n}{\eta n}\Bigr)^{1 / \nu},\,c_n\biggr\}.
\end{equation*}
\end{corollary}

Unlike the polynomial case, the error-free source--capacity learning rate for exponentially decaying spectra is $\log(n) / n$ for every fixed $\nu \geq 1$, which is independent of the signal smoothness in order. Nevertheless, the intrinsic saturation threshold at $\nu = 2$ in the measurement error contribution persists. Our result thus answers, within our framework, the question of sharp minimax rates under stronger source conditions ($\nu > 1$) for exponentially decaying spectra discussed in \citep{dicker2017kernel,blanchard2020kernel}.

As in the polynomial case, the irreducible measurement loss $\Delta$ is of order $c_n$ in both the worst-case source ball and the two-sided instance settings. The measurement precision required to preserve the error-free learning rates can thus be determined as in \Cref{sec:total-prediction}, by comparing the measurement error contributions with the error-free learning rate $\log(n) / n$.

\paragraph{Gaussian decay.} Consider the Gaussian decay covariance class $\cD_{\gau}$ with $d_j \asymp e^{-\eta j^2}$ for a fixed $\eta > 0$. The error-free learning rate is $\sqrt{\log(n)} / n$, which is consistent with the minimax rate over an RKHS ball (i.e., $\nu = 1$) for Gaussian decay spectra with no measurement error \citep{yang2017randomized, zhang2015divide}.

\begin{corollary}[Rates for Gaussian decay]
\label{cor:gaussian-learning}
For the Gaussian decay family, suppose that $c_n \asymp d_{j_n}$ for some $j_n \in [p]$, uniformly over $n$ with $c_n > 0$ and $D \in \cD_{\gau}$. The minimax risk and the optimal spectral risk for a fixed $D \in \cD_{\gau}$ and signal $\theta$ that follows the two-sided source condition \eqref{eq:me_two_sided_source} satisfy, respectively,
\begin{align*}
    \mathcal R_n^\star(\mathcal D_{\gau}, c_n, \nu, R)
    &\asymp
    \frac{\sqrt{\log n}}{n}
    +
    \begin{cases}
        c_n^\nu, & 1 \leq \nu < 2,\\
        c_n^2, \hphantom{/ \sqrt{\log(e / c_n)}} & \nu \geq 2,
    \end{cases}
    \\*[4pt]
    \mathcal R_{\mathrm{spec}, n}^\star(D, \theta, c_n)
    &\asymp
    \frac{\sqrt{\log n}}{n}
    +
    \begin{cases}
        c_n^\nu / \sqrt{\log(e / c_n)}, & 1 < \nu < 2,\\
        c_n^2 \log\log(e^e / c_n), & \nu = 2,\\
        c_n^2, & \nu > 2.
    \end{cases}
\end{align*}

For a sufficiently large fixed $A$, the estimator in \eqref{eq:me_proposed_estimator} attains both rates with
\begin{equation*}
    \lambda_n = A \max\biggl\{\Bigl(\frac{\sigma_0^2 \sqrt{\log n}}{\sqrt{\eta}\,n}\Bigr)^{1 / \nu},\,c_n\biggr\}.
\end{equation*}
\end{corollary}

\paragraph{Finite rank.} We have $d_j \asymp 1$ for $1 \le j \le r(D)$ and $d_j = 0$ otherwise. Without measurement error, the problem is parametric on the latent subspace. The classical rates are $\bar r_n / n$ in the minimax setting and $r(D) / n$ for a fixed instance \citep{yang2017randomized}.

\Needspace{6\baselineskip}
\begin{corollary}[Rates for finite rank]
\label{cor:finite-rank-learning}
The minimax risk and the optimal spectral risk for a fixed admissible covariance--signal sequence satisfy, respectively,
\begin{equation*}
    \cR_n^\star(\cD_{\fin}, c_n, \nu, R)
    \asymp \frac{\bar r_n}{n} + c_n^2,
    \qquad
    \cR_{\spec, n}^\star(D, \theta, c_n)
    \asymp \frac{r(D)}{n} + c_n^2.
\end{equation*}
For a sufficiently large fixed $A$, the estimator in \eqref{eq:me_proposed_estimator} attains the corresponding rates with
\begin{equation*}
    \lambda_n = A \max\biggl\{\Bigl(\frac{\sigma_0^2 r_n}{n}\Bigr)^{1 / \nu},\,c_n\biggr\},
\end{equation*}
where $r_n = \bar r_n$ for minimax learning and $r_n = r(D)$ for spectral instance learning.
\end{corollary}

\textbf{Remark.} The covariance families considered in this section are illustrative rather than exhaustive. Our general results also apply to general exponential spectra of the form $d_j \asymp \exp(-\eta j^\kappa)$ for fixed $\eta, \kappa > 0$, as well as polynomially decaying spectra with logarithmic term of the form $d_j \asymp j^{-a}(\log(j))^{-b}$ for fixed $a > 1$ and $b \in \RR$, since these families satisfy both \Cref{ass:latent_complexity,ass:effective_dimension}. We omit the explicit rate calculations for these families.

\section{Proof outlines}
\label{sec:proof_outlines}

In this section, we outline the proofs of our main results. Throughout, we separate the contributions of the latent covariance $D$ and the isotropic measurement error $c_n I_p$.

\subsection{Lower bounds}

\paragraph{Minimax lower bound.} To prove \Cref{thm:general_lower_bound}, we combine two testing constructions, one for each term in the lower bound.

First, for the latent functional $r_{\str}$, we fix the covariance spectrum and eigenbasis and take the response noise to be Gaussian. The minimax risk for this restricted problem is a lower bound on $\cR_n^{\star}(\cD, c_n, \nu, R)$. Fix a threshold $t > 0$ and let ${m = N_D(t) =|\{j : d_j \ge t\}|}$. For $m > 0$, we construct an Assouad hypercube of $2^m$ signals supported on these $m$ coordinates. Only the signs of the signal coordinates vary across the vertices. We set the magnitudes so that neighboring regression vectors are $2h$ apart in the $\Sigma$-norm, with $h$ subject to the two constraints
\begin{equation*}
    h^2 \le \frac{R^2 t^{\nu + 1}}{m(t + c_n)},
    \qquad
    h^2 \le \frac{\sigma_0^2}{16n}.
\end{equation*}
The first constraint keeps all signals in the source ball. The second ensures that neighboring hypotheses are hard to distinguish. Indeed, the conditional Gaussian law of $y$ given $X$ bounds their Kullback--Leibler (KL) divergence by ${2n h^2 / \sigma_0^2 \le 1 / 8}$. Taking the largest admissible $h$ and applying Assouad's lemma yields
\begin{equation*}
    \cR_n^\star \gtrsim m h^2 \asymp
    \min\biggl\{
        R^2 \frac{t^{\nu + 1}}{t + c_n},
        \frac{\sigma_0^2 m}{n}
    \biggr\}.
\end{equation*}
Taking the supremum over $t > 0$ gives the latent term in \Cref{thm:general_lower_bound}.

Second, for the noise term in \Cref{thm:general_lower_bound}, we vary the covariance eigenbasis across hypotheses. Fix an active direction $k$ with $d_k > 0$ and construct the latent signal on this coordinate only. Let $m = |\{j \ne k : d_j \le c_n\}|$ be the number of tail eigendirections, excluding $k$, with eigenvalues at or below the measurement noise scale. The bound is trivial if $m = 0$ or $c_n = 0$. For $m \ge 2$, we jointly rotate the covariance and signal toward $M$ well-separated directions in this tail subspace, with $\log M \gtrsim m$. Joint rotation preserves the source ball constraint. Since the tail eigenvalues of $D + c_n I_p$ are of order $c_n$, we can choose the angle to keep the KL divergence small relative to $\log M$. Fano's inequality for $m \ge 2$ and Le Cam's two-point bound for $m = 1$ give
\begin{equation*}
    \cR_n^\star
    \gtrsim
    \min\Bigl\{1, \frac{m}{n}\Bigr\} R^2
    \frac{c_n^2 d_k^{\nu + 1}}
         {(c_n + d_k)^3}.
\end{equation*}
Maximizing over $k$ produces the noise term in \Cref{thm:general_lower_bound}.

\paragraph{Spectral instance lower bound.} In \Cref{thm:optimal_spectral_rate}, the covariance and signal are fixed, and we compare all deterministic spectral estimators $f_n \in \mathcal S$.

For $V \in \mathsf O(p)$, let $\widetilde X = XV$ and $\widetilde S = V^\top SV$. Since $f_n(\widetilde S) = V^\top f_n(S) V$, we have
\begin{gather*}
    \widetilde\beta_{f_n}
    := f_n(\widetilde S) \frac{\widetilde X^\top y}{n}
    = V^\top f_n(S) \frac{X^\top y}{n}
    = V^\top \widehat\beta_{f_n},\\
    \|\widetilde\beta_{f_n} - V^\top \beta\|_{V^\top \Sigma V}^2
    = \|V^\top(\widehat\beta_{f_n} - \beta)\|_{V^\top \Sigma V}^2
    = \|\widehat\beta_{f_n} - \beta\|_\Sigma^2.
\end{gather*}
Thus joint orthogonal rotations of the covariance and signal preserve the prediction risk. Taking the columns of $V$ to be the eigenvectors in \Cref{ass:two-sided-source}, we may assume that $\Sigma$ is diagonal.

For a given spectral estimator, write $G = G_n(S) = S f_n(S)$. The bias--variance decomposition gives
\begin{equation*}
    R_n(f_n) = \EE_X \biggl[
    \underbrace{\beta^\top(I - G) \Sigma(I - G) \beta\vphantom{\frac{\tau^2}{n}}}_{B_X(f_n)}
    +
    \underbrace{\frac{\tau^2}{n} \tr\bigl(\Sigma S^\dagger G^2\bigr)}_{V_X(f_n)}
    \biggr].
\end{equation*}

Assuming finite risk, we define $g_i := \E[e_i^\top G e_i]$ (see the proof of \Cref{prop:structured_lower_instance}). By the column sign symmetry of $X$, averaging $B_X(f_n)$ over all column sign changes cancels the cross terms in $\beta$. Applying Jensen's inequality to the diagonal terms in the bias and the Cauchy--Schwarz inequality to the variance, we obtain
\begin{equation*}
    \E B_X(f_n) \ge \sum_{i = 1}^p (c_n + d_i) \beta_i^2(1 - g_i)^2,
    \qquad
    \E V_X(f_n) \ge \frac{\tau^2}{n} \sum_{i = 1}^p g_i^2.
\end{equation*}
Minimizing the sum of these bounds over each $g_i$ yields
\begin{equation*}
    R_n(f_n)
    \ge
    \sum_{i = 1}^p
    \frac{(c_n + d_i) \beta_i^2(\tau^2 / n)}
         {(c_n + d_i) \beta_i^2 + \tau^2 / n}.
\end{equation*}
For each $d_i > 0$, we have $\beta_i^2 = d_i^2 \theta_i^2 / (c_n + d_i)^2$. Restricting the sum to the coordinates with $d_i \ge t > 0$ and using the lower bound in the two-sided source condition gives
\begin{equation*}
    R_n(f_n)
    \gtrsim
    \min\biggl\{
        \frac{t^{\nu + 1}}{t + c_n},
        \frac{\sigma_0^2 N_D(t)}{n}
    \biggr\},
\end{equation*}
and taking the supremum over $t$ gives the latent contribution to the instance lower bound.

For the noise contribution, we exploit the orthogonal equivariance of spectral estimators to extend the rotation-based testing construction used in the minimax proof above. Although the covariance--signal pair is fixed, the risk of a spectral estimator is identical over all jointly rotated versions of this pair. Unlike the minimax construction, where the signal is chosen along a single population eigenvector, here we fix the signal and jointly rotate the covariance and signal along an arbitrary unit direction $w$ toward a packing of directions in the tail eigenspace that are orthogonal to both $w$ and $\beta$.

Suppose $c_n > 0$ and let $m$ denote the dimension of the tail subspace restricted to directions orthogonal to both $w$ and $\beta$. For $m \ge 2$, choosing the rotation angle appropriately and applying Fano's inequality yields
\begin{equation*}
    R_n(f_n)
    \gtrsim
    \min\Bigl\{1, \frac{m}{n}\Bigr\}
    c_n^2 \frac{(w^\top \beta)^2}{w^\top \Sigma w}.
\end{equation*}
Optimizing over the rotation direction, with the optimum attained at $w \propto \Sigma^{-1} \beta$ when $\beta \ne 0$, gives the desired quadratic functional $c_n^2 \beta^\top \Sigma^{-1} \beta$, up to the factor $\min\{1, m / n\}$. As in the minimax analysis, under our spectral assumptions, the tail subspace has dimension of order $n$ whenever the noise contribution dominates the latent contribution. Otherwise, the lower bound on the latent contribution is sufficient.

\subsection{Upper bounds}

The minimax and spectral instance upper bounds use the same thresholded iterated Tikhonov estimator in \eqref{eq:me_proposed_estimator}. For a sufficiently large fixed $A$, we set
\begin{equation*}
    \lambda_n = A \max\{\bar t_n, c_n\},
    \qquad
    \bar t_n =
    \begin{cases}
        t_n & \text{for the minimax bound},\\
        t_{D, n} & \text{for the spectral instance bound}.
    \end{cases}
\end{equation*}
We choose the order $q$ so that $2q > \nu$, which gives the filter sufficient qualification to exploit the source smoothness \cite{beugnot2021beyond}. We use this condition to control the squared bias uniformly over the source ball (\Cref{lem:upper-sum-bounds}) and at a fixed signal satisfying the two-sided source condition (\Cref{lem:instance-upper-sum-bounds}).

By orthogonal equivariance of the proposed estimator, we may again assume that $D$ is diagonal. Define the regularized population and sample covariance matrices and their normalized difference by
\begin{equation*}
    P = \Sigma + \lambda_n I_p,
    \qquad
    Q = S + \lambda_n I_p,
    \qquad
    \Gamma = P^{-1 / 2}(S - \Sigma) P^{-1 / 2}.
\end{equation*}
A regularized covariance concentration bound \citep{koltchinskii2017concentration} gives $\|\Gamma\|_{\op} \le 1 / 2$ with exponentially high probability. The unthresholded response in \Cref{sec:proposed_estimator} satisfies ${1 - H_{q, \lambda_n}(x) = [\lambda_n / (x + \lambda_n)]^q}$. We therefore decompose the residual of the proposed estimator as
\begin{equation*}
    I_p - G_n^*(S)
    = \lambda_n^q Q^{-q} + h(S),
    \qquad
    h(x) := \ind_{\{x < b c_n\}} H_{q, \lambda_n}(x).
\end{equation*}

We first compare the unthresholded residual $\lambda_n^q Q^{-q}$ with its population counterpart $\lambda_n^q P^{-q}$. On the event $\|\Gamma\|_{\op} \le 1 / 2$, a $q$-order expansion controls their difference (\Cref{lem:q_concentration}). The population residual is bounded using the source condition, while the additional error caused by replacing $P$ with $Q$ is controlled by the sum of the latent and noise functionals. Consequently, the bias of the unthresholded iterated Tikhonov estimator is bounded by the sum of the latent and measurement error contributions.

We then control the additional bias due to the discarded part $h$ of the response. When $c_n = 0$, the cutoff discards nothing. For $c_n > 0$, we use the two cases in \Cref{lem:measurement_scale_comparison}. In the first case, covariance concentration at scale $\gamma c_n$ gives ${h(S) \Sigma h(S) \preceq C c_n^2 \Sigma^{-1}}$ on the event $\mathcal E_{c_n}$. Thus the bias due to the discarded signal satisfies
\begin{equation*}
    \beta^{\top} h(S) \Sigma h(S) \beta
    \lesssim
    c_n^2 \beta^\top \Sigma^{-1} \beta = c_n^2 \sum_{i = 1}^p
    \frac{\beta_i^2}{c_n + d_i} = c_n^2 \sum_{i = 1}^p
    \frac{d_i^2 \theta_i^2}{(c_n + d_i)^3}.
\end{equation*}
The last expression is the instance noise functional $\bar r_{\per}(D, c_n, \theta)$. Maximizing it over the source ball gives the minimax noise functional $r_{\per}(D, c_n)$. In the second case, $c_n$ is so small that the bound $\|h\|_\infty \le qb c_n / \lambda_n$ makes the additional bias negligible relative to the latent rate.

The main reason for introducing the cutoff is to control the variance. Since $p\asymp n$, there can be of order $n$ sample eigenvalues at the measurement error scale $c_n$. The cutoff at $bc_n$ removes the contribution from the sample eigenvalues below this threshold. The effective dimension of $D$ gives the variance bound
\begin{equation*}
    \E V_X(f_n^\star)
    \lesssim
    \frac{N_D(\lambda_n)}{n},
\end{equation*}
where the right-hand side is bounded by the latent rate in each setting.

Combining the bias bound for the unthresholded estimator, the additional bias due to the cutoff, and the variance bound gives the matching upper bounds in \Cref{thm:minimax_matching,thm:optimal_spectral_rate}.

\section{Discussion}
\label{sec:discussion}

In this paper, we extend learning under the source--capacity framework to high-dimensional linear regression with measurement error. We characterize statistical optimality under two formulations: the classical minimax formulation in the kernel regression literature \citep{caponnetto2007optimal,blanchard2018optimal} and an instance-wise formulation with comparisons over a broad class of spectral shrinkage estimators. We show that a common thresholded iterated Tikhonov estimator is rate-optimal in both formulations. The resulting rates separate the contributions associated with the latent covariance and the additional isotropic noise component, allowing us to characterize how quickly the measurement error scale must decay with the sample size to preserve the learning rate in the absence of measurement error.

Several extensions remain open. First, our theory assumes Gaussian covariates and measurement noises, which facilitate the analysis of the observed regression model and the spectral properties of the sample covariance matrix. Extending our results to more general covariate distributions would broaden the applicability of the theory. Second, we study the canonical case of an isotropic noise component $c_n I_p$, in which measurement errors across coordinates are uncorrelated and have a common variance. This setting is the cleanest to isolate the effect of measurement noise on the latent feature geometry. A natural and possible next step is to consider anisotropic perturbations that share the eigenbasis of the latent covariance. Finally, our regularization tuning and measurement precision requirements depend on population quantities that are generally unknown in practice, such as the spectral decay exponent $a$ and the target smoothness $\nu$ for polynomially decaying spectra. Estimation of these quantities has been explored in the recent literature on scaling laws through empirical spectral and target alignment profiles \citep{cui2021generalization,bordelon2024dynamical} and random matrix theory-based estimation procedures \citep{wei2022more}. Developing consistent estimators of these parameters in the presence of measurement error, together with data-driven guidelines for measurement precision, remains an important direction for future work.

\section*{Acknowledgments}

We acknowledge partial support from the NSF Grant CCF-2505865 to the Institute for the Foundations of Machine Learning at the University of Texas, Austin. We also thank OpenAI for providing access to GPT models, which assisted with the development, verification and simplification of proofs, Lean formalization, literature searches, and proofreading. We take full responsibility for the paper.

\bibliographystyle{plainnat}
\begingroup \interlinepenalty=10000\relax
\bibliography{references_spectral}
\endgroup

\clearpage

\appendix
\begin{center}
\Large
{\bf \framebox{Supplement}}
\end{center}

\bigskip

This supplement accompanies ``\titletext.'' It provides additional background and proofs of the theoretical results. The organization follows the order of the main text whenever possible.

\addcontentsline{toc}{section}{Supplement}
\startcontents[supplement]

The supplement is organized as follows. \Cref{app:measurement_error} develops the equivalent regression model with noisy covariates and separates excess risk from irreducible measurement loss. \Cref{app:source_condition} relates the finite-dimensional source ball to the classical source condition in kernel regression and further clarifies the two-sided source condition. \Cref{app:covariance_verification} shows that the covariance families in \Cref{sec:comparison_optimality} satisfy those assumptions used in \Cref{sec:main_results}. \Cref{app:minimax_lower_proofs} proves the general minimax lower bound in \Cref{thm:general_lower_bound}. \Cref{app:minimax_upper_proofs} proves the matching minimax upper bound in \Cref{thm:minimax_matching}. \Cref{app:spectral_rate_proofs} proves the spectral instance-optimality characterization in \Cref{thm:optimal_spectral_rate}. \Cref{app:proof_covariance_corollaries} derives the rates for the four covariance families in \Cref{sec:comparison_optimality}. \Cref{app:known_covariance} gives the minimax rate when the latent covariance is known.

\printcontents[supplement]{}{1}{\setcounter{tocdepth}{2}}

\section{Regression under measurement error}
\label{app:measurement_error}

This section derives the observed regression in \eqref{eq:me_observed_regression} and the prediction identity in \eqref{eq:me_prediction_decomposition}.

\begin{proposition}[Regression under measurement error]
\label{prop:regression_ME_app}
Let $\Sigma = D + c_n I_p$. Under \eqref{eq:me_gaussian_design}--\eqref{eq:me_predictive_coefficient}, the data model can be written as
\begin{equation*}
    y = X \beta + \xi,
    \qquad
    \E[\xi \mid X] = 0,
    \qquad
    \operatorname{Cov}(\xi \mid X) = ( \underbrace{\sigma_0^2 + \Delta}_{=: \tau^2}) I_n.
\end{equation*}
Moreover, for any estimator $\widehat\beta(X, y)$ with finite prediction risk, the risk on an independent test pair satisfying \eqref{eq:me_test_moments} is
\begin{equation*}
    \E\bigl(y_{\mathrm{test}} - x_{\mathrm{test}}^\top \widehat\beta\bigr)^2
    = \tau^2 + \E\|\widehat\beta - \beta\|_\Sigma^2.
\end{equation*}
If the response error vector $\varepsilon$ is independent of $(Z, U)$, then $\xi$ is independent of $X$.
\end{proposition}

\begin{proof}[Proof of \Cref{prop:regression_ME_app}]

Recall that $\beta = \Sigma^\dagger D \theta$. For a single observation, the pair $(z, x)$ is jointly Gaussian with $\Cov(z, x) = D$ and $\Cov(x) = \Sigma$. Gaussian conditioning gives $\E[z \mid x] = D \Sigma^\dagger x$, so
\begin{equation*}
    \E[z^\top \theta \mid x]
    =
    x^\top \Sigma^\dagger D \theta
    =
    x^\top \beta.
\end{equation*}

For $i \in [n]$, define $\eta_i := z_i^\top \theta - x_i^\top \beta$ and $\xi_i := \eta_i + \varepsilon_i$. Writing $\eta$ and $\xi$ for the corresponding vectors, we have $y = Z \theta + \varepsilon = X \beta + \xi$. Since the design pairs $(z_i, u_i)$ are independent across $i$, the preceding calculation gives $\E[\eta \mid X] = 0$. Since $X = Z + U$, conditioning both identities in \eqref{eq:me_response_moments} on $X$ gives
\begin{equation*}
    \E[\varepsilon \mid X] = 0
    \qquad \text{and} \qquad
    \E[\varepsilon \varepsilon^\top \mid X] = \sigma_0^2 I_n.
\end{equation*}
Thus $\E[\xi \mid X] = 0$.

We next derive the conditional covariance of $\xi$ given $X$. Gaussian conditioning gives
\begin{align*}
    \Cov(z_i \mid x_i)
    &= D - D \Sigma^\dagger D = c_n D \Sigma^\dagger,\\
    \Var(\eta_i \mid x_i)
    &= \theta^\top \Cov(z_i \mid x_i) \theta
    = c_n \theta^\top D \Sigma^\dagger \theta = \Delta.
\end{align*}
Both identities hold when $c_n = 0$, in which case both quantities vanish. The $\eta_i$ are conditionally independent given $X$, so $\Cov(\eta \mid X) = \Delta I_n$.

Since $\eta$ is a function of $(Z, U)$, the conditional centering in \eqref{eq:me_response_moments} gives
\begin{equation*}
    \E[\eta \varepsilon^\top \mid X]
    = \E\bigl[\eta\,\E[\varepsilon^\top \mid Z, U] \mid X\bigr]
    = 0.
\end{equation*}
Thus
\begin{equation*}
    \Cov(\xi \mid X)
    = \Cov(\eta \mid X) + \Cov(\varepsilon \mid X)
    = (\sigma_0^2 + \Delta) I_n.
\end{equation*}

For the independent test pair, write $y_{\mathrm{test}} = x_{\mathrm{test}}^\top \beta + \xi_{\mathrm{test}}$. The same argument using \eqref{eq:me_test_moments} gives $\E[\xi_{\mathrm{test}} \mid x_{\mathrm{test}}] = 0$ and $\E[\xi_{\mathrm{test}}^2 \mid x_{\mathrm{test}}] = \tau^2$. Conditional on the training data, $\widehat\beta$ is fixed. The cross term vanishes by the conditional centering of $\xi_{\mathrm{test}}$, so
\begin{equation*}
    \E\bigl[(y_{\mathrm{test}} - x_{\mathrm{test}}^\top \widehat\beta)^2
    \mid X, y, x_{\mathrm{test}}\bigr]
    = \tau^2 + \bigl(x_{\mathrm{test}}^\top (\widehat\beta - \beta)\bigr)^2.
\end{equation*}
Averaging over $x_{\mathrm{test}}$ and using $\E[x_{\mathrm{test}} x_{\mathrm{test}}^\top] = \Sigma$ yields
\begin{equation*}
    \E\bigl[(y_{\mathrm{test}} - x_{\mathrm{test}}^\top \widehat\beta)^2
    \mid X, y\bigr]
    = \tau^2 + \|\widehat\beta - \beta\|_\Sigma^2.
\end{equation*}
Averaging over the training data gives \eqref{eq:me_prediction_decomposition}.

Finally, suppose that $\varepsilon$ is independent of $(Z, U)$. Since $(\eta, X)$ is jointly Gaussian and $\E[\eta \mid X] = 0$, we have that $\eta$ is independent of $X$. Moreover, $\varepsilon$ is independent of $(\eta, X)$ because both $\eta$ and $X$ are functions of $(Z, U)$. Consequently, $\xi = \eta + \varepsilon$ is independent of $X$.
\end{proof}

\section{About the source condition}
\label{app:source_condition}

\subsection{Relation to source conditions in nonparametric regression}

In \eqref{eq:latent_source_ball}, we express smoothness in terms of the latent coefficient $\theta$. In nonparametric regression, the classical source condition expresses smoothness in terms of the regression function \citep{bauer2007regularization}. We show that, for the linear kernel, the two formulations yield the same class of functions when the source exponent is $r = \nu / 2$.

Let $K$ be a reproducing kernel on $\mathcal X$ and let $\rho$ denote the marginal distribution of the covariates. The associated integral operator $L_K : L^2(\rho) \to L^2(\rho)$ is defined by
\begin{equation*}
    (L_K f)(x)
    := \EE_{x' \sim \rho}[K(x, x') f(x')]
    = \int_{\mathcal X} K(x, x') f(x')\,d \rho(x').
\end{equation*}

For $r > 0$ and $R > 0$, the classical source condition requires the regression function to belong to the class
\begin{equation*}
    \Omega_{r, R}
    :=
    \bigl\{
    L_K^r g : g \in L^2(\rho),\;
    \|g\|_{L^2(\rho)} \le R
    \bigr\}.
\end{equation*}

We now specialize to the linear kernel $K(z, z') = z^\top z'$ on $\mathbb R^p$ and let $\rho$ denote the distribution of the latent covariate $z$ in \Cref{sec:regression_model}. Recall that $D = \EE[z z^\top] = \sum_{j = 1}^p d_j v_j v_j^\top$, where $v_1, \ldots, v_p$ form an orthonormal eigenbasis of $D$. The reproducing kernel Hilbert space (RKHS) $\mathcal H$ induced by $K$ consists of all linear functions $f_\theta(z) = z^\top \theta$, with $\|f_\theta\|_{\mathcal H} = \|\theta\|_2$.

For each $j$ with $d_j > 0$, define $\psi_j(z) := v_j^\top z / \sqrt{d_j}$. Since $\EE[z z^\top] = D$, these functions are orthonormal in $L^2(\rho)$. Moreover, $v_j^\top z = 0$ almost surely whenever $d_j = 0$. Expanding the linear kernel in the eigenbasis of $D$ therefore gives
\begin{equation*}
    K(z, z') = \sum_{j : d_j > 0} d_j \psi_j(z) \psi_j(z')
\end{equation*}
for $\rho \otimes \rho$-almost every $(z, z')$. By orthonormality, $L_K \psi_j = d_j \psi_j$ for each $j$ with $d_j > 0$, and $L_K$ vanishes on the orthogonal complement of the span of these eigenfunctions. Thus $L_K$ and $D$ have the same nonzero eigenvalues, counted with multiplicity.

Write $\theta = \sum_{j = 1}^p \langle\theta, v_j\rangle v_j$. For $d_j > 0$, we have $v_j^\top z = \sqrt{d_j}\,\psi_j(z)$. Thus, for $\rho$-almost every $z$,
\begin{equation*}
    f_\theta(z)
    = \sum_{j : d_j > 0} \sqrt{d_j}\,\langle\theta, v_j\rangle\,\psi_j(z).
\end{equation*}

Suppose first that $\theta \in \mathcal B_\nu(R, D)$. By \eqref{eq:latent_source_ball}, write $\theta = D^{(\nu - 1) / 2} w$ with $\|w\|_2 \le R$, and let $w_j = \langle w, v_j\rangle$. For each $j$ with $d_j > 0$, the coefficient of $f_\theta$ along $\psi_j$ is
\begin{equation*}
    \langle f_\theta, \psi_j\rangle_{L^2(\rho)}
    = \sqrt{d_j}\,\langle\theta, v_j\rangle
    = \sqrt{d_j}\,d_j^{(\nu - 1) / 2} w_j
    = d_j^{\nu / 2} w_j.
\end{equation*}
Thus, the normalization of the eigenfunctions contributes an additional factor of $\sqrt{d_j}$. Setting $g := \sum_{j : d_j > 0} w_j \psi_j$, we obtain
\begin{equation*}
    f_\theta = L_K^{\nu / 2} g,
    \qquad
    \|g\|_{L^2(\rho)} \le \|w\|_2 \le R.
\end{equation*}
Hence $f_\theta \in \Omega_{\nu / 2, R}$.

Conversely, suppose that $f_\theta \in \Omega_{\nu / 2, R}$. By definition, write $f_\theta = L_K^{\nu / 2} g$ with $\|g\|_{L^2(\rho)} \le R$, and let $w_j = \langle g, \psi_j\rangle_{L^2(\rho)}$ for $d_j > 0$. Comparing the coefficients along $\psi_j$ gives $\sqrt{d_j}\,\langle\theta, v_j\rangle = d_j^{\nu / 2} w_j$, and hence $\langle\theta, v_j\rangle = d_j^{(\nu - 1) / 2} w_j$. Setting $w := \sum_{j : d_j > 0} w_j v_j$, we obtain
\begin{equation*}
    \Pi_D \theta = D^{(\nu - 1) / 2} w,
    \qquad
    \|w\|_2 \le \|g\|_{L^2(\rho)} \le R,
\end{equation*}
where $\Pi_D$ denotes the orthogonal projection onto $\operatorname{range}(D)$ and the norm bound follows from Bessel's inequality.

Since $f_\theta = f_{\Pi_D \theta}$ almost surely, combining the two directions yields
\begin{equation*}
    \Pi_D \theta \in \mathcal B_\nu(R, D)
    \quad\Longleftrightarrow\quad
    f_\theta \in \Omega_{\nu / 2, R}.
\end{equation*}
When $D$ is positive definite, $\Pi_D = I_p$.

At $\nu = 1$, or equivalently $r = 1 / 2$, the Euclidean ball of radius $R$ in coefficient space and the RKHS ball of radius $R$ generate the same class of functions in $L^2(\rho)$. More generally, the two source conditions admit the equivalent representation
\begin{equation}
    \sum_{j : d_j > 0}
    \frac{\langle f_\theta, \psi_j\rangle_{L^2(\rho)}^2}{d_j^\nu}
    =
    \sum_{j : d_j > 0}
    \frac{\langle\theta, v_j\rangle^2}{d_j^{\nu - 1}}
    \le R^2.
    \label{eq:source-weighted}
\end{equation}
Larger values of $\nu$ place greater relative weight on directions associated with smaller positive eigenvalues. In function space, this corresponds to greater smoothness relative to $L_K$. In coefficient space, this corresponds to stronger alignment with the leading eigenspaces of $D$.

\subsection{Consequences of the two-sided source condition}
\label{app:two-sided_source}

We first show that, for polynomial, exponential, and Gaussian spectral decay, the two-sided source condition \eqref{eq:me_two_sided_source} identifies the critical smoothness exponent of the latent signal. We then show that, for all four covariance families in \Cref{sec:comparison_optimality}, the same condition with $\nu > 1$ implies that $\|\Pi_D \theta\|_2$ is uniformly bounded.

\Needspace{6\baselineskip}
\begin{lemma}[Critical smoothness exponent]
\label{lem:critical_smoothness}
Suppose that $D$ has polynomial, exponential, or Gaussian spectral decay as in \Cref{sec:comparison_optimality} and that $\theta$ satisfies the two-sided source condition \eqref{eq:me_two_sided_source} at smoothness $\nu > 1$. For every $1 \leq \nu' < \nu$, there exists a radius $R > 0$, independent of $n$, such that $\theta \in \mathcal B_{\nu'}(R, D)$ for all $n$. For every $\nu' \geq \nu$ and every fixed radius $R > 0$, we have $\theta \notin \mathcal B_{\nu'}(R, D)$ for all sufficiently large $n$.
\end{lemma}

\begin{proof}
For the three spectral decay families, we have $N_D(d_j) \asymp j$ and $d_j \lesssim j^{-a}$ for some fixed $a > 0$. Since $D$ is positive definite in all three cases, the weighted sum in \eqref{eq:source-weighted}, with $\nu$ replaced by $\nu'$, is the squared radius of the smallest source ball at smoothness $\nu'$ containing $\theta$. For $1 \leq \nu' < \nu$, the upper bound in \eqref{eq:me_two_sided_source} gives
\begin{equation*}
    \sum_{j = 1}^p
    \frac{\langle\theta, v_j\rangle^2}{d_j^{\nu' - 1}}
    \lesssim
    \sum_{j = 1}^p \frac{d_j^{\nu - \nu'}}{j}
    \lesssim
    \sum_{j \geq 1} j^{-1 - a(\nu - \nu')}
    < \infty.
\end{equation*}
Thus, a single radius $R$ suffices for all $n$.

For $\nu' \geq \nu$, the lower bound in \eqref{eq:me_two_sided_source} and the uniform boundedness of $\|D\|_{\mathrm{op}}$ give
\begin{equation*}
    \sum_{j = 1}^p
    \frac{\langle\theta, v_j\rangle^2}{d_j^{\nu' - 1}}
    \gtrsim
    \sum_{j = 1}^p \frac{d_j^{\nu - \nu'}}{j}
    \gtrsim
    \sum_{j = 1}^p \frac{1}{j}
    \asymp \log p \to \infty.
\end{equation*}
Thus, for every fixed $R > 0$, the weighted sum exceeds $R^2$ for all sufficiently large $n$, and hence $\theta \notin \mathcal B_{\nu'}(R, D)$.
\end{proof}

\paragraph{Bound on the projected signal norm.} For all four covariance families in \Cref{sec:comparison_optimality}, the upper bound in \eqref{eq:me_two_sided_source} alone implies that $\|\Pi_D \theta\|_2$ is uniformly bounded when $\nu > 1$. Indeed, since ${N_D(d_j) \geq j}$ for every $d_j > 0$, we have
\begin{equation*}
    \|\Pi_D \theta\|_2^2
    =
    \sum_{j : d_j > 0} \langle\theta, v_j\rangle^2
    \lesssim
    \sum_{j : d_j > 0} \frac{d_j^{\nu - 1}}{j}.
\end{equation*}
For the three spectral decay families, $d_j \lesssim j^{-a}$ for some fixed $a > 0$, so the sum is bounded by a constant multiple of $\sum_{j \geq 1} j^{-1 - a(\nu - 1)} < \infty$. For the finite rank family, the sum has at most $r_{\max}$ terms, each uniformly bounded.

\section{Verification of the covariance family assumptions}
\label{app:covariance_verification}

In this section, we verify \Cref{ass:effective_dimension,ass:latent_complexity} for the covariance families considered in \Cref{sec:comparison_optimality}. All constants below are independent of $n$, $p$, and the particular covariance matrix within the corresponding family.

For every $t > 0$ and $j \in [p]$, we have $\tfrac12 \min\{1, d_j / t\} \leq d_j / (d_j + t) \leq \min\{1, d_j / t\}$. Summing separately over the indices with $d_j \geq t$ and those with $d_j < t$ gives
\begin{equation}
    \frac{1}{2} \biggl(N_D(t) + \frac{1}{t} \sum_{d_j < t} d_j\biggr)
    \leq d_{\mathrm{eff}, D}(t)
    \leq N_D(t) + \frac{1}{t} \sum_{d_j < t} d_j.
    \label{eq:deff_counting_basic}
\end{equation}
Thus, to verify \Cref{ass:effective_dimension}, it suffices to show that $\sum_{d_j < t} d_j \lesssim t N_D(t)$ for $0 < t \leq t_1$. When $N_D(t) = p$, the sum is empty.

To identify the crossover scales, it suffices to find $s_n > 0$ such that $N_D(s_n) \asymp n s_n^\nu$ uniformly over the family. Indeed, the same bound then holds for $N_{\mathcal D}(s_n)$. By monotonicity, the defining inequalities in \eqref{eq:clean-crossover-scale} and \Cref{sec:pointwise_spectral} hold at a sufficiently small fixed multiple of $s_n$ and fail at a sufficiently large one. Hence $t_n \asymp t_{D, n} \asymp s_n$.

\paragraph{Polynomial decay.} Suppose $C_d^-j^{-a} \le d_j \le C_d^+j^{-a}$ for $1 \le j \le p$ and some fixed $a > 1$. Since $\operatorname{tr}(D) \lesssim \sum_{j \ge 1} j^{-a} < \infty$ uniformly over the family and $p \to \infty$, \Cref{ass:latent_complexity} holds.

For $0 < t \le C_d^-$, we have $N_D(t) \asymp \min\{p, t^{-1 / a}\}$. Indeed, if $t \le d_p$, then $N_D(t) = p \le (C_d^+/ t)^{1 / a}$. Otherwise, let $m = N_D(t) < p$. Then $d_m \ge t > d_{m + 1}$, so $C_d^-(m + 1)^{-a} < t \le C_d^+m^{-a}$. Since $m \ge 1$, we have $m + 1 \le 2m$ and hence
\begin{equation*}
    \frac{1}{2} \Bigl(\frac{C_d^-}{t}\Bigr)^{1 / a}
    \le N_D(t)
    \le
    \Bigl(\frac{C_d^+}{t}\Bigr)^{1 / a}.
\end{equation*}

To verify \Cref{ass:effective_dimension}, we use $1 / t \le 2^a m^a / C_d^-$, which follows from the lower bound on $t$. An integral comparison gives
\begin{equation*}
    \sum_{j > m} d_j
    \le C_d^+
    \sum_{j > m} j^{-a}
    \le C_d^+
    \int_m^\infty x^{-a}\,d x
    =
    \frac{C_d^+ m^{1 - a}}{a - 1}.
\end{equation*}
Combining the two bounds yields
\begin{equation*}
    \frac{1}{t} \sum_{j > m} d_j
    \le
    \frac{2^a C_d^+}{(a - 1) C_d^-}
    m.
\end{equation*}
Together with \eqref{eq:deff_counting_basic}, this gives
\begin{equation*}
    d_{\mathrm{eff}, D}(t)
    \le
    \biggl(1 + \frac{2^a C_d^+}{(a - 1) C_d^-} \biggr)
    N_D(t).
\end{equation*}
When $N_D(t) = p$, the same bound follows from $d_{\mathrm{eff}, D}(t) \le p$. Thus \Cref{ass:effective_dimension} holds with $t_1 = C_d^-$ and $C_{\mathrm{eff}} = 1 + \frac{2^a C_d^+}{(a - 1) C_d^-}$.

When $N_D(t) < p$, the crossover condition becomes
\begin{equation*}
    t^\nu
    \asymp
    \frac{N_D(t)}{n}
    \asymp
    \frac{t^{-1 / a}}{n}.
\end{equation*}
This suggests $s_n = n^{-a / (a \nu + 1)}$. Since $p \asymp n$, we have $s_n^{-1 / a} = n^{1 / (a \nu + 1)} = o(p)$, so $N_D(s_n) \asymp s_n^{-1 / a} = n s_n^\nu$ uniformly over the family. Hence $t_n \asymp t_{D, n} \asymp s_n$.

\paragraph{Exponential decay.} Suppose $d_j \asymp e^{-\eta j}$ for $1 \le j \le p$ and some fixed $\eta > 0$. Since the geometric series converges, $\operatorname{tr}(D) \lesssim 1$ uniformly over the family, and hence \Cref{ass:latent_complexity} holds.

For all sufficiently small $t > 0$, we have $N_D(t) \asymp \min\{p, \log(e / t)\}$. If $m = N_D(t) < p$, then $d_{m + 1} < t$ and hence
\begin{equation*}
    \sum_{j > m} d_j
    \lesssim \sum_{j = m + 1}^{\infty} e^{-\eta j}
    = \frac{e^{-\eta(m + 1)}}{1 - e^{-\eta}}
    \lesssim d_{m + 1} < t.
\end{equation*}
For $0 < t \le C_d^-e^{-\eta}$, we have $N_D(t) \ge 1$, so \eqref{eq:deff_counting_basic} gives $d_{\mathrm{eff}, D}(t) \lesssim N_D(t) + 1 \lesssim N_D(t)$. This verifies \Cref{ass:effective_dimension}.

When $N_D(t) < p$, the crossover condition becomes
\begin{equation*}
    t^\nu
    \asymp \frac{N_D(t)}{n}
    \asymp \frac{\log(e / t)}{n}.
\end{equation*}
Taking $s_n = \bigl(\frac{\log n}{n}\bigr)^{1 / \nu}$ gives $\log(e / s_n) \asymp \log n = o(p)$ and hence $N_D(s_n) \asymp n s_n^\nu$ uniformly over the family. It follows that $t_n \asymp t_{D, n} \asymp s_n$.

\paragraph{Gaussian decay.} Suppose $d_j \asymp e^{-\eta j^2}$ for $1 \le j \le p$ and some fixed $\eta > 0$. Since $e^{-\eta j^2} \le e^{-\eta j}$ for $j \ge 1$, the same trace bound verifies \Cref{ass:latent_complexity}.

For all sufficiently small $t > 0$, we have $N_D(t) \asymp \min\{p, \sqrt{\log(e / t)}\}$. If $m = N_D(t) < p$, then $d_{m + 1} < t$. Since the ratio of successive terms of $e^{-\eta j^2}$ is at most $e^{-\eta}$, we obtain
\begin{equation*}
    \sum_{j > m} d_j
    \lesssim \sum_{j = m + 1}^{\infty} e^{-\eta j^2}
    \le \frac{e^{-\eta(m + 1)^2}}{1 - e^{-\eta}}
    \lesssim d_{m + 1} < t.
\end{equation*}
For $0 < t \le C_d^-e^{-\eta}$, \eqref{eq:deff_counting_basic} again gives $d_{\mathrm{eff}, D}(t) \lesssim N_D(t)$, verifying \Cref{ass:effective_dimension}.

When $N_D(t) < p$, the crossover condition becomes
\begin{equation*}
    t^\nu
    \asymp \frac{N_D(t)}{n}
    \asymp \frac{\sqrt{\log(e / t)}}{n}.
\end{equation*}
Taking $s_n = \bigl(\frac{\sqrt{\log n}}{n}\bigr)^{1 / \nu}$ gives $\sqrt{\log(e / s_n)} \asymp \sqrt{\log n} = o(p)$ and hence $N_D(s_n) \asymp n s_n^\nu$ uniformly over the family. It follows that $t_n \asymp t_{D, n} \asymp s_n$.

\paragraph{Finite rank.} Since $\operatorname{tr}(D) \lesssim r(D) \le r_{\max}$ uniformly over the family, \Cref{ass:latent_complexity} holds. For $0 < t \le C_d^-$, we have $d_{\mathrm{eff}, D}(t) \le N_D(t) = r(D)$, which verifies \Cref{ass:effective_dimension}. The minimax and fixed instance crossover scales satisfy
\begin{equation*}
    t_n \asymp \biggl(\frac{\sigma_0^2 \bar r_n}{R^2 n}\biggr)^{1 / \nu},
    \qquad
    t_{D, n} \asymp \biggl(\frac{\sigma_0^2 r(D)}{n}\biggr)^{1 / \nu}.
\end{equation*}

\section{Proof of \Cref{thm:general_lower_bound}}
\label{app:minimax_lower_proofs}

\subsection{Proof of \Cref{thm:general_lower_bound}}

The proof of \Cref{thm:general_lower_bound} consists of two parts, corresponding to the two terms in the lower bound: a lower bound for the clean component (\Cref{prop:general_minimax_clean}) and a lower bound for the noisy isotropic component (\Cref{prop:general_minimax_floor}). Throughout the proof of \Cref{thm:general_lower_bound}, $n$ and $p$ are arbitrary positive integers.

\begin{proposition}[Latent minimax lower bound]
\label{prop:general_minimax_clean}
    Fix $\nu \ge 1$, $R > 0$ and $\bar c < \infty$. There exists a constant $C > 0$, depending only on the fixed parameters, such that the following bound holds for every $0 \le c_n \le \bar c$:
    \begin{align}
        \label{eq:general_minimax_clean}
         \mathcal R_n^*(\mathcal D, c_n, \nu, R) \geq C \sup_{D \in \mathcal D}
        \sup_{t > 0}
        \min\biggl\{
        R^2 \frac{t^{\nu + 1}}{t + c_n},
        \frac{\sigma_0^2 N_D(t)}{n}
        \biggr\}.
    \end{align}
\end{proposition}

\begin{proof}[Proof of \Cref{prop:general_minimax_clean}]

Write $c = c_n$ for brevity. First, fix $\Sigma = D + c I_p$ for some $D \in \mathcal D$ with eigenbasis $V = I_p$, which is without loss of generality since $\mathcal D$ is closed under orthogonal conjugation. Thus $\Sigma$ is diagonal with entries $c + d_j$ for $j \in [p]$. The minimax risk for this fixed covariance is clearly a lower bound for $\mathcal R_n^*(\mathcal D, c, \nu, R)$.

Since Gaussian response noise $\varepsilon \sim \mathcal N(0, \sigma_0^2)$ is a special case of the admissible noise class, the minimax risk over the general class is lower bounded by the corresponding minimax risk under Gaussian noise. We may therefore restrict to Gaussian noise and further lower bound the risk as follows.

Fix $t > 0$ and let $m = N_D(t) =|\{j : d_j \ge t\}|$. If $m = 0$, the minimum in \eqref{eq:general_minimax_clean} is zero at this $t$. Otherwise, label the elements of the set $\{j : d_j \geq t \}$ as $\{ j_i \}_{i = 1}^m$.

We construct $2^m$ hypotheses indexed by the vertices of a hypercube and apply Assouad's lemma \citep{yu1997assouad} to obtain the lower bound. For each $\omega = (\omega_1, \ldots, \omega_m) \in \{-1, 1\}^{m}$, define the target vector $\beta^\omega$ with
\begin{equation*}
    \beta_{j_i}^\omega = \frac{h}{\sqrt{c + d_{j_i}}} \omega_{i},
    \quad i \in [m],
\end{equation*}
where $h$ is a positive scalar to be chosen and set all remaining coordinates equal to zero. From the relation $\beta = \Sigma^{\dagger} D \theta$ and diagonality of $\Sigma$, we have for $d_j > 0$ that $ \beta_j = d_j \theta_j / (c + d_j)$. The coordinates of the latent signal $\theta$ are therefore
\begin{equation*}
    \theta_{j_i}^\omega
    = \frac{h \sqrt{c + d_{j_i}}}{d_{j_i}} \omega_{i},
    \quad i \in [m],
\end{equation*}

The corresponding source coordinates $\{w_i\}_{i = 1}^{p}$ are
\begin{equation*}
    w_{j_i}^{\omega}
    :=
    \frac{1}{d_{j_i}^{(\nu - 1) / 2}} \cdot
    \frac{h \sqrt{c + d_{j_i}}}{d_{j_i}} \omega_i,
\end{equation*}
and zero otherwise. The bound $d_{j_i} \ge t$ implies
\begin{align*}
    \|w^\omega\|_2^2
    &=
    h^2 \sum_{i = 1}^m
    \frac{c + d_{j_i}}{d_{j_i}^{\nu + 1}}
    \le m h^2
    \frac{c + t}{t^{\nu + 1}}.
\end{align*}
Thus every signal $\theta^{\omega}$ lies in the source ball $\mathcal B_{\nu}(R, D)$ whenever $h^2 \le \frac{R^2 t^{\nu + 1}}{m(t + c)}$.

For a given vector $\omega \in \{-1, 1\}^m$, denote the neighbor $\omega^{(i)}$ with coordinate $i$ flipped from $\omega$. Define $P_{\omega} := P_{\Sigma, \beta^{\omega}}(X, y)$ as the joint distribution of $(X, y)$ under the fixed covariance $\Sigma$ and signal $\beta^{\omega}$. The KL chain rule gives
\begin{equation*}
    \KL(P_\omega \Vert P_{\omega^{(i)}})
    = \KL(P^{X}_{\omega} \Vert P_{\omega^{(i)}}^X) +
    \E_{X} [\KL(P^{y|X}_{\omega} \Vert P_{\omega^{(i)}}^{y|X})],
\end{equation*}
and since the design distribution is identical under all hypotheses, the first term on the RHS is zero. Conditionally on $X$, due to the Gaussian response noise restriction, we have $y | X, \omega \sim \mathcal N(X \beta^{\omega}, \tau_{\omega}^2 I_n)$, where $\tau_{\omega}^2 = \sigma_0^2 + \Delta_{\omega} = \sigma_0^2 + c (\theta^{\omega})^{\top} D \Sigma^{\dagger} \theta^{\omega}$, for which by construction of $\theta^{\omega}$, is the same for every hypothesis. Thus, we can simply write $y | X, \omega \sim \mathcal N(X \beta^{\omega}, \tau^2 I_n)$ and the KL of two Gaussian distributions with the same variance yields
\begin{equation*}
    \KL(P_\omega \Vert P_{\omega^{(i)}}) =
    \frac{1}{2 \tau^2}
    \E_{X} \| X(\beta^{\omega} - \beta^{\omega^{(i)}} )\|^2.
\end{equation*}

The two signals differ only in the coordinate $j_i$, and $\beta^{\omega} - \beta^{\omega^{(i)}} = \frac{2 h \omega_i}{\sqrt{c + d_{j_i}}} e_{j_i}$, so
\begin{equation*}
    \KL(P_\omega\|P_{\omega^{(i)}})
    =
    \frac{n}{2 \tau^2}
    (\beta^\omega - \beta^{\omega^{(i)}})^\top
    \Sigma
    (\beta^\omega - \beta^{\omega^{(i)}})
    =
    \frac{2 n h^2}{\tau^2}
    \le \frac{2 n h^2}{\sigma_0^2},
\end{equation*}
where we use $\tau^2 \ge \sigma_0^2$ in the last inequality.

Choose
\begin{equation*}
    h^2
    :=
    \min\biggl\{
    \frac{R^2 t^{\nu + 1}}{m(t + c)},
    \frac{\sigma_0^2}{16 n}
    \biggr\}.
\end{equation*}
Then every neighboring KL divergence is at most $1 / 8$, and Pinsker's inequality gives
\begin{equation*}
    \TV(P_\omega, P_{\omega^{(i)}}) \le
    \sqrt{\frac{1}{2} \KL(P_\omega\|P_{\omega^{(i)}})} \le \frac{1}{4}.
\end{equation*}

For an arbitrary estimator $\widehat\beta(X, y)$ and each $i \in [m]$, set $\widehat\omega_i = 1$ if $\widehat\beta_{j_i} \ge 0$ and $\widehat\omega_i = -1$ otherwise.
If $\widehat\omega_i \ne \omega_i$, then $|\widehat\beta_{j_i} - \beta_{j_i}^\omega| \ge h / \sqrt{c + d_{j_i}}$.
Therefore, since $\Sigma$ is diagonal, we have
\begin{equation}
    \|\widehat\beta - \beta^\omega \|_\Sigma^2
    \ge \sum_{i = 1}^m (c + d_{j_i}) \frac{h^2}{c + d_{j_i}}
    \ind \{\widehat\omega_i \ne \omega_i\}
    = h^2  \sum_{i = 1}^m \ind \{\widehat\omega_i \ne \omega_i\}.
    \label{eq:signloss}
\end{equation}

We next lower bound the probability of a sign error. Fix an $i \in \{1, \ldots, m\}$ and pair each vertex $\omega$ with its neighbor $\omega^{(i)}$. For one such pair, estimating the $i$-th sign is a binary testing problem between $P_\omega$ and $P_{\omega^{(i)}}$. For any binary test, the average error probability under equal priors is at least
\begin{equation*}
    \frac{
    1 - \TV(P_\omega, P_{\omega^{(i)}})
    }{2}.
\end{equation*}
Indeed, if $A$ is the event that the test selects the hypothesis $\omega$, then its average error probability for the pair is
\begin{align*}
    \frac{1}{2} \bigl[
    P_\omega(A^c) + P_{\omega^{(i)}}(A)
    \bigr] &= \frac{1}{2}
    \Bigl[ 1 -
    \bigl\{ P_\omega(A) - P_{\omega^{(i)}}(A) \bigr\} \Bigr] \ge
    \frac{1}{2} \bigl[ 1 - \TV(P_\omega, P_{\omega^{(i)}})
    \bigr],
\end{align*}
where the last expression is at least $3/8$ by the bound on total variation above.

For fixed $i$, the $2^m$ vertices can be partitioned into $2^{m - 1}$ disjoint pairs $\{\omega, \omega^{(i)}\}$.
Taking expectations in \eqref{eq:signloss} under $P_\omega$, averaging over all $2^m$ vertices, and applying Assouad's lemma with the uniform prior on the hypercube gives
\begin{align*}
    2^{-m}
    \sum_{\omega}
    \E_\omega
    \|\widehat\beta - \beta^\omega\|_{\Sigma}^2
    &\ge
    h^2 \sum_{i = 1}^m
    \biggl[
    2^{-m}
    \sum_\omega
    P_\omega
    \{\widehat\omega_i \neq \omega_i\}
    \biggr]
    \ge \frac{3}{8} m h^2,
\end{align*}
and from the choice of $h$ above, we have
\begin{equation*}
        2^{-m}
    \sum_{\omega}
    \E_\omega
    \|\widehat\beta - \beta^\omega\|_{\Sigma}^2
    \gtrsim \min\biggl\{
    R^2 \frac{t^{\nu + 1}}{t + c},
    \frac{\sigma_0^2 m}{n}
    \biggr\}.
\end{equation*}

Finally, the supremum risk over the hypercube is at least its average:
\begin{equation*}
    \sup_{\omega \in \{-1, 1\}^m}
    \E_\omega
    \|\widehat\beta - \beta^\omega\|_{\Sigma}^2
    \ge
    2^{-m}
    \sum_\omega
    \E_\omega
    \|\widehat\beta - \beta^\omega\|_{\Sigma}^2
    \gtrsim \min\biggl\{
    R^2 \frac{t^{\nu + 1}}{t + c},
    \frac{\sigma_0^2 m}{n}
    \biggr\}.
\end{equation*}

Since every $\theta^\omega$ belongs to the source ball, this hypercube is a valid subclass of the parameter class. Thus, for each fixed $D$, taking the supremum over all $t > 0$, we have, for every measurable estimator $\widehat\beta$,
\begin{equation*}
    \sup_{\substack{
        \theta \in \mathcal B_\nu(R, D)\\
        P_\varepsilon \in \mathcal E_n(\sigma_0^2)}}
    R_n(\widehat\beta; D, \theta, c)
    \gtrsim
    \sup_{t > 0} \min\biggl\{
        R^2 \frac{t^{\nu + 1}}{t + c},
        \frac{\sigma_0^2 N_D(t)}{n}
    \biggr\}.
\end{equation*}
Taking the supremum over $D \in \mathcal D$ before taking the infimum over estimators gives the desired lower bound in \eqref{eq:general_minimax_clean}.
\end{proof}

\begin{proposition}[Noise minimax lower bound]
\label{prop:general_minimax_floor}
Fix $\nu \ge 1$, $R > 0$ and $\bar c < \infty$. There exists a constant $C > 0$, depending only on the fixed parameters, such that the following bound holds for every $0 \le c_n \le \bar c$:
\begin{align}
    \mathcal R_n^*(\mathcal D, c_n, \nu, R)
    \ge
    C \sup_{D \in \mathcal D}
    \max_{k : d_k > 0}
    \alpha_k(c_n) R^2 \frac{c_n^2 d_k^{\nu + 1}}{(c_n + d_k)^3}.
    \label{eq:general-floor-m}
\end{align}
\end{proposition}

\begin{proof}[Proof of \Cref{prop:general_minimax_floor}]
Again, write $c = c_n$ for brevity. If $c = 0$, the bound is trivial. Thus we consider $c > 0$. Choose and fix a covariance from the model class as follows:
\begin{equation*}
    \Sigma_0
    =
    c I_{p} + D_0
    =
    \diag(c + d_1, \ldots, c + d_p),
\end{equation*}
where $D_0 = \diag(d_1, \ldots, d_p)$ is from the parameter class. Fix any active index $k$ with $d_k > 0$.

Define
\begin{equation*}
    T_0 := \{j : d_j \le  c\},
    \qquad
    T := T_0 \setminus \{k\},
    \qquad
    m := |T|.
\end{equation*}

Thus, by definition, $\alpha_k(c) = \min(1, m / n)$. We abbreviate $\alpha_k(c)$ to $\alpha_k$ in this proof. If $m = 0$, the target lower bound is trivial. Assume $m \ge 1$. For every $i \in T$, we thus have $c \le c + d_i \le 2 c$.

Write $s_i := c + d_i$ for $i \in [p]$ and $\{e_i\}_{i = 1}^{p}$ as the $p$-dimensional one-hot canonical vectors. We put all the source ball mass on the chosen fixed coordinate $k$ for the latent signal:
\begin{equation*}
    \theta_0 := R d_k^{(\nu - 1) / 2} e_k
    =
    D_0^{(\nu - 1) / 2}(R e_k),
    \qquad
    \beta_0
    := D_0 (D_0 + c I_p)^{-1} \theta_0
    = R \frac{d_k^{(\nu + 1) / 2}}{d_k + c} e_k,
\end{equation*}
and note that when $\nu = 1$, $\theta_0 = R e_k$. It is clear that $\theta_0 \in \cB_\nu(R, D_0)$.

Consider $m \geq 2$. From \Cref{lem:packing}, there exists $M \geq 4$ unit vectors $v_1, \ldots, v_M$ in the $m$-dimensional subspace $\operatorname{span}\{e_j : j \in T\}$, with pairwise squared distance at least $c_{\mathrm{pack}}$ and $\log M \ge c_M m$.

For each $\ell \in [M]$ and an angle $t \in (0, 1]$, rotate the space spanned by $e_k$ and $v_\ell$ by the orthogonal matrix
\begin{equation}
    U_\ell
    =
    I + \sin t\,(v_\ell e_k^\top - e_k v_\ell^\top)
    + (\cos t - 1) (e_k e_k^\top + v_\ell v_\ell^\top).
    \label{eq:rotation}
\end{equation}

Since $v_\ell \perp e_k$ (because $k \not \in T$) and $\|v_\ell\| = 1$, the rotation satisfies
\begin{equation*}
    U_\ell e_k
    =
    \cos t\,e_k + \sin t\,v_\ell,
    \qquad
    U_\ell v_\ell
    =
    -\sin t\,e_k + \cos t\,v_\ell,
\end{equation*}
and $U_\ell z = z$ for every $z \perp \operatorname{span}\{e_k, v_\ell\}$.

For each $\ell \in [M]$, define the rotated covariance and signals
\begin{equation*}
    \Sigma_\ell
    =
    U_\ell \Sigma_0 U_\ell^\top
    =
    c I_p + \underbrace{U_\ell D_0 U_\ell^\top}_{=: D_{\ell}},
    \qquad
    \theta_\ell = U_\ell \theta_0,
    \qquad
    \beta_\ell
    =
    U_\ell \beta_0.
\end{equation*}
The rotated signal also satisfies
\begin{equation*}
    \theta_\ell
    =
    U_\ell D_0^{(\nu - 1) / 2}(R e_k)
    =
    D_\ell^{(\nu - 1) / 2}(R U_\ell e_k),
\end{equation*}
and $\|R U_\ell e_k\| = R$. By closure of $\cD$ under orthogonal conjugation, $D_\ell = U_\ell D_0 U_\ell^\top \in \cD$. Hence every pair $(\Sigma_\ell, \theta_\ell)$ belongs to the minimax parameter class.

As in \Cref{prop:general_minimax_clean}, we take the response noise to be independent Gaussian noise with variance $\sigma_0^2$. We next bound the KL divergence between the induced data distributions. Let $P_0$ denote the joint distribution of $(X, y)$ under $(\Sigma_0, \beta_0, \tau^2)$, and let $P_\ell$ denote the joint distribution under $(\Sigma_\ell, \beta_\ell, \tau_\ell^2)$. First, note that
\begin{equation*}
    \tau_\ell^2 = \sigma_0^2 + c \, \theta_\ell^{\top} D_{\ell} (D_{\ell} + c I_p)^{-1} \theta_\ell = \sigma_0^2 + c \, \theta_0^{\top} D_{0} (D_{0} + c I_p)^{-1} \theta_0,
\end{equation*}
thus it is identical for all hypotheses. By the KL chain rule, we have
\begin{align}
    \KL(P_\ell \Vert P_0)
    &=
    \KL(P_\ell^X \Vert P_0^X)
    +
    \E_{X \sim P_\ell^X}
    \KL(P_\ell^{y \mid X} \Vert P_0^{y \mid X}).
    \label{eq:KL_total}
\end{align}

For a single design row, the KL of zero-mean Gaussian covariance formula gives
\begin{equation*}
    \KL\{N(0, \Sigma_\ell)\Vert N(0, \Sigma_0)\}
    =
    \frac{1}{2}
    \biggl\{
    \tr(\Sigma_0^{-1} \Sigma_\ell) - p
    +
    \log \frac{\det \Sigma_0}{\det \Sigma_\ell}
    \biggr\}.
\end{equation*}
Since $\det \Sigma_0 = \det \Sigma_\ell$, with $n$ i.i.d. rows the design contribution is $\frac {n}{2} \bigl\{ \tr(\Sigma_0^{-1} U_\ell \Sigma_0 U_\ell^\top) - p \bigr\}$.

Note that $\Sigma_0$ is diagonal and $U_\ell$ is orthogonal, thus
\begin{align*}
    \tr(\Sigma_0^{-1} U_\ell \Sigma_0 U_\ell^\top) - p
    &= \sum_i \frac{1}{s_i}(U_\ell \Sigma_0 U_\ell^\top)_{ii} - p
    = \sum_{i, j} \frac{s_j}{s_i} U_{ij}^2 - p = \sum_{i, j} \Bigl(\frac{s_j}{s_i} - 1\Bigr) U_{ij}^2,
\end{align*}
where we skip the index $\ell$ for brevity. The defined rotation \eqref{eq:rotation} satisfies $U_{ij}^2 = U_{ji}^2$. We pair the $(i, j)$ and $(j, i)$ terms for $i < j$ to obtain
\begin{equation*}
    \Bigl(\frac{s_j}{s_i} - 1\Bigr) U_{ij}^2
    + \Bigl(\frac{s_i}{s_j} - 1\Bigr) U_{ji}^2
    = \frac{(s_i - s_j)^2}{s_i s_j} U_{ij}^2.
\end{equation*}
Write $v = v_\ell$ from the packing for brevity. From the construction of $U_\ell$, there are only two types of off-diagonal entries are nonzero: for $i, j \in T$, head entries $U_{ki}^2 = \sin^2 t \cdot v_i^2$, and tail entries $U_{ij}^2 = (1 - \cos t)^2 v_i^2 v_j^2$. Therefore
\begin{align*}
    \tr(\Sigma_0^{-1} U_{\ell} \Sigma_0 U_{\ell}^\top) - p
    =&\sin^2 t \sum_{i \in T} \frac{(s_k - s_i)^2}{s_k s_i} v_i^2
    + (1 - \cos t)^2 \sum_{\substack{i < j\\ i, j \in T}}
    \frac{(s_i - s_j)^2}{s_i s_j} v_i^2 v_j^2.
\end{align*}

For $i, j \in T$, we have $s_i, s_j \in [c, 2c]$ and $s_i / s_j \in [1 / 2, 2]$, and therefore
\begin{equation*}
    \frac{(s_k - s_i)^2}{s_k s_i}
    \le \frac{\max\{s_k, s_i\}^2}{s_k c}
    \le 4 \frac{s_k}{c},
    \qquad
    \frac{(s_i - s_j)^2}{s_i s_j}
    = \frac{s_i}{s_j} + \frac{s_j}{s_i} - 2
    \le \frac{1}{2}.
\end{equation*}
Since $\| v \|^2 = 1$ and $\sum_{i < j} v_i^2 v_j^2 \le 1 / 2$, the trace satisfies
\begin{equation*}
    \tr(\Sigma_0^{-1} U_{\ell} \Sigma_0 U_{\ell}^\top) - p
    \le C \Bigl( \frac{s_k}{c} \sin^2 t + (1 - \cos t)^2 \Bigr).
\end{equation*}

Choose
\begin{equation}
    t
    :=
    \sqrt{\epsilon_0 \alpha_k \frac{c}{s_k}},
    \label{eq:angle-m}
\end{equation}
where $\epsilon_0 \in (0, 1)$ is a sufficiently small fixed constant. Since $\alpha_k \le 1$ and $s_k \ge c$, we have $t^2 \le \epsilon_0 < 1$ and we will use this fact later. Using $\sin^2 t \le t^2$ and $(1 - \cos t)^2 \le t^4 / 4$, which holds for every $t \in \RR$, gives
\begin{align}
    \KL(P_\ell^X \Vert P_0^X)
    &\le
    C n
    \Bigl(
    \frac{s_k}{c} t^2 + t^4
    \Bigr)
    \le
    C n
    \bigl(
    \epsilon_0 \alpha_k
    +
    \epsilon_0^2 \alpha_k^2
    \bigr)
    \le
    C \epsilon_0 m,
    \label{eq:design_KL}
\end{align}
where in the last step we used $n \alpha_k = \min\{n, m\} \le m$ and $n \alpha_k^2 \le m$.

The second KL term from the conditional response in \eqref{eq:KL_total} is
\begin{align*}
    \E_{P_\ell^X}
    \KL(P_\ell^{y \mid X} \Vert P_0^{y \mid X})
    &=
    \frac{1}{2 \tau^2}
    \E_\ell\|X(\beta_\ell - \beta_0)\|^2 =
    \frac {n}{2 \tau^2}
    (\beta_\ell - \beta_0)^\top
    \Sigma_\ell(\beta_\ell - \beta_0).
\end{align*}

Since $\beta_\ell = U_{\ell} \beta_0 = R d_k^{(\nu + 1) / 2}(\cos t\,e_k + \sin t\,v_\ell) / (c + d_k)$, we have
\begin{equation*}
     U_\ell^\top(\beta_\ell - \beta_0)
    =
    \frac{R d_k^{(\nu + 1) / 2}}{c + d_k}
    \{( 1 - \cos t) e_k + \sin t\,v_\ell\}.
\end{equation*}
It follows that
\begin{align*}
        (\beta_{\ell} - \beta_0)^\top \Sigma_{\ell}(\beta_{\ell} - \beta_0)
        &= \biggl( \frac{R d_k^{(\nu + 1) / 2}}{c + d_k} \biggr)^2
        \bigl\{s_k(\cos t - 1)^2 + \sin^2 t\,v_{\ell}^\top \Sigma_0 v_{\ell}\bigr\}
         \\
        &\le \frac{R^2 d_k^{\nu + 1}}{(c + d_k)^2} \bigl\{s_k(\cos t - 1)^2 + 2 c \sin^2 t\bigr\}
        \le C \frac{R^2 d_k^{\nu + 1}}{(c + d_k)^2}
    \bigl(s_k t^4 + c t^2\bigr).
\end{align*}

Substituting the angle from \eqref{eq:angle-m} gives
\begin{align*}
    s_k t^4 + c t^2
    &=
    \epsilon_0^2 \alpha_k^2 \frac{c^2}{s_k}
    + \epsilon_0 \alpha_k \frac{c^2}{s_k}
    \le C \epsilon_0 \alpha_k \frac{c^2}{s_k}.
\end{align*}
Thus
\begin{equation*}
    (\beta_\ell - \beta_0)^\top
    \Sigma_\ell(\beta_\ell - \beta_0)
    \le
    C \epsilon_0 \alpha_k
    R^2 \frac{c^2 d_k^{\nu + 1}}{(c + d_k)^3}.
\end{equation*}

Because $d_k \le d_1 \le \bar d$ and $c \le \bar c$, the fraction on the RHS is bounded by a fixed constant. Therefore
\begin{align}
    \E_{X \sim P_\ell^X}
    \KL(P_\ell^{y \mid X} \Vert P_0^{y \mid X})
    &\lesssim n \epsilon_0 \alpha_k
    \le
    \epsilon_0 m.
    \label{eq:label_KL}
\end{align}

Combining \eqref{eq:design_KL} and \eqref{eq:label_KL} gives the following bound for every $\ell \in [M]$:
\begin{equation}
    \KL(P_\ell \Vert P_0)
    \le
    C ' \epsilon_0 m.
    \label{eq:KL_reference}
\end{equation}

Recall that $\log M \ge c_M m$. Choose $\epsilon_0 \le \frac{c_M}{4 C '}$ so that $C ' \epsilon_0 m \le \frac{1}{4} \log M$.

Let $V$ be uniform on $[M]$, and let $\hat V$ be a classifier that estimates $V$ from data drawn from $P_V$.
Its error probability is $P(\hat V \neq V) = \frac{1}{M} \sum_{\ell = 1}^{M} P_{\ell}(\hat V \neq \ell)$.
Fano's inequality \cite{scarlett2021introductory} gives
\begin{equation*}
    P(\hat V \neq V) \ge 1 - \frac{I(V; \hat V) + \log 2}{\log M}.
\end{equation*}

Conditional on $V = \ell$, let the training data $(X, y)$ be generated according to $P_\ell$. Thus, the conditional distribution of $(X, y)$ given $V = \ell$ is $P_{(X, y) \mid V = \ell} = P_\ell$, while its marginal distribution is the mixture
\begin{equation*}
    P_{(X, y)}
    = \sum_{\ell = 1}^M \mathbb P(V = \ell) P_\ell
    = \frac{1}{M} \sum_{\ell = 1}^M P_\ell
    =: \overline P.
\end{equation*}
By the definition of mutual information and the KL chain rule, we have
\begin{align*}
    I(V; (X, y))
    = \KL(P_{V, (X, y)} \Vert P_V \otimes P_{(X, y)})
    = \E_V \Bigl[
    \KL\bigl(P_{(X, y) \mid V} \Vert P_{(X, y)}\bigr)
    \Bigr]
    = \frac{1}{M} \sum_{\ell = 1}^M
    \KL(P_\ell \Vert\overline P).
\end{align*}

For the reference distribution $P_0$, from the decomposition $\KL(P_\ell \Vert P_0) = \KL(P_\ell \Vert \bar P) + \int p_\ell \log(\bar p / p_0)$, summing them over $\ell$ gives
\begin{align*}
    \frac{1}{M} \sum_{\ell = 1}^M
    \KL(P_\ell \Vert P_0)
    &= \frac{1}{M} \sum_{\ell = 1}^M
    \KL(P_\ell \Vert \overline P)
    + \KL(\overline P\Vert P_0)
    = I(V; (X, y)) + \KL(\overline P\Vert P_0) \geq I(V; \hat V),
\end{align*}
by the data processing inequality and non-negativity of KL divergence. Thus, we have
\begin{equation*}
    \frac{1}{M} \sum_{\ell = 1}^M
    P_\ell (\widehat V \neq \ell)
    \ge 1 -
    \frac{
    M^{-1} \sum_{\ell = 1}^M \KL(P_\ell \Vert P_0)
    + \log 2
    }{
    \log M
    }.
\end{equation*}
Since this holds for every classifier $\widehat V$, taking the infimum over $\widehat V$ gives
\begin{equation*}
    \inf_{\widehat V}
    \frac{1}{M} \sum_{\ell = 1}^M
    P_\ell\{\widehat V \neq \ell \}
    \ge
    1 - \frac{
    M^{-1} \sum_{\ell = 1}^M \KL(P_\ell \Vert P_0)
    + \log 2}{ \log M}.
\end{equation*}

From this and \eqref{eq:KL_reference}, we have
\begin{equation}
    \label{eq:Fano-error}
        \inf_{\hat V} \frac{1}{M} \sum_{\ell = 1}^M
    P_\ell\{\hat V \ne \ell \} \ge 1 - \frac{1}{4} - \frac{\log 2}{\log M} \ge \frac{1}{4}.
\end{equation}

We next convert the testing lower bound into a lower bound on the excess risk. For any $\ell \neq j$, the squared separation is
\begin{align*}
    \|\beta_\ell - \beta_j\|_2^2
    &=
    \frac{R^2 d_k^{\nu + 1}}{(c + d_k)^2} \sin^2 t
    \|v_\ell - v_j\|_2^2
    \ge
    c_{\mathrm{pack}}
    \frac{R^2 d_k^{\nu + 1}}{(c + d_k)^2} \sin^2 t.
\end{align*}
Since $t \in (0, 1]$, there is an absolute constant $a_0 > 0$ such that $\sin^2 t \ge a_0 t^2$. Hence, with $\omega_{\min}^2 := \min_{\ell \neq j} \|\beta_\ell - \beta_j\|_2^2$, we have
\begin{equation}
    \omega_{\min}^2
    \ge
    c_{\mathrm{pack}} a_0 \frac{R^2 d_k^{\nu + 1}}{(c + d_k)^2} t^2.
    \label{eq:min-separation}
\end{equation}

Now let $\widehat\beta = \widehat\beta(X, y)$ be an arbitrary estimator.
Define the nearest-neighbor classifier
\begin{equation*}
    \widehat V =
    \arg \min_{j \in [M]}
    \|\widehat\beta - \beta_j\|_2.
\end{equation*}
In case of a tie, choose the smallest minimizing index.

Suppose that the true hypothesis is $\ell$ but $\widehat V \neq \ell$. By definition of $\widehat V$, $\|\widehat\beta - \beta_{\widehat V}\|_2 \le \|\widehat\beta - \beta_\ell\|_2$. The triangle inequality then gives
\begin{align*}
    \|\beta_{\widehat V} - \beta_\ell\|_2
    &\le
    \|\beta_{\widehat V} - \widehat\beta\|_2
    +
    \|\widehat\beta - \beta_\ell\|_2
    \le
    2 \|\widehat\beta - \beta_\ell\|_2.
\end{align*}
Since $\widehat V \neq \ell$, we thus have $\|\widehat\beta - \beta_\ell\|_2 \ge \frac{\omega_{\min}}{2}$ on the event $\{\widehat V \neq \ell\}$. It follows that
\begin{equation*}
    \|\widehat\beta - \beta_\ell\|_2^2
    \ge
    \frac{\omega_{\min}^2}{4}
    \ind\{\widehat V \neq \ell\}.
\end{equation*}

Because $\Sigma_\ell = U_\ell \Sigma_0 U_\ell^\top \succeq c I_p$, we obtain the corresponding bound in the prediction norm:
\begin{equation*}
    \|\widehat\beta - \beta_\ell\|_{\Sigma_\ell}^2
    \ge
    \frac{c \omega_{\min}^2}{4}
    \ind\{\widehat V \neq \ell\}.
\end{equation*}

Taking expectations under $P_\ell$, averaging over $\ell \in [M]$, and applying \eqref{eq:Fano-error} gives
\begin{align*}
    \frac{1}{M} \sum_{\ell = 1}^M
    \E_\ell
    \|\widehat\beta - \beta_\ell\|_{\Sigma_\ell}^2
    &\ge
    \frac{c \omega_{\min}^2}{4}
    \biggl(
    \frac{1}{M} \sum_{\ell = 1}^M
    P_\ell\{\widehat V \neq \ell\}
    \biggr)
    \ge
    \frac{c \omega_{\min}^2}{16}
    \ge
    C c \frac{R^2 d_k^{\nu + 1}}{(c + d_k)^2} t^2,
\end{align*}
where the last inequality follows from \eqref{eq:min-separation}. With the choice of $t$ in \eqref{eq:angle-m}, the risk therefore satisfies
\begin{equation*}
    \sup_{\ell \in [M]}
    \E_\ell
    \|\widehat\beta - \beta_\ell\|_{\Sigma_\ell}^2
    \ge
    C c \frac{R^2 d_k^{\nu + 1}}{(c + d_k)^2} t^2
    = C \epsilon_0 \alpha_k R^2 \frac{c^2 d_k^{\nu + 1}}{(c + d_k)^3}.
\end{equation*}

Absorbing the fixed $\epsilon_0$ into the constant gives
\begin{equation*}
    \sup_{\ell \in [M]}
    \E_\ell
    \|\widehat\beta - \beta_\ell\|_{\Sigma_\ell}^2
    \ge
    C
    \min \Bigl(1, \frac{m}{n} \Bigr)
    R^2
    \frac{c^2 d_k^{\nu + 1}}{(c + d_k)^3}.
\end{equation*}

This proves the claim whenever $m \ge 2$. When $m = 1$, write $T = \{j\}$ and compare $P_0$ with the law $P_1$ obtained by taking $v_1 = e_j$ in \eqref{eq:rotation} and $t$ as in \eqref{eq:angle-m}. The bounds \eqref{eq:design_KL} and \eqref{eq:label_KL} give $\KL(P_1 \Vert P_0) \le C'\epsilon_0$. For sufficiently small $\epsilon_0$, Pinsker's inequality gives $\TV(P_1, P_0) \le 1 / 2$. By Le~Cam's two-point bound, every test then has average error at least $1 / 4$ under equal priors. Since $\|\beta_1 - \beta_0\|_2 \ge |e_j^\top(\beta_1 - \beta_0)|= \|\beta_0\|_2 \sin t$, the same nearest neighbor argument gives a risk lower bound of order $c\|\beta_0\|_2^2 t^2$, as claimed.

Since every $(D_\ell, \theta_\ell)$ belongs to the model class and $\widehat\beta$ was arbitrary, taking the maximum over active $k$ and the supremum over admissible spectra before taking the infimum over all measurable estimators proves \eqref{eq:general-floor-m}.
\end{proof}

\begin{proof}[Proof of \Cref{thm:general_lower_bound}]
Write $c = c_n$ and define
\begin{equation*}
    A_D
    :=
    \sup_{t > 0}
    \min\biggl\{R^2 \frac{t^{\nu + 1}}{t + c}, \frac{\sigma_0^2 N_D(t)}{n}\biggr\},
    \qquad
    B_D
    :=
    \max_{k : d_k > 0}
    \alpha_k(c) R^2 \frac{c^2 d_k^{\nu + 1}}{(c + d_k)^3}.
\end{equation*}
\Cref{prop:general_minimax_clean} and \Cref{prop:general_minimax_floor} imply
\begin{equation*}
    \mathcal R_n^*(\mathcal D, c, \nu, R)
    \gtrsim
    \max\bigl\{\sup_D A_D, \sup_D B_D\bigr\}
    \ge
    \frac{1}{2} \sup_D(A_D + B_D).
\end{equation*}
This proves \Cref{thm:general_lower_bound}.
\end{proof}

\subsection{Helper lemma}

\begin{lemma}[Spherical packing]
\label{lem:packing}
There exist absolute constants $c_{\mathrm{pack}}, c_M > 0$ such that, for every integer $m \ge 2$, there exist unit vectors $v_1, \ldots, v_M \in \mathbb R^m$, with $M \ge 4$, satisfying
\begin{equation*}
    \|v_\ell - v_j\|_2^2 \ge c_{\mathrm{pack}},
    \qquad \ell \neq j,
\end{equation*}
and $\log M \ge c_M m$.
\end{lemma}

\begin{proof}
For $m > 8$, the Varshamov--Gilbert bound (Lemma 2.9 in \cite{tsybakov2009introduction}) gives $\omega^{(0)}, \ldots, \omega^{(K)} \in \{0, 1\}^m$ such that
\begin{equation*}
    \| \omega^{(j)} - \omega^{(k)} \|^2 \ge \frac{m}{8},
    \qquad j \neq k,
\end{equation*}
and $K \ge 2^{m / 8}$.
Set $M = K + 1$.
For each $j \in [M]$, define
\begin{equation*}
    v_j
    =
    \frac{2 \omega^{(j-1)} - \mathbf 1}{\sqrt m}.
\end{equation*}
Then $\|v_j\|_2 = 1$, and, for $j \neq k$, the separation satisfies
\begin{equation*}
    \|v_j - v_k\|_2^2
    =
    \frac{4}{m}
    \| \omega^{(j-1)} - \omega^{(k-1)} \|^2
    \ge
    \frac{1}{2}.
\end{equation*}
Since $m > 8$, we have $K \ge 3$ and hence $M \ge 4$.
Moreover, $\log M \ge \log K \ge \frac{\log 2}{8} m$.

For $2 \le m \le 8$, take
\begin{equation*}
    v_1 = e_1,\qquad
    v_2 = -e_1,\qquad
    v_3 = e_2,\qquad
    v_4 = -e_2.
\end{equation*}
These are unit vectors with
\begin{equation*}
    \|v_j - v_k\|_2^2 \ge 2,
    \qquad j \neq k,
\end{equation*}
and $\log 4 \ge \frac{\log 2}{8} m$. Therefore the claim holds for every $m \ge 2$ with the following choices:
\begin{equation*}
    c_{\mathrm{pack}} = \frac{1}{2},
    \qquad
    c_M = \frac{\log 2}{8}.
\end{equation*}
\end{proof}

\section{Proof of \Cref{thm:minimax_matching}}
\label{app:minimax_upper_proofs}

\subsection{Preliminaries}
\label{app:minimax_upper_preliminaries}

\paragraph{Crossover scale.} Recall the definitions of the spectral counting function and crossover scale:
\begin{equation*}
    N_{\mathcal D}(t) := \sup_{D \in \cD} N_D(t),
    \qquad
    t_{n} := \sup\biggl\{t > 0 : R^2 t^\nu \le \frac{\sigma_0^2 N_{\mathcal D}(t)}{n}\biggr\},
\end{equation*}
We write
\begin{equation*}
    r_{\str, \cD}(c_n) := \sup_{D \in \cD} r_{\str}(D, c_n),
    \qquad
     r_{\per, \cD}(c_n) := \sup_{D \in \cD} r_{\per}(D, c_n),
\end{equation*}
where $r_{\str}(D, c_n)$ and $r_{\per}(D, c_n)$ are the latent and noise functional defined at \eqref{eq:r_clean_noisy_def}.

\begin{lemma}[Crossover scale properties]
\label{lem:crossover_properties}
\Cref{ass:latent_complexity} is equivalent to $t_n \to 0$ as $n \to \infty$. Moreover, \Cref{ass:effective_dimension} implies $t_n \gtrsim n^{-1 / \nu}$.
\end{lemma}
\begin{proof}
For every $t > 0$, we have
\begin{equation*}
    t N_{\cD}(t)
    \leq \sup_{D \in \cD}\operatorname{tr}(D)
    \leq pt + \bar d N_{\cD}(t),
\end{equation*}
where for the right inequality, we bound the smaller-than-$t$ eigenvalues by $t$ and larger-than-$t$ by $\bar d$. For every $s$ in the defining set of \eqref{eq:clean-crossover-scale}, the first inequality gives $R^2 s^{\nu + 1} \le \sigma_0^2 s N_{\cD}(s) / n \le \sigma_0^2 \sup_{D \in \cD}\operatorname{tr}(D) / n$. Taking the supremum over such $s$ and from the definition of $t_n$, we have,
\begin{equation*}
    t_n^{\nu + 1}
    \leq \frac{\sigma_0^2}{R^2}
    \sup_{D \in \cD} \frac{\operatorname{tr}(D)}{n}
    \to 0
\end{equation*}
under \Cref{ass:latent_complexity}, since $p / n \le \phi_+$ implies $\operatorname{tr}(D) / n \le \phi_+\operatorname{tr}(D) / p$. Conversely, applying the second inequality at $t = 2t_n$ gives
\begin{equation*}
    \sup_{D \in \cD} \frac{\operatorname{tr}(D)}{n}
    \leq \frac{2p t_n}{n}
    + \frac{\bar d N_{\cD}(2t_n)}{n}
    \lesssim t_n + t_n^\nu,
\end{equation*}
where the last inequality uses $p / n \le \phi_+$ and the fact that $2 t_n$ lies outside the defining set of \eqref{eq:clean-crossover-scale}. Since $p / n \ge \phi_-> 0$ implies $\operatorname{tr}(D) / p \le \phi_-^{-1}\operatorname{tr}(D) / n$, \Cref{ass:latent_complexity} follows from $t_n \to 0$.

On the other hand, \Cref{ass:effective_dimension} implies $N_D(t_1) \geq 1$ for every $D \in \cD$, since $C_{\rm eff} N_D(t_1) \ge d_{\mathrm{eff}, D}(t_1) > 0$. Let $q_n := \min\Bigl\{t_1, \bigl(\frac{\sigma_0^2}{R^2 n}\bigr)^{1 / \nu} \Bigr\}$. Since $q_n \le t_1$, we have $N_{\cD}(q_n) \ge 1$ and hence $R^2 q_n^\nu \le \sigma_0^2 / n \le \sigma_0^2 N_{\cD}(q_n) / n$, thus it is in the defining set. By the definition of $t_n$, we have
\begin{equation*}
    t_n \ge
    q_n
    \asymp n^{-1 / \nu},
\end{equation*}
where the last equivalence follows from the fact that $t_1$ is fixed and the second term is of order $n^{-1 / \nu}$.
\end{proof}

\paragraph{Regularized covariance matrices.} For $\lambda > 0$, let $S := X^\top X / n$ be the sample covariance matrix and define the regularized population and sample covariance matrices by
    \begin{equation*}
        P = \Sigma + \lambda I_p,
        \qquad
        Q = S + \lambda I_p,
    \end{equation*}

    Also define the normalized population covariance and the normalized gap as
    \begin{equation*}
        B := P^{-1 / 2} \Sigma P^{-1 / 2},
        \qquad
        \Gamma := P^{-1 / 2} (S - \Sigma) P^{-1 / 2}.
    \end{equation*}

    It is clear that $Q = P^{1 / 2}(I + \Gamma) P^{1 / 2}$. The trace of $B$ is the effective dimension \cite{zhang2005learning}:
    \begin{equation*}
         d_{\mathrm{eff}, \Sigma}(\lambda) := \tr(\Sigma (\Sigma + \lambda I_p)^{-1}) = \tr(B)
        = \sum_i \frac{c_n + d_i}{c_n + d_i + \lambda}.
    \end{equation*}

\paragraph{Bias-variance decomposition for spectral estimators.} Recall the spectral shrinkage class defined in \Cref{sec:spectral_setup}. Define the response and residual function by
\begin{equation*}
    G_n(t) := t f_n(t),
    \qquad
    r_n(t) := 1 - G_n(t),
    \qquad t \ge 0.
\end{equation*}
Conditional on $X$, the risk of a spectral estimator then decomposes into the bias and variance terms
\begin{align}
    \label{eq:bias-var-decomp}
    B_X(f_n)
    = \beta^\top r_n(S) \Sigma r_n(S) \beta, \qquad
    V_X(f_n)
    = \frac{\tau^2}{n} \tr\bigl\{\Sigma S^\dagger G_n(S)^2\bigr\},
\end{align}
so that $R_n(f_n) = \mathbb E_X B_X(f_n) + \mathbb E_X V_X(f_n)$. This bias-variance decomposition for spectral estimators is common, for example, see \citep{dicker2017kernel,kim2026principal}.

\Cref{ass:effective_dimension} also implies the following useful scale regularity property:
\begin{equation}
    s N_D(s) \le C t N_D(t),
    \qquad 0 < s \le t \le t_1,
    \label{eq:scale_regularity}
\end{equation}
where $C := 2 C_{\mathrm{eff}}$. Indeed, for $s \le t$, we obtain
\begin{equation*}
    s N_D(s) = \sum_{j : d_j \ge s} s
    \le \sum_{j : d_j \ge s} \min\{d_j, t\}
    \le \sum_{j = 1}^p \min\{d_j, t\}
    \le \sum_{j = 1}^p \frac{2 t d_j}{t + d_j}
    \le 2 t\,d_{\mathrm{eff}, D}(t)
    \le 2 C_{\mathrm{eff}} t N_D(t).
\end{equation*}
Thus, the map $t \mapsto t N_D(t)$ is nondecreasing near zero up to a fixed multiplicative constant.

\subsection{Proof of \Cref{thm:minimax_matching}}
\label{app:proof_minimax_upper_bound}

Before proceeding with the proof, we summarize the main bounds from the technical lemmas used below. Throughout the proof, let $\lambda_n = A \max\{t_n, c_n\}$ and $\eta_n = N_{\cD}(2t_n) / n$ (as in \Cref{lem:clean-crossover}). The full statements of these lemmas, together with the associated notation and proofs, are deferred to \Cref{app:technical_lemmas}.

\begin{center}
\small
\renewcommand{\arraystretch}{1.6}
\begin{tabular}{@{}
    >{\raggedright\arraybackslash}p{0.28\linewidth}
    p{0.68\linewidth}@{}}
\hline
\textbf{Helper lemma} & \textbf{Main bounds} \\
\hline

Crossover scale properties
\newline
(\Cref{lem:crossover_properties})
&
$t_n \to 0$ under \Cref{ass:latent_complexity},
\newline
$t_n \gtrsim n^{-1 / \nu}$ under \Cref{ass:effective_dimension}.
\\

Latent functional scale
\newline
(\Cref{lem:clean-crossover})
&
$\eta_n \lesssim t_n^\nu$,
$r_{\str, \cD}(c_n) \gtrsim n^{-1}$,
\newline
$r_{\str, \cD}(c_n) \asymp t_n^\nu$
if $c_n \le t_n$,
\newline
$r_{\str}(D, c_n) \gtrsim N_D(c_n) / n$
if $c_n > t_n$.
\\

Covariance concentration
\newline
(\Cref{lem:concentration_koltchinskii})
&
$\frac12 P \preceq Q \preceq \frac32 P$
on the event
$\mathcal E_{\lambda_n}
= \{\|\Gamma\|_{\op} \le 1 / 2\}$,
and
$\mathbb P(\mathcal E_{\lambda_n}^c)
\le e^{-\delta n}$.
\\

Measurement scale comparison
(\Cref{lem:measurement_scale_comparison})
&
If $\Psi_D(c_n) \le \delta_\star$,
the event
$\displaystyle
\cE_{c_n}
=
\Bigl\{
\frac12(\Sigma + \gamma c_n I_p)
\preceq S + \gamma c_n I_p
\preceq \frac32(\Sigma + \gamma c_n I_p)
\Bigr\}$
holds with probability at least $1 - e^{-\delta_\star n}$.
\newline
If $\Psi_D(c_n) > \delta_\star$,
then $c_n \lesssim t_n^{\nu + 1}$, $c_n \le t_n$ and
$(c_n / t_n)^2 = o(t_n^\nu)$.
\\

$q$-order concentration
(\Cref{lem:q_concentration})
&
$\displaystyle
\E\Bigl[
\|B^{1 / 2}\{(ML)^q - L^q\}z\|^2
\ind_{\mathcal E_{\lambda_n}}
\Bigr]
\lesssim
\biggl(\eta_n + \frac{c_n^2}{\lambda_n^2}\biggr)
\|Lz\|^2$.
\\

Sum bounds
(\Cref{lem:upper-sum-bounds})
&
$\widetilde S_1(\lambda_n) \lesssim \lambda_n$,
\quad
$\frac{c_n^2}{\lambda_n^2}
\widetilde S_1(\lambda_n)
\lesssim r_{\per}(D, c_n)$,
\newline
$S_q(A t_n) \lesssim t_n^\nu$
if $c_n \le t_n$,
\newline
$S_q(A c_n) \lesssim r_{\per}(D, c_n)$
if $c_n > 0$.
\\

Rank--trace inequality
\newline
(\Cref{lem:trace_ineq})
&
$\displaystyle
\bigl|\tr(g(A)) - \tr(g(B))\bigr|
\le \rank(A - B)\operatorname{TV}(g)$.
\\

Total variation bound
\newline
(\Cref{lem:spectral_response_tv})
&
$\operatorname{TV}(g_n) \lesssim \lambda_n^{-1}$.
\\

\hline
\end{tabular}
\end{center}

\begin{proof}[Proof of \Cref{thm:minimax_matching}]
The proof proceeds in four steps. In Steps 1 and 2, we bound the bias of the unthresholded $q$-fold iterated Tikhonov estimator and the additional bias due to thresholding, respectively. In Step 3, we bound the variance of the proposed estimator. Finally, in Step 4, we establish the matching minimax lower bound using \Cref{thm:general_lower_bound}.

Fix an arbitrary $\Sigma = c_n I_p + D$ and $\theta$ in the model class, and recall that $\beta := \Sigma^{\dagger} D \theta$. Let $D = V \Lambda V^\top$ be its eigendecomposition. We can rotate the problem as follows:
\begin{equation*}
    \widetilde X = X V,
    \qquad
    \widetilde \theta = V^\top \theta,
    \qquad
    \widetilde \beta = V^\top \beta.
\end{equation*}
Under the rotation, we therefore have the same response $\widetilde y = \widetilde X \widetilde\beta + \xi = X \beta + \xi = y$. The corresponding spectral estimator satisfies
\begin{align*}
    \widetilde\beta_n^\star
    &=
    f_n^\star(\widetilde S) \frac{\widetilde X^\top \widetilde y}{n}
    =
    V^\top f_n^\star(S) \frac{X^\top y}{n}
    =
    V^\top \widehat\beta_n^\star .
\end{align*}
Thus, the excess risk is invariant under the new $(\widetilde X, \widetilde y)$ since $\|\widetilde\beta_n^\star - \widetilde\beta\|_{\widetilde\Sigma} = \|V^\top \widehat\beta_n^\star - V^\top \beta\|_{\widetilde\Sigma} = \|\widehat\beta_n^\star - \beta\|_\Sigma$. Note that $(\widetilde D, \widetilde\theta)$ also belongs to the model class, where $\widetilde D = V^\top D V = \Lambda$. Therefore, without loss of generality, we can assume $\Sigma$ is diagonal by rotating using the eigenbasis of $D$ while keeping the eigenvalues the same. We can perform this rotation because the proposed estimator is a spectral estimator and hence rotation equivariant.

The Moore--Penrose inverse in \eqref{eq:me_predictive_coefficient} ensures that $\beta_i = 0$ whenever $d_i = 0$, even if $c_n = 0$. For $d_i > 0$, the source ball representation in \eqref{eq:latent_source_ball} gives
\begin{equation*}
    \beta_i^2
    = \frac{d_i^2}{(c_n + d_i)^2} \theta_i^2
    =
    \frac{d_i^{\nu + 1}}{(c_n + d_i)^2} w_i^2
    \le d_i^{\nu - 1} w_i^2.
\end{equation*}
Hence both $\|\beta\|_2^2 \le \sum_{i : d_i > 0} d_i^{\nu - 1} w_i^2 \lesssim R^2$ and $\|\Sigma\|_{\op}$ are uniformly bounded.

\textbf{Step 1:} Bias upper bound of the unthresholded $q$-fold iterated Tikhonov estimator.

For the $q$-fold unthresholded Tikhonov filter
\begin{equation*}
    H_{q, \lambda_n}(x)
    =
    1 - \Bigl(\frac{\lambda_n}{x + \lambda_n}\Bigr)^q,
\end{equation*}
the residual is $r_n(x) = \bigl(\frac{\lambda_n}{x + \lambda_n}\bigr)^q$. Thus its bias is $\E\bigl\| \Sigma^{1 / 2} \lambda_n^q Q^{-q} \beta \bigr\|^2$ where $Q = S + \lambda_n I_p$, see the bias-variance decomposition \eqref{eq:bias-var-decomp}.

We prove the following bias bound for a fixed $q > \nu / 2$:
\begin{equation}
    \label{eq:minimax_highbias}
    \sup_{D \in \mathcal D}
    \sup_{\theta \in \mathcal B_\nu(R, D)}
    \E\bigl\|
    \Sigma^{1 / 2} \lambda_n^q Q^{-q} \beta
    \bigr\|^2
    \lesssim r_{\str, \cD} + r_{\per, \cD}.
\end{equation}

First, by \Cref{lem:concentration_koltchinskii}, the concentration event $\mathcal E_{\lambda_n} = \{\|\Gamma\|_{\op} \le 1 / 2\}$ holds with probability at least $1 - e^{-\delta n}$ uniformly over the model class, for some fixed $\delta > 0$.

Let $L = I_p - P^{-1 / 2} \Sigma P^{-1 / 2} = \lambda_n P^{-1}$ and $M = (I_p + \Gamma)^{-1}$, as in \Cref{lem:q_concentration}. Since $Q = P^{1 / 2}(I_p + \Gamma) P^{1 / 2}$, we have
\begin{equation*}
    \lambda_n^q Q^{-q}
    =
    P^{-1 / 2}(M L)^q P^{1 / 2}.
\end{equation*}
Therefore, by writing $z = P^{1 / 2} \beta$, we obtain the bias bound, with $B = P^{-1 / 2} \Sigma P^{-1 / 2}$,
\begin{align*}
    \bigl\|
    \Sigma^{1 / 2} \lambda_n^q Q^{-q} \beta
    \bigr\|^2
    &=
    \bigl\|
    B^{1 / 2}(M L)^q z
    \bigr\|^2
    = \biggl\|
    B^{1 / 2} \Bigl\{L^q z + \bigl((M L)^q - L^q\bigr) z\Bigr\}
    \biggr\|^2  \\
    &\leq 2\|B^{1 / 2} L^q z\|^2
    + 2\|B^{1 / 2} \bigl((M L)^q - L^q\bigr) z\|^2.
\end{align*}

On the good event $\mathcal E_{\lambda_n} = \{\|\Gamma\|_{\op} \le 1 / 2\}$, applying \Cref{lem:q_concentration} for the second term on the RHS, we have
\begin{align}
    &\E\Bigl[
    \bigl\|
    \Sigma^{1 / 2} \lambda_n^q Q^{-q} \beta
    \bigr\|^2
    \ind_{\mathcal E_{\lambda_n}}
    \Bigr]
    \lesssim
    \|B^{1 / 2} L^q z\|^2
    +
    \biggl(
    \eta_n
    +
    \frac{c_n^2}{\lambda_n^2}
    \biggr)
    \|L z\|^2.
    \label{eq:minimax_bias_apply_word}
\end{align}

With $z = P^{1 / 2} \beta$, we have
\begin{align*}
    S_q(\lambda_n) := \| B^{1 / 2} L^q z \|^2
    = \| B^{1 / 2} \lambda_n^q P^{-q + \frac{1}{2}} \beta \|^2
    &=
    \sum_i
    (c_n + d_i) \beta_i^2
    \Bigl(
    \frac{\lambda_n}{c_n + d_i + \lambda_n}
    \Bigr)^{2 q},
    \\
    \widetilde S_1(\lambda_n) := \| L z \|^2
    = \| \lambda_n P^{-1 / 2} \beta \|^2
    &=
    \sum_i
    \frac{\lambda_n^2 \beta_i^2}
    {c_n + d_i + \lambda_n}.
\end{align*}

Thus, we have
\begin{equation*}
    \E\Bigl[
    \bigl\|
    \Sigma^{1 / 2} \lambda_n^q Q^{-q} \beta
    \bigr\|^2
    \ind_{\mathcal E_{\lambda_n}}
    \Bigr]
    \lesssim
    S_q(\lambda_n)
    + \biggl( \eta_n + \frac{c_n^2}{\lambda_n^2} \biggr)
    \widetilde S_1(\lambda_n).
\end{equation*}

We bound these two sums using \Cref{lem:upper-sum-bounds}. If $c_n \le t_n$, then $\lambda_n = A t_n$ and \Cref{lem:upper-sum-bounds} gives
\begin{equation*}
    S_q(\lambda_n) \lesssim t_n^\nu,
    \qquad
    \widetilde S_1(\lambda_n) \lesssim \lambda_n,
    \qquad
    \frac{c_n^2}{\lambda_n^2} \widetilde S_1(\lambda_n)
    \lesssim r_{\per}(D, c_n).
\end{equation*}
With $\eta_n \lesssim t_n^\nu$ from \Cref{lem:clean-crossover}, we further have
\begin{align*}
    \eta_n \widetilde S_1(\lambda_n)
    \lesssim \eta_n \lambda_n
    \lesssim t_n^{\nu + 1}
    \lesssim t_n^\nu.
\end{align*}
Since $r_{\str, \cD}(c_n) \asymp t_n^\nu$ by \eqref{eq:r_str_scale_a}, we thus obtain
\begin{equation*}
    S_q(\lambda_n)
    + \biggl(\eta_n + \frac{c_n^2}{\lambda_n^2}\biggr)
    \widetilde S_1(\lambda_n)
    \lesssim r_{\str, \cD}(c_n) + r_{\per}(D, c_n).
\end{equation*}

If $c_n > t_n$, then $\lambda_n = A c_n$. By \Cref{lem:upper-sum-bounds}, both $S_q(\lambda_n)$ and $\widetilde S_1(\lambda_n)$ are bounded by a constant multiple of $r_{\per}(D, c_n)$. Since $\eta_n = o(1)$ (because $\eta_n \lesssim t_n^{\nu}$) and $c_n / \lambda_n = 1 / A$ (by definition of $\lambda_n$), we have
\begin{equation*}
    S_q(\lambda_n)
    + \biggl(\eta_n + \frac{c_n^2}{\lambda_n^2}\biggr)
    \widetilde S_1(\lambda_n)
    \lesssim r_{\per}(D, c_n).
\end{equation*}

Combining the two cases yields
\begin{equation*}
    \E\Bigl[
    \bigl\|
    \Sigma^{1 / 2} \lambda_n^q Q^{-q} \beta
    \bigr\|^2
    \ind_{\mathcal E_{\lambda_n}}
    \Bigr]
    \lesssim
    r_{\str, \cD}(c_n) + r_{\per}(D, c_n).
\end{equation*}

It remains to control the complement event $\mathcal E_{\lambda_n}^c$. Since $0 \preceq \lambda_n Q^{-1} \preceq I_p$, we have
\begin{equation*}
    \bigl\|
    \Sigma^{1 / 2} \lambda_n^q Q^{-q} \beta
    \bigr\|^2
    \le
    \|\Sigma\|_{\op}\|\beta\|^2
    \lesssim 1
\end{equation*}
uniformly over the model class. Since $\mathbb P_{\Sigma}(\mathcal E_{\lambda_n}^c) \le e^{-\delta n}$ uniformly over the class, its contribution is exponentially small. Since $r_{\mathrm{latent}, \cD}(c_n) \gtrsim n^{-1}$ by \Cref{lem:clean-crossover}, the contribution from the complement event is thus negligible, i.e., it is $o(r_{\mathrm{latent}, \cD}(c_n))$. This proves \eqref{eq:minimax_highbias}.

\textbf{Step 2:} Bias cost of the thresholding step.

For $c_n = 0$, the cutoff threshold is identically zero, so the bound below is immediate from Step 1. We therefore take $c_n > 0$ in this step. We show that
\begin{equation}
    \label{eq:minimax_threshold_bias}
    \sup_{D \in \mathcal D}
    \sup_{\theta \in \mathcal B_\nu(R, D)}
    \E\Bigl\|
    \Sigma^{1 / 2}
    \ind_{\{x < b c_n\}}(S)
    H_{q, \lambda}(S) \beta
    \Bigr\|^2
    \lesssim
    r_{\str, \cD} + r_{\per, \cD}.
\end{equation}

Indeed, first denote the thresholded response function
\begin{equation*}
    h(x) := \ind_{\{x < b c_n\}} H_{q, \lambda}(x).
\end{equation*}

Let $\gamma > 0$ and $\delta_\star > 0$ be the fixed constants from \Cref{lem:measurement_scale_comparison}, and recall the normalized effective dimension at the measurement noise scale:
\begin{equation*}
    \Psi_D(c_n)
    := \frac{1}{n} d_{\eff, \Sigma}(\gamma c_n)
    = \frac{1}{n} \sum_{j = 1}^p
    \frac{c_n + d_j}{(1 + \gamma) c_n + d_j}.
\end{equation*}
We consider two cases depending on the size of $\Psi_D(c_n)$.

If $\Psi_D(c_n) \le \delta_\star$, then on the concentration event $\mathcal E_{c_n}$ defined in \Cref{lem:measurement_scale_comparison}, which holds with probability at least $1 - e^{-\delta_\star n}$, we have
\begin{equation*}
    \Sigma
    \preceq
    \Sigma + \gamma c_n I_p
    \preceq
    2(S + \gamma c_n I_p).
\end{equation*}

Since $h(S)$ commutes with $S + \gamma c_n I_p$, this gives
\begin{align*}
    h(S) \Sigma h(S)
    &\preceq
    2 h(S) (S + \gamma c_n I_p) h(S)
    =
    2 \big( h(S) (S + \gamma c_n I_p)\big)^2
    (S + \gamma c_n I_p)^{-1}.
\end{align*}
Since $|h(x)| \le 1$ and $h$ is supported on $x < b c_n$, the operator norm satisfies
\begin{equation*}
    \|h(S) (S + \gamma c_n I_p)\|_{\op}
    \le
    (b + \gamma) c_n.
\end{equation*}
Moreover, we have on the same event that $(S + \gamma c_n I_p)^{-1} \preceq 2 \Sigma^{-1}$ and thus
\begin{equation*}
    h(S) \Sigma h(S)
    \preceq
    4(b + \gamma)^2 c_n^2 \Sigma^{-1}
    \lesssim
    c_n^2 \Sigma^{-1}.
\end{equation*}

On $\mathcal E_{c_n}$, we therefore obtain
\begin{align*}
    \Bigl\|
    \Sigma^{1 / 2}
    \ind_{\{x < b c_n\}}(S)
    H_{q, \lambda}(S) \beta
    \Bigr\|^2
    &=
    \|\Sigma^{1 / 2} h(S) \beta\|^2
    =
    \beta^\top h(S) \Sigma h(S) \beta
    \\
    &\lesssim
    c_n^2 \beta^\top \Sigma^{-1} \beta
    = c_n^2 \sum_i \frac{d_i^{\nu + 1} w_i^2}{(c_n + d_i)^3} \leq r_{\per}(D, c_n).
\end{align*}

The complement event $\mathcal E_{c_n}^{c}$ contributes only $e^{-\delta_\star n}$. Use $\|h(S)\|_{\op} \le 1$ together with the uniform bounds on $\|\Sigma\|_{\op}$ and $\|\beta\|$ and thus is $o(r_{\str, \cD})$. Hence we prove \eqref{eq:minimax_threshold_bias} when $\Psi_D(c_n) \le \delta_\star$.

On the other hand, when $\Psi_D(c_n) > \delta_\star$, then part~(ii) of \Cref{lem:measurement_scale_comparison} gives $c_n \le t_n$ for sufficiently large $n$, thus $\lambda_n = A t_n$. Since
\begin{equation*}
    0 \le H_{q, \lambda}(x)
    \le \frac{qx}{x + \lambda}
    \le \frac{qx}{\lambda},
\end{equation*}
we have $ \|h\|_{\infty} = \| \ind_{\{x < b c_n\}} H_{q, \lambda_n}(x) \|_{\infty} \le q b \frac{c_n}{\lambda_n}$.It follows that
\begin{equation*}
    \bigl\|\Sigma^{1 / 2} h(S) \beta\bigr\|^2
    \le \|\Sigma\|_{\op} \|h(S)\|_{\op}^2 \|\beta\|^2
    \lesssim \Bigl(\frac{c_n}{t_n}\Bigr)^2
    = o(t_n^\nu)
    = o(r_{\str, \cD}),
\end{equation*}
where $(c_n / t_n)^2 = o(r_{\str, \cD})$ is from \Cref{lem:measurement_scale_comparison}. This proves \eqref{eq:minimax_threshold_bias} in both cases.

Recall the proposed filter $G_n^*$ of our proposed estimator. Its bias is $\E B_X := \E\bigl\| \Sigma^{1 / 2} \{I - G_n^*(S)\} \beta \bigr\|^2$. From the decomposition
\begin{align*}
    I - G_n^*(S)
    =
    I - H_{q, \lambda}(S)
    +
    \ind_{\{x < b c_n\}}(S) H_{q, \lambda}(S)
    =
    \lambda^q Q^{-q}
    +
    \ind_{\{x < b c_n\}}(S) H_{q, \lambda}(S),
\end{align*}
we obtain the following bound on the total bias of the proposed estimator:
\begin{align*}
    \E B_X
    &\lesssim
    \E\bigl\|
    \Sigma^{1 / 2} \lambda^q Q^{-q} \beta
    \bigr\|^2
    +
    \E\Bigl\|
    \Sigma^{1 / 2}
    \ind_{\{x < b c_n\}}(S)
    H_{q, \lambda}(S) \beta
    \Bigr\|^2
    \lesssim
    r_{\str, \cD} + r_{\per, \cD},
\end{align*}
where the last inequality follows from Step 1 and Step 2.

\textbf{Step 3:} Variance of the proposed estimator.

Now we move to the variance bound. We show that
\begin{equation*}
    \E V_X(f_n^*)
    \lesssim
    \frac{N_D(\lambda_n)}{n}
    \lesssim r_{\str, \cD}(c_n).
\end{equation*}

The variance can be written as
\begin{equation*}
    V_X(f_n^*)
    =
    \frac{\tau^2}{n}
    \tr\bigl\{
    \Sigma S f_n^*(S)^2
    \bigr\}
    =
    \frac{\tau^2}{n} c_n
    \tr\bigl\{
     S f_n^*(S)^2
    \bigr\}
    +
    \frac{\tau^2}{n}
    \tr\bigl\{
    D S f_n^*(S)^2
    \bigr\}.
\end{equation*}
Let $g_n(x) := x f_n^*(x)^2$, from the inequality
\begin{equation*}
    0 \le
    H_{q, \lambda_n}(x)
    =
    1 - \Bigl(\frac{\lambda_n}{x + \lambda_n}\Bigr)^q
    =
    1 - \Bigl(1 - \frac{x}{x + \lambda_n}\Bigr)^q
    \le
    \min\Bigl\{1, \frac{qx}{x + \lambda_n}\Bigr\},
\end{equation*}
we have
\begin{equation*}
    0 \le g_n(x)
    \le
    \frac{H_{q, \lambda_n}(x)^2}{x}
    \le
    \frac{C}{x + \lambda_n},
    \qquad
    \operatorname{TV}(g_n)
    \le
    \frac{C}{\lambda_n}.
\end{equation*}
The TV bound is detailed in \Cref{lem:spectral_response_tv}.

On the good event $\mathcal E_{\lambda_n}$, by \Cref{lem:concentration_koltchinskii}, $\frac{1}{2} P \preceq Q$ and thus $Q^{-1} \preceq 2 P^{-1}$, and therefore
\begin{align}
    \frac{1}{n} \tr\{D g_n(S)\}
    &\lesssim
    \frac{1}{n} \tr\{D(S + \lambda_n I_p)^{-1}\}
    \lesssim
    \frac{1}{n} \tr\{D(\Sigma + \lambda_n I_p)^{-1}\}
    \le
    \frac{d_{\eff, D_n}(\lambda_n)}{n}
    \lesssim \frac{N_D(\lambda_n)}{n}
    \label{eq:var_clean_part_upper_bound}
\end{align}

The contribution from $\mathcal{E}_\lambda^c$ is negligible, since $g_n(x) \leq C / \lambda_n$, $\lambda_n^{-1} \lesssim t_n^{-1} \lesssim n^{1 / \nu}$ by \Cref{lem:crossover_properties}, while $\mathbb P(\mathcal E_{\lambda_n}^c) \le e^{-\delta n}$.

It remains to control the $c_n I_p$ trace. Its contribution is zero when $c_n = 0$, so for this part we suppose $c_n > 0$. Let $T := \{i : d_i \le c_n\}$ and $H := T^c$. Notice that $|H| \le N_D(c_n)$. Moreover, the covariance restricted to $T$ is bounded by $2 c_n I$. Define the Gram matrix restricted to $T$ by
\begin{equation*}
    K_T := \frac{1}{n} X_T X_T^\top \in \RR^{n \times n}.
\end{equation*}
Writing $X_T = Z_T \Sigma_T^{1 / 2}$, where $Z_T \in \mathbb{R}^{n \times |T|}$ has i.i.d. standard Gaussian entries, we have
\begin{equation*}
    \|K_T\|_{\op}
    \le
    \frac{1}{n}\|\Sigma_T\|_{\op}\|Z_T\|_{\op}^2
    \le
    \frac{2 c_n}{n}\|Z_T\|_{\op}^2.
\end{equation*}
The standard Gaussian bound on the largest singular value (see, for example, \citep{vershynin2018high}) gives the following inequality for every $t \ge 0$:
\begin{equation*}
    \mathbb P \bigl(
    \|Z_T\|_{\op} >
    \sqrt n + \sqrt{|T|} + t
    \bigr)
    \le e^{-t^2 / 2}.
\end{equation*}
Taking $t = \sqrt n$ and using $|T| \le p$ gives the following bound with probability at least $1 - e^{-n / 2}$:
\begin{equation*}
    \|K_T\|_{\op}
    \le
    2 c_n
    \biggl(2 + \sqrt{\frac {p}{n}}\biggr)^2.
\end{equation*}
Choose a fixed $b > 2(2 + \sqrt{\phi_+})^2$. For all sufficiently large $n$, it follows that $\|K_T\|_{\op} < b c_n$ with exponentially high probability. On this event, $\tr[g_n(K_T)] = 0$ because of the thresholding.

Since $g_n(0) = 0$, $\tr[g_n(K_T)] = \tr [g_n(X_T^\top X_T / n)]$. The matrix $ \frac{1}{n} X X^\top - K_T = \frac{1}{n} X_H X_H^\top$ is positive semidefinite and has rank at most $|H|$. Hence the rank trace inequality in \Cref{lem:trace_ineq} gives
\begin{equation*}
    \tr[g_n(S)]
    =
    \tr[g_n(X X^\top / n)]
    \lesssim
    |H| \lambda_n^{-1} \mathrel{\le} N_D(c_n) \lambda_n^{-1}.
\end{equation*}

Using \eqref{eq:scale_regularity} and $c_n \leq \lambda_n$ gives
\begin{align}
    \frac{c_n}{n} \E \tr [g_n(S)]
    &\lesssim
    \frac{c_n N_D(c_n)}{n \lambda_n}
    \lesssim \frac{N_D(\lambda_n)}{n}
    \label{eq:var_noise_part_upper_bound}.
\end{align}
Again, the exponentially small complement event is negligible. The bound in \eqref{eq:var_noise_part_upper_bound} holds trivially when $c_n = 0$. Combining \eqref{eq:var_clean_part_upper_bound} and \eqref{eq:var_noise_part_upper_bound} gives
\begin{equation*}
     \E V_X(f_n^*)
    \lesssim
     \frac{N_D(\lambda_n)}{n}.
\end{equation*}

From here, if $c_n \le t_n$, because $\lambda_n = A t_n \ge 2 t_n$, we have
\begin{equation*}
    \frac{N_D(\lambda_n)}{n}
    \le \frac{N_D(2 t_n)}{n} \le \eta_n \lesssim t_n^{\nu} \asymp r_{\str, \cD}(c_n).
\end{equation*}
If $c_n > t_n$, from \Cref{lem:clean-crossover}, we have $ \frac{N_D(\lambda_n)}{n} \lesssim r_{\str, \cD}(c_n)$.

Combining the bounds on the total bias and variance from Steps 1--3 gives
\begin{equation*}
    \sup_{D \in \cD}
    \sup_{\theta \in \cB_\nu(R, D)}
    \sup_{P_\varepsilon \in \mathcal E_n(\sigma_0^2)}
    R_n(\widehat\beta_n^\star; D, \theta, c_n)
    \lesssim
    r_{\str, \cD}(c_n) + r_{\per, \cD}(c_n).
\end{equation*}
This proves the desired minimax upper bound.

\textbf{Step 4:} Matching minimax lower bound.

We now show that the factor $\alpha_k(c_n)$ in \Cref{thm:general_lower_bound} is bounded away from zero uniformly over $k$ whenever $r_{\per}(D, c_n) > r_{\str}(D, c_n)$. The case $c_n = 0$ is trivial since $r_{\per, \cD} = 0$.

Suppose $c_n > 0$. Since the operator norm of $D$ is uniformly bounded, we have
\begin{equation*}
    r_{\per}(D, c_n)
    = R^2 \max_{k : d_k > 0}
    \frac{c_n^2 d_k^{\nu + 1}}{(c_n + d_k)^3}
    \lesssim c_n^{\min\{\nu, 2\}}.
\end{equation*}

On the other hand, taking $t = c_n^{1 / (\nu + 1)}$, we have $c_n \le t \le t_1$ for all sufficiently large $n$. The scale regularity bound \eqref{eq:scale_regularity} gives
\begin{equation*}
    N_D(t) \ge
    \frac{c_n N_D(c_n)}{C t}.
\end{equation*}
It follows that
\begin{align*}
    r_{\str}(D, c_n)
    &\gtrsim
    \min\biggl\{
        t^\nu, \frac{c_n N_D(c_n)}{nt}
    \biggr\} = c_n^{\nu / (\nu + 1)}
    \min\Bigl\{1, \frac{N_D(c_n)}{n}\Bigr\}
    \gtrsim
    c_n^{\nu / (\nu + 1)} \frac{N_D(c_n)}{n},
\end{align*}
where the last inequality follows from $N_D(c_n) \le p \lesssim n$.

Hence, whenever $r_{\per}(D, c_n) > r_{\str}(D, c_n)$, we obtain
\begin{equation*}
    \frac{N_D(c_n)}{n}
    \lesssim
    c_n^{\min\{\nu, 2\} - \nu / (\nu + 1)}
    = o(1).
\end{equation*}
Since $p \asymp n$, this implies $ |\{j : d_j \le c_n\}| \ge p - N_D(c_n) \asymp n$ and thus $\alpha_k(c_n) \asymp 1$ uniformly over $k$.

When $r_{\per}(D, c_n) \le r_{\str}(D, c_n)$, the latent contribution alone suffices for the lower bound. Combining the two cases and applying \Cref{thm:general_lower_bound} gives
\begin{equation*}
    \mathcal R_n^*(\mathcal D, c_n, \nu, R)
    \gtrsim
    \sup_{D \in \mathcal D}
    \bigl\{
        r_{\str}(D, c_n) + r_{\per}(D, c_n)
    \bigr\}.
\end{equation*}
All comparison constants are uniform over $D \in \mathcal D$. This completes the proof.
\end{proof}

\subsection{Helper lemmas}
\label{app:technical_lemmas}

In the following lemma, we study the scale of the latent functional under different regime of the measurement noise scale.

\begin{lemma}[Crossover scale and latent functional]
\label{lem:clean-crossover}
Assume \Cref{ass:latent_complexity,ass:effective_dimension} and let $0 \leq c_n \leq \bar c$ for a fixed $\bar c < \infty$. Define
\begin{equation*}
    \eta_n := \frac{N_{\mathcal D}(2 t_n)}{n}.
\end{equation*}
Then $\eta_n \lesssim t_n^{\nu} \to 0$ and the following bounds hold:
\begin{itemize}
    \item If $c_n \le t_n$, then
    \begin{equation}
        \label{eq:r_str_scale_a}
            r_{\str, \cD}(c_n) \asymp t_n^{\nu}.
    \end{equation}

    \item If $c_n > t_n$, the following bound holds for every $D \in \cD$:
    \begin{equation}
        \label{eq:r_str_scale_b}
            \frac{N_D(c_n)}{n} \lesssim r_{\str}(D, c_n).
    \end{equation}
\end{itemize}

Furthermore, we have $r_{\str, \cD}(c_n) \gtrsim n^{-1}$.
\end{lemma}

\begin{proof}
Fix $A \ge 2$. Since $A t_n > t_n$, the point $A t_n$ does not belong to the defining set
\begin{equation*}
    \Bigl\{
    t > 0 : R^2 t^\nu
    \le \frac{\sigma_0^2 N_{\mathcal D}(t)}{n}
    \Bigr\}
\end{equation*}
in \eqref{eq:clean-crossover-scale}. Taking $A = 2$, we have
\begin{equation*}
    \frac{\sigma_0^2 N_{\mathcal D}(2 t_n)}{n}
    <
    R^2(2 t_n)^\nu,
\end{equation*}
thus $\eta_n \lesssim t_n^{\nu}$, which converges to $0$ by \Cref{lem:crossover_properties}.

If $c_n \le t_n$, choose $t_0 = t_n / 2$. By monotonicity of $N_{\cD}(t)$ and the definition of $t_n$, it follows that $R^2 t_0^{\nu} < \sigma_0^2 N_{\cD}(t_0) / n$. Choose a particular $D_0 \in \cD$ such that its counting function is near the supremum, so that
\begin{equation*}
    R^2 t_0^{\nu}
    < \frac{\sigma_0^2 N_{\cD}(t_0)}{n}
    < 2 \frac{\sigma_0^2 N_{D_0}(t_0)}{n}.
\end{equation*}

Since $c_n \le t_n = 2 t_0$, we obtain
\begin{align*}
    r_{\str, \cD}(c_n)
    \ge r_{\str}(D_0, c_n)
    &\ge \min \biggl\{
        R^2 \frac{t_0^{\nu + 1}}{t_0 + c_n},
        \frac{\sigma_0^2 N_{D_0}(t_0)}{n}
    \biggr\} \\
    &\ge \min \Bigl\{
        \frac{1}{3} R^2 t_0^{\nu},
        \frac{1}{2} R^2 t_0^{\nu}
    \Bigr\}
    = \frac{1}{3} R^2 t_0^{\nu},
\end{align*}
hence we have the lower bound $r_{\str, \cD}(c_n) \gtrsim t_n^{\nu}$ of \eqref{eq:r_str_scale_a}. For the upper bound, from the inequality $t^{\nu + 1} / (t + c_n) \le t^{\nu}$, we have
\begin{equation*}
    r_{\str, \cD}(c_n) \le \sup_{t > 0}
    \min \biggl\{
        R^2 t^{\nu},
        \frac{\sigma_0^2 N_{\cD}(t)}{n}
    \biggr\}.
\end{equation*}
If $t < 2 t_n$, we have $R^2 t^{\nu} \lesssim t_n^{\nu}$. If $t \ge 2 t_n$, we have $N_{\cD}(t) / n \le N_{\cD}(2 t_n) / n = \eta_n \lesssim t_n^{\nu}$. Thus $r_{\str, \cD}(c_n) \lesssim t_n^{\nu}$ and we have $r_{\str, \cD}(c_n) \asymp t_n^{\nu}$ when $c_n \le t_n$.

If $c_n > t_n$, then $c_n$ is not in the defining set, and setting $t = c_n$ gives
\begin{align*}
    \frac{\sigma_0^2 N_D(c_n)}{n}
    \le \frac{\sigma_0^2 N_{\cD}(c_n)}{n}
    < R^2 c_n^{\nu}.
\end{align*}

Evaluating $r_{\str}(D, c_n)$ at $t = c_n$ gives
\begin{equation*}
    r_{\str}(D, c_n) \ge \min \biggl\{
        \frac{1}{2} R^2 c_n^{\nu},
        \frac{\sigma_0^2 N_D(c_n)}{n}
    \biggr\}
    \ge \frac{\sigma_0^2 N_D(c_n)}{2 n},
\end{equation*}
thus we have \eqref{eq:r_str_scale_b}.

Finally, recall that \Cref{ass:effective_dimension} implies $N_D(t_1) \geq 1$ for every $D \in \cD$. Evaluating $r_{\str}(D, c_n)$ at $t = t_1$ gives
\begin{equation*}
    r_{\str}(D, c_n)
    \geq \min\biggl\{
        R^2 \frac{t_1^{\nu + 1}}{t_1 + c_n},
        \frac{\sigma_0^2}{n}
    \biggr\}
    \gtrsim n^{-1},
\end{equation*}
uniformly over $D \in \cD$, since $t_1$ is fixed and $c_n$ is bounded. Hence, $r_{\str, \cD}(c_n) \gtrsim n^{-1}$.
\end{proof}

\begin{lemma}[Covariance concentration]
\label{lem:concentration_koltchinskii}
The normalized gap $\Gamma = P^{-1 / 2} (S - \Sigma) P^{-1 / 2}$ satisfies the following bounds.

\begin{enumerate}[(i)]
    \item There exists an absolute constant $C_{\mathrm{cov}} \ge 1$ such that, for every $0 < \lambda \le 1$ and every $u \ge 1$, with probability at least $1 - e^{-u}$,
    \begin{equation}
        \label{eq:lemma_gaussian_concentration}
        \|\Gamma\|_{\op}
        \le
        C_{\mathrm{cov}} \max\biggl\{
        \sqrt{\frac{d_{\eff, \Sigma}(\lambda) + u}{n}},
        \frac{d_{\eff, \Sigma}(\lambda) + u}{n}
        \biggr\}.
    \end{equation}

    \item Let $\lambda = \lambda_n := A \max\{t_n, c_n\}$. For a sufficiently large fixed $A \ge 2$, there exists a sufficiently small fixed $\delta > 0$ such that, uniformly over $D \in \cD$, the following bounds hold with probability at least $1 - e^{-\delta n}$:
    \begin{equation}
        \label{eq:good_event}
        \|\Gamma\|_{\op} \le \frac{1}{2},
        \qquad\text{and hence}\qquad
        \frac{1}{2} P \preceq Q \preceq \frac{3}{2} P.
    \end{equation}

    We denote this event by $\mathcal E_\lambda$.

    \item We have
    \begin{equation}
        \label{eq:Delta_fourth_moment}
         \E \|\Gamma\|_{\op}^4
         \lesssim
        \eta_n + \Bigl(\frac{c_n}{\lambda_n} \Bigr)^2.
    \end{equation}
\end{enumerate}
\end{lemma}

\begin{proof}[Proof of \Cref{lem:concentration_koltchinskii}]
We first prove part~(i). From its definition, $0 \preceq B = P^{-1 / 2} \Sigma P^{-1 / 2} \preceq I_p$ where $P = \Sigma + \lambda I_p$ and thus $\|B\|_{\op} \le 1$. Moreover, for $0 < \lambda \le 1$, the largest eigenvalue of $B$ satisfies
\begin{equation*}
    \|B\|_{\op}
    \ge
    \frac{c_n + d_1}{c_n + d_1 + \lambda}
    \ge
    \frac{d_1}{d_1 + 1}.
\end{equation*}
and since $d_1 \asymp 1$, it follows that $\|B\|_{\op} \asymp 1$. By definition, $\tr(B) = d_{\eff, \Sigma}(\lambda)$ and hence the effective rank $r(B) := \tr(B) / \| B\|_{\op} \asymp d_{\eff}(\lambda)$. Therefore, by the Gaussian sample covariance bound of \cite{koltchinskii2017concentration}, for every $u \ge 1$, with probability at least $1 - e^{-u}$, we have
\begin{equation*}
    \|\Gamma\|_{\op}
    \le
    C \max\biggl\{
    \sqrt{\frac{d_{\eff}(\lambda)}{n}},
    \frac{d_{\eff}(\lambda)}{n},
    \sqrt{\frac{u}{n}},
    \frac{u}{n}
    \biggr\}.
\end{equation*}
Using $\max\{\sqrt{x}, \sqrt{y}\} \le \sqrt{x + y}, \max\{x, y\} \le x + y$, we further obtain
\begin{equation*}
    \|\Gamma\|_{\op}
    \le
    C \max\biggl\{
    \sqrt{\frac{d_{\eff}(\lambda) + u}{n}},
    \frac{d_{\eff}(\lambda) + u}{n}
    \biggr\},
\end{equation*}
which proves \eqref{eq:lemma_gaussian_concentration}. For part (ii), we use the inequality to bound the effective dimension of $\Sigma$ by the effective dimension of $D$,
    \begin{equation*}
        \frac{c_n + d}{c_n + d + \lambda} \le \frac{d}{d + \lambda} + \frac{c_n}{\lambda} ,
    \end{equation*}
which, together with \Cref{ass:effective_dimension} at $t = \lambda_n = A \max\{t_n, c_n \}$ (this is valid because $t_n, c_n \to 0$ while $A$ is fixed), gives the following bound for sufficiently large $n$:
    \begin{equation}
        \label{eq:efN_Dim_lambda_n}
            \frac{d_{\mathrm{eff}, \Sigma}(\lambda_n)}{n}
             = \frac{1}{n} \sum_{i} \frac{c_n + d_i}{c_n + d_i + \lambda_n}
             \le C_{\mathrm{eff}} \frac{N_D(\lambda_n)}{n} + \frac{p}{n} \frac{c_n}{\lambda_n}
             \le  C_{\mathrm{eff}} \frac{N_{\cD}(\lambda_n)}{n} + \frac{p}{n} \frac{c_n}{\lambda_n}
             \le  C_{\mathrm{eff}} \eta_n + \frac{\phi_+}{A},
    \end{equation}
where the last inequality is because of $\lambda_n \ge 2 t_n$ and recall $\eta_n = N_{\cD}(2 t_n) / n$.

Choose $u = \delta n$, where $\delta > 0$ is a sufficiently small fixed constant. Hence, the following bound holds with probability at least $1 - e^{-\delta n}$:
\begin{equation*}
    \|\Gamma\|_{\op}
    \le
    C_{\mathrm{cov}}
    \max\biggl\{
    \sqrt{
     C_{\mathrm{eff}} \eta_n + \frac{\phi_+}{A}
    + \delta
    },
    \,
     C_{\mathrm{eff}} \eta_n + \frac{\phi_+}{A}
    + \delta
    \biggr\}.
\end{equation*}
From \Cref{lem:clean-crossover}, we have that $\eta_n \to 0$. Thus, by first choosing $A$ sufficiently large, then $\delta$ sufficiently small, and finally $n$ sufficiently large, we obtain an event $\mathcal E_\lambda$ of probability at least $1 - e^{-\delta n}$ on which
\begin{equation*}
    \|\Gamma\|_{\op} \le \frac{1}{2},
\end{equation*}
and from this event and the definition of $\Gamma$, we have $\frac{1}{2} P \preceq Q \preceq \frac{3}{2} P$, which proves \eqref{eq:good_event}. Notice that this holds uniformly over $D \in \cD$.

Finally, we prove part~(iii). By the moment bound at Corollary 2 in \cite{koltchinskii2017concentration}, applied to the normalized covariance $B$ with moment order $4$, we obtain
\begin{equation*}
    \bigl(
    \E\|\Gamma\|_{\op}^4
    \bigr)^{1 / 4}
    \lesssim
    \|B\|_{\op}
    \max\biggl\{
    \sqrt{\frac{\mathbf r(B)}{n}},
    \frac{\mathbf r(B)}{n}
    \biggr\}.
\end{equation*}
At $\lambda = \lambda_n$, we have $ \|B\|_{\op} \asymp 1$, $\mathbf r(B) \asymp d_{\eff, \Sigma}(\lambda_n)$ and \eqref{eq:efN_Dim_lambda_n} gives
\begin{equation*}
    \frac{d_{\eff, \Sigma}(\lambda_n)}{n} \lesssim \eta_n
    +
    \frac{c_n}{\lambda_n}.
\end{equation*}
It follows that
\begin{equation*}
    \E\|\Gamma\|_{\op}^4
    \lesssim
    \biggl(
    \frac{d_{\eff, \Sigma}(\lambda_n)}{n}
    \biggr)^2
    \lesssim
    \Bigl(
    \eta_n
    +
    \frac{c_n}{\lambda_n}
    \Bigr)^2
    \lesssim \eta_n + \Bigl( \frac{c_n}{\lambda_n} \Bigr)^2,
\end{equation*}
since $\eta_n = o(1)$ from \Cref{lem:clean-crossover}. This proves \eqref{eq:Delta_fourth_moment}.
\end{proof}

\begin{lemma}[Covariance comparison at the measurement error scale]
\label{lem:measurement_scale_comparison}
Define the following function for $c > 0$ and $\gamma > 0$:
\begin{equation*}
    \Psi_D(c) := \frac{1}{n} d_{\eff, D + c I_p}(\gamma c)
    = \frac{1}{n} \sum_{j = 1}^p
    \frac{c + d_j}{(1 + \gamma) c + d_j}.
\end{equation*}

Suppose $c_n > 0$. There exist fixed constants $\delta_\star > 0$ and $\gamma > 0$ such that, for all sufficiently large $n$ and every $D \in \cD$, exactly one of the following two cases holds:
\begin{enumerate}[(i)]
    \item If $\Psi_D(c_n) \le \delta_\star$, the following bound holds with probability at least $1 - e^{-\delta_\star n}$:
    \begin{equation}
        \label{eq:good_event_sub}
         \frac{1}{2}(\Sigma + \gamma c_n I_p)
         \preceq S + \gamma c_n I_p
         \preceq \frac{3}{2}(\Sigma + \gamma c_n I_p).
    \end{equation}
    We denote this event by $\mathcal E_{c_n}$.

    \item If $\Psi_D(c_n) > \delta_\star$, then $c_n \lesssim t_n^{\nu + 1}$, $c_n \le t_n$ for all sufficiently large $n$ and
    \begin{equation*}
        \Bigl(\frac{c_n}{t_n}\Bigr)^2 = o(t_n^{\nu}) = o(r_{\str, \cD}).
    \end{equation*}
\end{enumerate}
\end{lemma}

\begin{proof}[Proof of \Cref{lem:measurement_scale_comparison}]
Let $C_{\mathrm{cov}}$ be the constant in \Cref{lem:concentration_koltchinskii}. Set $\delta_\star := 1 / (32 C_{\mathrm{cov}}^2)$ and choose a fixed $\gamma > 0$ such that
\begin{equation}
    \label{eq:gamma}
    \frac{\phi_+}{1 + \gamma} \le \frac{\delta_\star}{2}.
\end{equation}
Take $n$ sufficiently large that $\gamma c_n \le 1$ and $\delta_\star n \ge 1$. We first prove part~(i). Apply~\eqref{eq:lemma_gaussian_concentration} at $\lambda = \gamma c_n$ with $u = \delta_\star n$. If $\Psi_D(c_n) = n^{-1} d_{\eff, \Sigma}(\gamma c_n) \le \delta_\star$, then
\begin{equation*}
    \frac{d_{\eff, \Sigma}(\gamma c_n) + u}{n} \le 2 \delta_\star,
\end{equation*}
and the definition of $\delta_\star$ then gives $C_{\mathrm{cov}} \max\{\sqrt{2 \delta_\star}, 2 \delta_\star\} \le \frac{1}{4} < \frac{1}{2}$. Thus part~(i) of \Cref{lem:concentration_koltchinskii} gives the event $\mathcal E_{c_n}$, of probability at least $1 - e^{-\delta_\star n}$, on which the normalized gap $\Gamma$ at $\lambda = \gamma c_n$ satisfies,
\begin{equation*}
    \bigl\|
    (\Sigma + \gamma c_n I_p)^{-1 / 2}
    (S - \Sigma)
    (\Sigma + \gamma c_n I_p)^{-1 / 2}
    \bigr\|_{\op}
    \le \frac{1}{2}.
\end{equation*}
This is equivalent to $ \frac{1}{2} (\Sigma + \gamma c_n I_p) \preceq (S + \gamma c_n I_p) \preceq \frac{3}{2} (\Sigma + \gamma c_n I_p)$, which proves \eqref{eq:good_event_sub}.

For part (ii), using the bound
\begin{equation*}
        \frac{c_n + d}{(1 + \gamma) c_n + d}
    \le \frac{d}{d + \gamma c_n} + \frac{1}{1 + \gamma}
\end{equation*}
gives
\begin{equation*}
    \Psi_D(c_n) = \frac{1}{n} d_{\eff, \Sigma}(\gamma c_n)
    \le \frac{d_{\mathrm{eff}, D}(\gamma c_n)}{n} + \frac{\phi_+}{1 + \gamma}.
\end{equation*}

Therefore, if $\Psi_D(c_n) > \delta_\star$, the definition of $\gamma$ in \eqref{eq:gamma} gives $ \frac{d_{\mathrm{eff}, D}(\gamma c_n)}{n} > \frac{\delta_\star}{2}$. For sufficiently large $n$, we have $\gamma c_n < t_1$, so \Cref{ass:effective_dimension} yields
\begin{equation*}
    N_D(\gamma c_n) \ge
    \frac{1}{C_{\mathrm{eff}}} d_{\eff, D}(\gamma c_n) \ge
    \frac{\delta_\star}{2 C_{\mathrm{eff}}} n =: \alpha_0 n.
\end{equation*}
By \Cref{lem:clean-crossover}, we also have $ \frac{N_D(2 t_n)}{n} \le \frac{N_{\mathcal D}(2 t_n)}{n} = \eta_n \lesssim t_n^\nu = o(1)$. Thus for all sufficiently large $n$,
\begin{equation*}
    N_D(2 t_n) \le \frac{\alpha_0}{2} n.
\end{equation*}
It follows from monotonicity of $N_D$ that $\gamma c_n < 2 t_n$ and that at least $\alpha_0 n / 2$ eigenvalues lie in $[\gamma c_n, 2 t_n)$. Summing their contribution gives
\begin{equation}
    \label{eq:c_bound}
     \frac{\alpha_0 n}{2} \gamma c_n
     \le \sum_{d_j < 2 t_n} d_j.
\end{equation}
Recall that \Cref{ass:effective_dimension} implies the tail bound
\begin{equation*}
    \sum_{d_j < t} d_j \lesssim t N_D(t),
    \qquad 0 < t \le t_1.
\end{equation*}
Applying this at $t = 2 t_n$ and then using the fact $\eta_n \lesssim t_n^{\nu}$ from \Cref{lem:clean-crossover} gives
\begin{equation*}
    \sum_{d_j < 2 t_n} d_j
    \lesssim t_n N_D(2 t_n)
    \lesssim n t_n^{\nu + 1}.
\end{equation*}
Combining with \eqref{eq:c_bound} proves $c_n \lesssim t_n^{\nu + 1}$. Since $\nu \ge 1$ and $t_n \to 0$, this implies $c_n \le t_n$ eventually and
\begin{equation*}
    \Bigl(\frac {c_n}{t_n}\Bigr)^2
    \lesssim t_n^{2 \nu}
    = o(t_n^\nu)
    = o(r_{\str, \cD}),
\end{equation*}
where the last step uses $r_{\str, \cD} \asymp t_n^{\nu}$ from \Cref{lem:clean-crossover}.
\end{proof}

\begin{lemma}[Gaussian fourth-order calculation]
\label{lem:gaussian_fourth_compute}
Under the notation introduced in the preliminaries, the following identity holds for every deterministic symmetric matrix $K \in \mathbb R^{p \times p}$:
\begin{equation*}
    \E(\Gamma K \Gamma)
    =
    \frac{1}{n} \bigl\{
    B K B + B \tr(B K)
    \bigr\}.
\end{equation*}
\end{lemma}

\begin{proof}
Let $y_r := P^{-1 / 2} x_r \sim N(0, B)$ and $A_r := y_r y_r^\top - B$, so that $\Gamma = \frac{1}{n} \sum_{r = 1}^n A_r$ and $\E A_r = 0$. Independence gives
\begin{equation*}
    \E(\Gamma K \Gamma)
    =
    \frac{1}{n^2}
    \sum_{r, s = 1}^n
    \E(A_r K A_s)
    =
    \frac{1}{n} \E(A K A),
\end{equation*}
where $A := y y^\top - B$ and $y \sim N(0, B)$. Expanding and using $\E(y y^\top) = B$ gives
\begin{equation*}
    \E(A K A)
    =
    \E\bigl[(y y^\top - B) K(y y^\top - B)\bigr]
    =
    \E(y y^\top K y y^\top) - B K B.
\end{equation*}
For symmetric $K$, Isserlis' formula gives $\E(y y^\top K y y^\top) = B \tr(B K) + 2B K B$. Substituting this moment gives $\E(A K A) = B K B + B \tr(B K)$. Substituting back gives
\begin{equation*}
    \E(\Gamma K \Gamma)
    =
    \frac{1}{n} \bigl\{
    B K B + B \tr(B K)
    \bigr\},
\end{equation*}
which proves the result.
\end{proof}

\begin{lemma}[$q$-order concentration]
\label{lem:q_concentration}
Let
\begin{equation*}
    L := I_p - B = \lambda P^{-1},
    \qquad
    M := (I_p + \Gamma)^{-1}.
\end{equation*}
At $\lambda = \lambda_n$, the following bound holds for every fixed integer $q \ge 1$ and every deterministic vector $z \in \mathbb R^p$:
\begin{equation}
    \label{eq:q_concentration_lem}
    \E\biggl[
    \Bigl\|
    B^{1 / 2} \bigl\{(M L)^q - L^q\bigr\} z
    \Bigr\|^2
    \ind_{\{\|\Gamma\|_{\op} \le 1 / 2\}}
    \biggr]
    \lesssim
    \biggl(
    \eta_n
    +
    \frac{c_n^2}{\lambda^2}
    \biggr)
    \|L z\|^2.
\end{equation}
The implicit constant may depend on the fixed integer $q$.
\end{lemma}

\begin{proof}[Proof of \Cref{lem:q_concentration}]
The normalized rows $P^{-1 / 2} x_r$ with $r = 1, \ldots, n,$ are i.i.d. from $N(0, B)$, and by definition we have
\begin{equation*}
    \Gamma
    =
    \frac{1}{n} \sum_{r = 1}^n
    \bigl(
    P^{-1 / 2} x_r x_r^\top P^{-1 / 2} - B
    \bigr).
\end{equation*}

From the identity $M = I_p - \Gamma + \Gamma^2 M$, we have $M L = L - \Gamma L + \Gamma^2 M L$. Upon raising this term to the $q$-th power, the unique term containing no factor of $\Gamma$ is $L^q$, while every other term retains a rightmost factor $L$. Every term that contains exactly one factor of $\Gamma$ has the form
\begin{equation*}
    L^r \Gamma L^s,
    \qquad
    r + s = q,\qquad s \ge 1.
\end{equation*}

For such a term, the Gaussian fourth-order identity from \Cref{lem:gaussian_fourth_compute}, applied with $K = L^r B L^r$, gives
\begin{align*}
    \E\bigl\|
    B^{1 / 2} L^r \Gamma L^s z
    \bigr\|^2
    &=
    z^\top L^s
    \E\bigl[
    \Gamma L^r B L^r \Gamma
    \bigr]
    L^s z
    \\
    &=
    \frac{1}{n}
    z^\top L^s
    \bigl\{
    B^3 L^{2 r}
    +
    \tr(B^2 L^{2 r}) B
    \bigr\}
    L^s z
    \\
    &\le
    \Bigl\{
    \frac{1}{n}
    +
    \frac{1}{n} \tr(B^2 L^{2 r})
    \Bigr\}
    \|L^s z\|^2,
\end{align*}
since $0 \preceq B, L \preceq I_p$ and $s \ge 1$. We also have $\|L^s z\| \le \|L z\|$ since $L \preceq I_p$. For the trace term we obtain
\begin{align*}
    \frac{1}{n} \tr(B^2 L^{2 r})
    &\le
    \frac{1}{n} \tr(B^2)
    =
    \frac{1}{n} \sum_{i = 1}^p
    \Bigl(
    \frac{c_n + d_i}{c_n + d_i + \lambda}
    \Bigr)^2
    \lesssim
    \eta_n
    +
    \frac{c_n^2}{\lambda^2},
\end{align*}
where the last inequality follows from $(a + b)^2 \le 2a^2 + 2b^2$ and the same argument used to establish \eqref{eq:efN_Dim_lambda_n}. Since $t_n \to 0$, $2t_n \leq t_1$ for sufficiently large $n$. Then, \Cref{ass:effective_dimension} implies $N_D(2t_n) \geq 1$, and thus $1 / n \leq \eta_n$ by the definition of $\eta_n$. Then, every term linear in $\Gamma$ satisfies
\begin{equation*}
    \E\bigl\|
    B^{1 / 2} L^r \Gamma L^s z
    \bigr\|^2
    \lesssim
    \biggl(
    \eta_n
    +
    \frac{c_n^2}{\lambda^2}
    \biggr)
    \|L z\|^2.
\end{equation*}

It remains to control the terms containing at least two factors of $\Gamma$. On the event $\|\Gamma\|_{\op} \le \frac{1}{2}$, we have $ \|M\|_{\op} = \|(I_p + \Gamma)^{-1}\|_{\op} \le 2$. Since $q$ is fixed, $\|B^{1 / 2}\|_{\op} \le 1$, $\|L\|_{\op} \le 1$, and $\|M\|_{\op} \le 2$, every such term that has at least two factors of $\Gamma$ on the LHS of \eqref{eq:q_concentration_lem} is bounded by
\begin{equation*}
    C_q\|\Gamma\|_{\op}^2\|L z\|.
\end{equation*}
Consequently, its squared contribution to \eqref{eq:q_concentration_lem} is bounded by $C_q \E\|\Gamma\|_{\op}^4\,\|L z\|^2$. Applying \Cref{lem:concentration_koltchinskii} at $\lambda = \lambda_n$ gives
\begin{equation*}
    \E\|\Gamma\|_{\op}^4
    \lesssim
    \eta_n
    +
    \Bigl(
    \frac{c_n}{\lambda}
    \Bigr)^2.
\end{equation*}

Thus all terms containing at least two factors of $\Gamma$ are also bounded by $ C_q \biggl(\eta_n + \frac{c_n^2}{\lambda^2}\biggr)\|L z\|^2$.

Since the number of terms in the expansion depends only on the fixed integer $q$, combining the linear and higher-order contributions proves
\begin{equation*}
    \E\biggl[
    \Bigl\|
    B^{1 / 2} \bigl\{(M L)^q - L^q\bigr\} z
    \Bigr\|^2
    \ind_{\{\|\Gamma\|_{\op} \le 1 / 2\}}
    \biggr]
    \lesssim
    \biggl(
    \eta_n
    +
    \frac{c_n^2}{\lambda^2}
    \biggr)
    \|L z\|^2.
\end{equation*}
\end{proof}

\Needspace{6\baselineskip}
\begin{lemma}[Sum bounds]
\label{lem:upper-sum-bounds}
For $\lambda > 0$, define
\begin{align*}
    \widetilde S_1(\lambda)
    :=
    \sum_i
    \frac{\lambda^2 \beta_i^2}
         {c_n + d_i + \lambda},
         \qquad
    S_q(\lambda)
    :=
    \sum_i
    (c_n + d_i) \beta_i^2
    \Bigl(
        \frac{\lambda}{c_n + d_i + \lambda}
    \Bigr)^{2 q}.
\end{align*}
Suppose $q > \nu / 2$ and fix $A \ge 2$. At $\lambda = \lambda_n := A \max\{t_n, c_n\}$, we have
\begin{equation}
    \widetilde S_1(\lambda_n) \lesssim \lambda_n,
    \qquad
    \frac{c_n^2}{\lambda_n^2} \widetilde S_1(\lambda_n)
    \lesssim r_{\per}(D, c_n),
    \label{eq:ME_S1_bounds}
\end{equation}
and when $c_n > t_n$, we have $\widetilde S_1(\lambda_n) \lesssim r_{\per}(D, c_n)$. Furthermore, the following bounds hold:
\begin{align}
    S_q(A t_n)
    &\lesssim
    R^2 t_n^{\nu},
    && c_n \le t_n,
    \label{eq:ME_Sq_clean}
    \\
    S_q(A c_n)
    &\lesssim
    r_{\per}(D, c_n),
    && c_n > 0.
    \label{eq:ME_Sq_floor}
\end{align}
The constants are uniform over the covariance class.
\end{lemma}

\begin{proof}
In the eigenbasis of $D$, for $d_i > 0$, the coefficients satisfy $\beta_i = \frac{d_i}{c_n + d_i} \theta_i = \frac{d_i^{(\nu + 1) / 2}}{c_n + d_i} w_i$ from the source ball condition. Hence $\beta_i^2 = \frac{d_i^{\nu + 1}}{(c_n + d_i)^2} w_i^2 \le d_i^{\nu - 1} w_i^2$. Since $\beta_i = 0$ for $d_i = 0$, we have $\|\beta\|_2^2 \lesssim R^2$. Using $\lambda^2 / (c_n + d_i + \lambda) \le \lambda$, we obtain $\widetilde S_1(\lambda) \le \lambda\|\beta\|_2^2 \lesssim \lambda$. We also obtain
\begin{align*}
    \frac{c_n^2}{\lambda^2} \widetilde S_1(\lambda)
    &=
    \sum_{i : d_i > 0}
    \frac{c_n^2 d_i^{\nu + 1}}
         {(c_n + d_i)^2(c_n + d_i + \lambda)}
    w_i^2
    \\
    &\le
    \sum_{i : d_i > 0}
    \frac{c_n^2 d_i^{\nu + 1}}
         {(c_n + d_i)^3}
    w_i^2
    \\
    &\le
    R^2
    \max_{i : d_i > 0}
    \frac{c_n^2 d_i^{\nu + 1}}
         {(c_n + d_i)^3}
    =
    r_{\per}(D, c_n),
\end{align*}
which proves \eqref{eq:ME_S1_bounds}. Furthermore, if $c_n > t_n$, then $c_n^2 / \lambda^2 = 1 / A^2$, and thus $\widetilde S_1(\lambda) \lesssim r_{\per}(D, c_n)$.

We next prove \eqref{eq:ME_Sq_clean}. Suppose $c_n \le t_n$ and set $\lambda = A t_n$, $x = d_i / t_n$, and $\rho = c_n / t_n \in [0, 1]$. For $d_i > 0$, the contribution of coordinate $i$ to $S_q(A t_n)$ is $w_i^2$ times
\begin{equation*}
    t_n^{\nu}
    \frac{x^{\nu + 1}}{x + \rho}
    \Bigl(
        \frac{A}{x + \rho + A}
    \Bigr)^{2 q}.
\end{equation*}
Since $2q > \nu$, the factor multiplying $t_n^\nu$ is at most $x^\nu \leq 1$ for $0 < x \leq 1$ and at most $A^{2q} x^{\nu - 2q} \leq A^{2q}$ for $x \geq 1$, uniformly in $\rho \in [0, 1]$. Coordinates with $d_i = 0$ contribute zero, so
\begin{equation*}
    S_q(A t_n)
    \lesssim
    t_n^{\nu} \sum_i w_i^2
    \lesssim
    R^2 t_n^{\nu}.
\end{equation*}

Finally, suppose $c_n > 0$, let $\lambda = A c_n$, and put $x = d_i / c_n$. For $d_i > 0$ and $w_i \ne 0$, the ratio between the $i$th contribution to $S_q(A c_n)$ and $c_n^2 d_i^{\nu + 1} w_i^2 / (c_n + d_i)^3$ is $A^{2q}(1 + x)^2 / (1 + A + x)^{2q}$, which is uniformly bounded for $x \ge 0$ since $q \ge 1$. It follows that
\begin{equation*}
    S_q(A c_n)
    \lesssim
    \sum_i
    \frac{c_n^2 d_i^{\nu + 1}}
         {(c_n + d_i)^3} w_i^2
    \le
    r_{\per}(D, c_n).
\end{equation*}
This proves \eqref{eq:ME_Sq_floor}.
\end{proof}

\Needspace{6\baselineskip}
\begin{lemma}[Rank--trace inequality]
\label{lem:trace_ineq}
Let $A, B \in \mathbb{R}^{d \times d}$ be symmetric positive semidefinite matrices. Let $g : [0, \infty) \to \mathbb{R}$ have finite total variation $\operatorname{TV}(g)$. Then
\begin{equation*}
    \bigl|
    \tr(g(A)) - \tr(g(B))
    \bigr|
    \le
    \operatorname{rank}(A - B)
    \operatorname{TV}(g).
\end{equation*}
\end{lemma}

\begin{proof}[Proof of \Cref{lem:trace_ineq}]
Let $F^A$ and $F^B$ be the empirical spectral distribution functions of $A$ and $B$. Lemma 2.2 of \cite{bai1999methodologies} gives
\begin{equation}
    \|F^A - F^B\|_\infty
    \le
    \frac{\operatorname{rank}(A - B)}{d}.
    \label{eq:bai_lemma}
\end{equation}
Since $F^A - F^B$ vanishes at both endpoints, Stieltjes integration by parts gives
\begin{equation*}
    \begin{aligned}
    \frac{1}{d} \bigl\{\tr(g(A)) - \tr(g(B))\bigr\}
    &=
    \int g\,d(F^A - F^B) =
    -\int(F^A - F^B)\,d g.
    \end{aligned}
\end{equation*}
It follows that
\begin{equation*}
    \frac{1}{d}
    \bigl|\tr(g(A)) - \tr(g(B))\bigr|
    \le
    \|F^A - F^B\|_\infty \operatorname{TV}(g),
\end{equation*}
and \eqref{eq:bai_lemma} proves the claim.
\end{proof}

\begin{lemma}[Total variation of the thresholded response]
\label{lem:spectral_response_tv}
Fix an integer $q \ge 1$. For $\lambda > 0$ and $t \ge 0$, define
\begin{equation*}
    H_{q, \lambda}(x)
    :=
    1 - \Bigl(\frac{\lambda}{x + \lambda}\Bigr)^q,
    \qquad
    g_{\lambda, t}(x)
    :=
    \ind_{\{x \ge t\}} \frac{H_{q, \lambda}(x)^2}{x},
\end{equation*}
with $g_{\lambda, t}(0) = 0$. Then
\begin{equation*}
    \operatorname{TV}(g_{\lambda, t})
    \le
    \frac{C_q}{\lambda}
\end{equation*}
uniformly over $t \ge 0$.
\end{lemma}

\begin{proof}
First consider the unthresholded function $g_{\lambda, 0}$. Writing
\begin{equation*}
    g_{\lambda, 0}(x)
    =
    \frac{1}{\lambda} \psi_q \Bigl(\frac{x}{\lambda}\Bigr),
    \qquad
    \psi_q(y)
    :=
    \frac{\{1 - (1 + y)^{-q}\}^2}{y},
\end{equation*}
we obtain
\begin{equation*}
    \operatorname{TV}(g_{\lambda, 0})
    =
    \frac{1}{\lambda}
    \int_0^\infty|\psi_q '(y)|\,d y.
\end{equation*}
For fixed $q$, we have $\psi_q(y) = q^2 y + O(y^2)$ as $y \to 0$ and $\psi_q(y) = y^{-1} + O(y^{-q - 1})$ as $y \to \infty$. Thus $\int_0^\infty|\psi_q '(y)|\,d y < \infty$ and $\|g_{\lambda, 0}\|_\infty \lesssim \lambda^{-1}$. Multiplication by $\ind_{\{x \ge t\}}$ adds only the jump $g_{\lambda, 0}(t)$, so
\begin{equation*}
    \operatorname{TV}(g_{\lambda, t})
    \le
    \operatorname{TV}(g_{\lambda, 0})
    +
    |g_{\lambda, 0}(t)|
    \lesssim
    \lambda^{-1}.
\end{equation*}
\end{proof}

\section{Proof of \Cref{thm:optimal_spectral_rate}}
\label{app:spectral_rate_proofs}

We recall the notation and preliminary results from \Cref{app:minimax_upper_preliminaries}. We first establish the lower bound and then prove the matching upper bound.

Since we consider a fixed covariance and signal $(\Sigma, \beta)$, we can assume $\Sigma$ to be diagonal with eigenvalues $s_i := c_n + d_i$ for $i \in [p]$ by a rotation using the eigenbasis of $\Sigma$. Indeed, let $D = V \Lambda V^\top$ be the eigendecomposition of $D$, and consider the rotated problem with
\begin{equation*}
    \widetilde X = XV,
    \qquad
    \widetilde\theta = V^\top \theta,
    \qquad
    \widetilde\beta = V^\top \beta.
\end{equation*}
Under this rotation, the covariate distribution becomes Gaussian with covariance $\widetilde\Sigma = V^\top \Sigma V = \Lambda + c_n I_p$, while the response remains unchanged: $\widetilde y = \widetilde X \widetilde\beta + \xi = X \beta + \xi = y$. By the orthogonal equivariance of spectral estimators, the prediction risk is invariant under this rotation. Hence, we may work in the population eigenbasis without loss of generality.

\subsection{Lower bound}

We prove separately the lower bounds corresponding to the clean covariance $D$ and to the noisy component $c_n I_p$.

\subsubsection{Lower bound on the latent part}

\begin{proposition}[Lower bound on latent part]
\label{prop:structured_lower_instance}
For every deterministic spectral function $f_n \in \cS$, we have
\begin{equation*}
    R_n(f_n) \gtrsim \bar r_{\str}(D, c_n).
\end{equation*}
\end{proposition}

\begin{proof}
We may assume that $R_n(f_n) < \infty$, since otherwise the lower bound is immediate. Write $G := G_n(S) = S f_n(S)$ and $s_i := c_n + d_i$, so that $\Sigma = \diag(s_1, \ldots, s_p)$. By the Cauchy--Schwarz inequality and $\E S = \Sigma$,
\begin{equation*}
    \E|G_{ii}|
    \leq
    \sqrt{s_i \E[e_i^\top S f_n(S)^2 e_i]}.
\end{equation*}
For $s_i > 0$, the RHS is finite by the finiteness of the variance term (see \eqref{eq:bias-var-decomp}). For $s_i = 0$, we have $S e_i = 0$ almost surely and hence $G_{ii} = 0$. We can therefore define $g_i := \E[G_{ii}]$.

We first lower bound the bias. For any diagonal sign matrix $J = \diag(\pm1, \ldots, \pm1)$, Gaussian column symmetry gives $S\stackrel{d}{=} JSJ$, and the spectral matrix function satisfies $G_n(JSJ) = J G_n(S) J$. Since $\Sigma$ is diagonal, we also have $J \Sigma J = \Sigma$. For fixed $S$, averaging the conditional bias over all $2^p$ sign matrices cancels the cross terms and gives
\begin{equation*}
    2^{-p} \sum_J \|(I - JGJ) \beta\|_\Sigma^2
    =
    2^{-p} \sum_J \|(I - G) J \beta\|_\Sigma^2
    =
    \sum_{i = 1}^p \beta_i^2 e_i^\top(I - G) \Sigma(I - G) e_i.
\end{equation*}
By symmetry, the expectation of this average is $\E B_X(f_n)$. For each $i$, retaining only the term with $k = i$ gives
\begin{equation*}
    e_i^\top(I - G) \Sigma(I - G) e_i
    =
    \sum_{k = 1}^p s_k(\delta_{ki} - G_{ki})^2
    \ge s_i(1 - G_{ii})^2.
\end{equation*}
Taking expectations and applying Jensen's inequality gives
\begin{equation}
    \E B_X(f_n)
    \ge
    \E\sum_{i = 1}^p s_i \beta_i^2(1 - G_{ii})^2
    \ge
    \sum_{i = 1}^p s_i \beta_i^2(1 - g_i)^2.
    \label{eq:clean_bias_lower_short}
\end{equation}

We next lower bound the variance. Since $G = S f_n(S)$, we have $e_i^\top G e_i = \langle S^{1 / 2} e_i, S^{1 / 2} f_n(S) e_i\rangle$. The Cauchy--Schwarz inequality gives
\begin{align*}
    g_i^2
    &=
    \Bigl[
    \E\bigl\langle
    S^{1 / 2} e_i, S^{1 / 2} f_n(S) e_i
    \bigr\rangle
    \Bigr]^2 \\
    &\le
    \E(e_i^\top S e_i)\,
    \E\bigl[e_i^\top f_n(S) S f_n(S) e_i\bigr] \\
    &=
    s_i \E\bigl[e_i^\top f_n(S) S f_n(S) e_i\bigr],
\end{align*}
where the last equality uses $\E(e_i^\top S e_i) = s_i$. The identity $S^\dagger G_n(S)^2 = S f_n(S)^2$ then gives
\begin{equation}
    \E V_X(f_n)
    =
    \frac{\tau^2}{n}
    \sum_{i = 1}^p
    s_i \E\bigl[e_i^\top f_n(S) S f_n(S) e_i\bigr]
    \ge
    \frac{\tau^2}{n} \sum_{i = 1}^p g_i^2.
    \label{eq:clean_variance_lower_short}
\end{equation}
Combining \eqref{eq:clean_bias_lower_short} and \eqref{eq:clean_variance_lower_short} gives
\begin{equation*}
    R_n(f_n)
    \ge
    \sum_{i = 1}^p
    \Bigl\{
        s_i \beta_i^2(1 - g_i)^2
        + \frac{\tau^2}{n} g_i^2
    \Bigr\}.
\end{equation*}
Minimizing coordinatewise over $g_i \in \RR$ gives
\begin{equation*}
    R_n(f_n)
    \ge
    \sum_{i = 1}^p
    \frac{s_i \beta_i^2(\tau^2 / n)}
         {s_i \beta_i^2 + \tau^2 / n}.
\end{equation*}

Recall that for $d_i > 0$, $s_i \beta_i^2 = (c_n + d_i) \beta_i^2 = d_i^2 \theta_i^2 / (c_n + d_i)$. The lower bound in the two-sided source condition \eqref{eq:me_two_sided_source} gives $d_i \theta_i^2 \gtrsim d_i^\nu / N_D(d_i)$, and therefore
\begin{equation}
    s_i \beta_i^2
    \gtrsim
    \frac{d_i^{\nu + 1}}
         {(c_n + d_i) N_D(d_i)}.
    \label{eq:structured-alpha-lower}
\end{equation}

Fix any $t > 0$ such that $m := N_D(t) \ge 1$. For every $i$ with $d_i \ge t$, monotonicity of $N_D$ gives $N_D(d_i) \le N_D(t) = m$. Moreover, the map $x \mapsto x^{\nu + 1} / (c_n + x)$ is increasing on $(0, \infty)$ for $\nu \ge 1$. Hence, by \eqref{eq:structured-alpha-lower}, we obtain
\begin{equation*}
    s_i \beta_i^2
    \gtrsim
    \frac{1}{m} \frac{t^{\nu + 1}}{t + c_n}
    =: a_t,
    \qquad d_i \ge t.
\end{equation*}
Since there are $m$ such coordinates, and the map $x \mapsto x(\tau^2 / n) / (x + \tau^2 / n)$ is increasing, the risk satisfies
\begin{align*}
    R_n(f_n)
    &\ge
    \sum_{i = 1}^p
    \frac{s_i \beta_i^2(\tau^2 / n)}
         {s_i \beta_i^2 + \tau^2 / n}
    \gtrsim
    m \frac{a_t(\tau^2 / n)}{a_t + \tau^2 / n}
    \gtrsim
    \min\Bigl\{m a_t, \frac{\tau^2 m}{n}\Bigr\}.
\end{align*}
Using the definition of $a_t$ and $\tau^2 \ge \sigma_0^2$ gives
\begin{equation*}
    R_n(f_n)
    \gtrsim
    \min\biggl\{
        \frac{t^{\nu + 1}}{t + c_n},
        \frac{\sigma_0^2 N_D(t)}{n}
    \biggr\}.
\end{equation*}
The bound also holds trivially when $N_D(t) = 0$. Since this holds for every $t > 0$, taking the supremum gives
\begin{equation*}
    R_n(f_n)
    \gtrsim
    \sup_{t > 0}
    \min\biggl\{
        \frac{t^{\nu + 1}}{t + c_n},
        \frac{\sigma_0^2 N_D(t)}{n}
    \biggr\}
    =
    \bar r_{\str}(D, c_n).
\end{equation*}
This proves the result.
\end{proof}

\subsubsection{Lower bound on the noise part}

We establish the lower bound on the measurement noise contribution by exploiting the orthogonal equivariance of spectral estimators. Although the covariance--signal pair is fixed in the instance-wise formulation, the risk of a spectral estimator is identical over all jointly rotated versions of this pair. This allows us to use a testing construction similar to that in the proof of \Cref{prop:general_minimax_floor}.

\begin{proposition}[Lower bound on the perturbation part]
\label{prop:pertubation_lower_instance}
Suppose $c_n > 0$ and let $m_0 := |\{j : d_j \le c_n\}|$. If $m_0 \ge 4$, then for every deterministic spectral function $f_n \in \cS$,
\begin{equation*}
    R_n(f_n) \gtrsim \min\Bigl\{1, \frac{m_0}{n}\Bigr\} c_n^2 \beta^\top \Sigma^{-1} \beta
    = \min\Bigl\{1, \frac{m_0}{n}\Bigr\} \bar r_{\per}(D, c_n, \theta).
\end{equation*}
The implicit constant is uniform over $f_n$.
\end{proposition}

\begin{proof}
By the bias-variance decomposition of a spectral estimator, its risk depends on the response noise distribution only through its conditional first and second moments. Thus we may restrict to independent Gaussian response noise without changing its risk. Conditional on $X$, we have $y \mid X \sim \mathcal N(X \beta, \tau^2 I_n)$ with $\tau^2 = \sigma_0^2 + \Delta$.

Let $w \in \mathbb R^p$ be an arbitrary unit vector and denote $s_w := w^\top \Sigma w$ and $b_w := w^\top \beta$. Since $\Sigma \succeq c_n I_p$, we have $s_w \ge c_n$. Define the tail subspace $\mathcal T := \operatorname{span}\{e_j : d_j \le c_n\}$ and consider the subspace $\mathcal V := \mathcal T \cap w^\perp \cap \beta^\perp$. Let $m := \dim(\mathcal V)$. Since $\dim(\mathcal T) = m_0$, we have $m \ge m_0 - 2 \ge m_0 / 2 \ge 2$. For any unit vector $v \in \mathcal V$, we have $v^\top w = 0$, $v^\top \beta = 0$, and $c_n \le v^\top \Sigma v \le 2c_n$.

By \Cref{lem:packing}, there exist unit vectors $v_1, \ldots, v_M \in \mathcal V$, with $M \ge 4$, satisfying $\|v_\ell - v_j\|_2^2 \ge c_{\mathrm{pack}}$ for $\ell \ne j$ and $\log M \ge c_M m$.

For each $\ell \in [M]$, we define the orthogonal matrix
\begin{equation*}
    U_\ell
    = I_p + (\cos t - 1)(w w^\top + v_\ell v_\ell^\top)
    + \sin t(v_\ell w^\top - w v_\ell^\top),
\end{equation*}
where the rotation angle $t > 0$ will be specified later. This matrix rotates $w$ toward $v_\ell$ by angle $t$ and acts as the identity operator on the orthogonal complement of $\operatorname{span}\{w, v_\ell\}$. This construction is similar to that used in the minimax lower bound proof, with $w$ now playing the role of the active direction $e_k$.

Define the rotated covariance and signals by $D_\ell = U_\ell D U_\ell^\top$, $\Sigma_\ell = U_\ell \Sigma U_\ell^\top$, $\theta_\ell = U_\ell \theta$, and $\beta_\ell = U_\ell \beta$. Since $v_\ell^\top \beta = 0$, we have
\begin{equation}
    \beta_\ell
    = \beta + (w^\top \beta)
    \{(\cos t - 1) w + \sin t\,v_\ell\}.
    \label{eq:instance_rotated_signal}
\end{equation}

Now we upper bound the KL divergence between the hypotheses. Let $P_0$ denote the joint distribution of $(X, y)$ under $(\Sigma, \beta, \tau^2)$ (the ground-truth parameters) and let $P_\ell$ denote the corresponding distribution under $(\Sigma_\ell, \beta_\ell, \tau_\ell^2)$ (the rotated parameters). The conditional response variance is identical across all hypotheses, since
\begin{equation*}
    \tau_\ell^2
    = \sigma_0^2 + c_n \theta_\ell^\top D_\ell
    \Sigma_\ell^{-1} \theta_\ell
    = \sigma_0^2 + c_n \theta^\top D \Sigma^{-1} \theta
    = \tau^2.
\end{equation*}
By the KL chain rule,
\begin{equation*}
    \KL(P_\ell\|P_0)
    = \KL(P_\ell^X\|P_0^X)
    + \E_{X \sim P_\ell^X}
    \KL(P_\ell^{y \mid X}\|P_0^{y \mid X}).
\end{equation*}

We first bound the design contribution. Since $\det(\Sigma_\ell) = \det(\Sigma)$, the Gaussian KL divergence formula gives
\begin{equation*}
    \KL(P_\ell^X\|P_0^X)
    = \frac{n}{2}
    \bigl\{\operatorname{tr}
    (\Sigma^{-1} U_\ell \Sigma U_\ell^\top) - p\bigr\}.
\end{equation*}
Write $v = v_\ell$ for brevity and let $A_\ell := U_\ell - I_p = (\cos t - 1)(w w^\top + v v^\top) + \sin t(v w^\top - w v^\top)$. Expanding the trace and using $\operatorname{tr}(A_\ell) = 2(\cos t - 1) \le 0$ (note that $v^\top w = 0$), we have
\begin{align*}
    \operatorname{tr}
    (\Sigma^{-1} U_\ell \Sigma U_\ell^\top) - p
    &= 2\operatorname{tr}(A_\ell)
    + \operatorname{tr}
    (\Sigma^{-1} A_\ell \Sigma A_\ell^\top) \\
    &\le \|\Sigma^{-1 / 2} A_\ell \Sigma^{1 / 2}\|_F^2.
\end{align*}
For any vectors $a, b \in \mathbb R^p$, we have $\|\Sigma^{-1 / 2} a b^\top \Sigma^{1 / 2}\|_F^2 = (a^\top \Sigma^{-1} a)(b^\top \Sigma b)$. Since $\Sigma \succeq c_n I_p$, it follows that $w^\top \Sigma^{-1} w \le 1 / c_n$ and $v^\top \Sigma^{-1} v \le 1 / c_n$. Moreover, $v^\top \Sigma v \le 2c_n$ and $w^\top \Sigma w = s_w$. Therefore,
\begin{align*}
    \|\Sigma^{-1 / 2} w w^\top \Sigma^{1 / 2}\|_F^2
    &\le \frac{s_w}{c_n},
    \qquad
    \|\Sigma^{-1 / 2} v v^\top \Sigma^{1 / 2}\|_F^2
    \le 2, \\
    \|\Sigma^{-1 / 2} v w^\top \Sigma^{1 / 2}\|_F^2
    &\le \frac{s_w}{c_n},
    \qquad
    \|\Sigma^{-1 / 2} w v^\top \Sigma^{1 / 2}\|_F^2
    \le 2.
\end{align*}
Combining these inequalities and using $s_w / c_n \ge 1$, we obtain
\begin{equation*}
    \|\Sigma^{-1 / 2} A_\ell \Sigma^{1 / 2}\|_F^2
    \lesssim
    \frac{s_w}{c_n}
    \bigl\{\sin^2 t + (1 - \cos t)^2\bigr\}.
\end{equation*}
Let $\alpha := \min\{1, m / n\}$ and $t := \sqrt{\epsilon_0 \alpha c_n / s_w}$, where $\epsilon_0 \in (0, 1)$ is a sufficiently small fixed constant. Since $s_w \ge c_n$ and $\alpha \le 1$, we have $t^2 \le \epsilon_0 < 1$. Using $\sin^2 t \le t^2$ and $(1 - \cos t)^2 \le t^4 / 4$, we obtain
\begin{equation*}
    \KL(P_\ell^X\|P_0^X)
    \lesssim n \frac{s_w}{c_n}(t^2 + t^4)
    \lesssim n \frac{s_w}{c_n} t^2
    = n \epsilon_0 \alpha
    \le \epsilon_0 m,
\end{equation*}
where the last inequality follows from $n \alpha = \min\{n, m\}$.

We next bound the conditional response contribution. As in the proof of \Cref{prop:general_minimax_floor}, we have
\begin{equation*}
    \E_{X \sim P_\ell^X}
    \KL(P_\ell^{y \mid X}\|P_0^{y \mid X})
    = \frac{n}{2 \tau^2}
    (\beta_\ell - \beta)^\top
    \Sigma_\ell(\beta_\ell - \beta).
\end{equation*}
From the construction of $U_\ell$ and \eqref{eq:instance_rotated_signal}, we have $U_\ell^\top(\beta_\ell - \beta) = b_w\{(1 - \cos t) w + \sin t\,v_\ell\}$, where $b_w = w^\top \beta$. Consequently, using $v_\ell^\top \Sigma v_\ell \le 2c_n$,
\begin{align*}
    (\beta_\ell - \beta)^\top
    \Sigma_\ell(\beta_\ell - \beta)
    &= \|\Sigma^{1 / 2} U_\ell^\top
    (\beta_\ell - \beta)\|_2^2 \\
    &\le 2b_w^2
    \bigl\{s_w(1 - \cos t)^2 + 2c_n \sin^2 t\bigr\} \\
    &\lesssim b_w^2(s_w t^4 + c_n t^2).
\end{align*}
By the choice of $t$,
\begin{equation*}
    s_w t^4 + c_n t^2
    = \epsilon_0^2 \alpha^2 \frac{c_n^2}{s_w}
    + \epsilon_0 \alpha \frac{c_n^2}{s_w}
    \lesssim \epsilon_0 \alpha \frac{c_n^2}{s_w}.
\end{equation*}
Since $s_w \ge c_n$, $c_n$ is bounded, $b_w^2 \le \|\beta\|_2^2 \le \|\theta\|_2^2 \lesssim 1$, and $\tau^2 \ge \sigma_0^2 > 0$, we obtain
\begin{equation*}
    \E_{X \sim P_\ell^X}
    \KL(P_\ell^{y \mid X}\|P_0^{y \mid X})
    \lesssim n \epsilon_0 \alpha
    \le \epsilon_0 m.
\end{equation*}
Combining the two contributions, there exists a fixed constant $C > 0$, independent of $w$, $\ell$, and $n$, such that $\KL(P_\ell\|P_0) \le C \epsilon_0 m$ for every $\ell \in [M]$. Recall that $\log M \ge c_M m$. Choosing $\epsilon_0 \le c_M / (4C)$ gives $\KL(P_\ell\|P_0) \le \frac14 \log M$ for every $\ell \in [M]$.

By the same application of Fano's inequality as in the proof of \Cref{prop:general_minimax_floor}, we obtain
\begin{equation*}
    \inf_{\widehat V}
    \frac{1}{M} \sum_{\ell = 1}^M
    P_\ell(\widehat V \ne \ell)
    \ge
    1 - \frac{M^{-1} \sum_{\ell = 1}^M
    \KL(P_\ell\|P_0) + \log2}{\log M}
    \ge \frac14,
\end{equation*}
where the last inequality follows from $M \ge 4$ and the KL divergence bound above.

We next convert this testing lower bound into a prediction risk lower bound. By \eqref{eq:instance_rotated_signal}, for any $\ell \ne j$,
\begin{equation*}
    \|\beta_\ell - \beta_j\|_2^2
    = b_w^2 \sin^2 t\,\|v_\ell - v_j\|_2^2
    \ge c_{\mathrm{pack}} b_w^2 \sin^2 t.
\end{equation*}
Since $t \in (0, 1]$, there exists an absolute constant $a_0 > 0$ such that $\sin^2 t \ge a_0 t^2$. Hence, defining $\omega_{\min}^2 := \min_{\ell \ne j} \|\beta_\ell - \beta_j\|_2^2$, we have $\omega_{\min}^2 \gtrsim b_w^2 t^2$.

For an arbitrary estimator $\widehat\beta$, define the nearest-neighbor classifier $\widehat V := \arg\min_{j \in [M]} \|\widehat\beta - \beta_j\|_2$.
In case of a tie, choose the smallest minimizing index.
As in the proof of \Cref{prop:general_minimax_floor}, the triangle inequality gives $\|\widehat\beta - \beta_\ell\|_2^2 \ge (\omega_{\min}^2 / 4) \ind_{\{\widehat V \ne \ell\}}$.
Since $\Sigma_\ell \succeq c_n I_p$, we obtain
\begin{equation*}
    \|\widehat\beta - \beta_\ell\|_{\Sigma_\ell}^2
    \ge \frac{c_n \omega_{\min}^2}{4}
    \ind_{\{\widehat V \ne \ell\}}.
\end{equation*}
Taking expectations under $P_\ell$, averaging over the hypotheses $\ell \in [M]$, and applying the testing lower bound yields
\begin{equation*}
    \frac{1}{M} \sum_{\ell = 1}^M
    \E_\ell\|\widehat\beta - \beta_\ell\|_{\Sigma_\ell}^2
    \gtrsim c_n \omega_{\min}^2
    \gtrsim c_n b_w^2 t^2
    = \epsilon_0 \alpha c_n^2 \frac{b_w^2}{s_w}.
\end{equation*}

Now take $\widehat\beta = \widehat\beta_{f_n}$ to be a spectral estimator. Since the joint rotation of the covariance and regression coefficient $(\Sigma, \beta)$ does not change the risk (see the first part of \Cref{app:proof_minimax_upper_bound}), we have
\begin{equation*}
    R_n(f_n)
    = \frac{1}{M} \sum_{\ell = 1}^M
    \E_\ell\|\widehat\beta_{f_n} - \beta_\ell\|_{\Sigma_\ell}^2
    \gtrsim \alpha c_n^2
    \frac{(w^\top \beta)^2}{w^\top \Sigma w}.
\end{equation*}
Since $m \ge m_0 / 2$, we further have
\begin{equation*}
    R_n(f_n)
    \gtrsim
    \min\Bigl\{1, \frac{m_0}{n}\Bigr\}
    c_n^2 \frac{(w^\top \beta)^2}{w^\top \Sigma w}.
\end{equation*}
This lower bound holds for every unit vector $w$, with an implicit constant independent of $w$. By the Cauchy--Schwarz inequality,
\begin{equation*}
    (w^\top \beta)^2
    = \langle\Sigma^{1 / 2} w, \Sigma^{-1 / 2} \beta\rangle^2
    \le (w^\top \Sigma w)(\beta^\top \Sigma^{-1} \beta),
\end{equation*}
with equality when $w$ is proportional to $\Sigma^{-1} \beta$. If $\beta = 0$, the desired lower bound is trivial. Otherwise, choosing $w = \Sigma^{-1} \beta / \|\Sigma^{-1} \beta\|_2$ gives
\begin{equation*}
    R_n(f_n)
    \gtrsim
    \min\Bigl\{1, \frac{m_0}{n}\Bigr\}
    c_n^2 \beta^\top \Sigma^{-1} \beta
    =
    \min\Bigl\{1, \frac{m_0}{n}\Bigr\}
    \bar r_{\per}(D, c_n, \theta),
\end{equation*}
which proves the result.
\end{proof}

\subsubsection{Completion of the total lower bound}

\begin{proof}[Proof of the lower bound in \Cref{thm:optimal_spectral_rate}]
First, for every deterministic spectral function $f_n$, \Cref{prop:structured_lower_instance} gives
\begin{equation*}
    R_n(f_n) \gtrsim \bar r_{\str}(D, c_n).
\end{equation*}
If $c_n = 0$, the noise functional vanishes and this gives the desired lower bound.

Suppose now that $c_n > 0$. We show that whenever $\bar r_{\per} > \bar r_{\str}$, the number of latent eigenvalues below the measurement error scale is of order $n$. The argument follows the corresponding step in the proof of \Cref{thm:minimax_matching}.

Since $\Sigma \succeq c_n I_p$ and $\|\beta\|_2 \le \|\theta\|_2 \lesssim 1$, we have
\begin{equation*}
    \bar r_{\per}(D, c_n, \theta)
    = c_n^2 \beta^\top \Sigma^{-1} \beta
    \le c_n \|\beta\|_2^2
    \lesssim c_n.
\end{equation*}
On the other hand, taking $t = c_n^{1 / (\nu + 1)}$, we have $c_n \le t \le t_1$ for all sufficiently large $n$. By the scale regularity property \eqref{eq:scale_regularity},
\begin{equation*}
    N_D(t) \gtrsim \frac{c_n N_D(c_n)}{t}.
\end{equation*}
Evaluating the latent functional at this scale gives
\begin{align*}
    \bar r_{\str}(D, c_n)
    &\gtrsim \min\biggl\{t^\nu, \frac{c_n N_D(c_n)}{nt}\biggr\}
    = c_n^{\nu / (\nu + 1)} \min\Bigl\{1, \frac{N_D(c_n)}{n}\Bigr\}
    \gtrsim c_n^{\nu / (\nu + 1)} \frac{N_D(c_n)}{n},
\end{align*}
where the last inequality follows from $N_D(c_n) \le p \lesssim n$.

Hence, whenever $\bar r_{\per} > \bar r_{\str}$,
\begin{equation*}
    \frac{N_D(c_n)}{n}
    \lesssim c_n^{1 / (\nu + 1)}
    = o(1).
\end{equation*}
Since $p \asymp n$, it follows that $ m_0 := |\{j : d_j \le c_n\}| \ge p - N_D(c_n) \asymp n$. In particular, $m_0 \ge 4$ for all sufficiently large $n$ and $\min\{1, m_0 / n\} \asymp 1$. Thus, by \Cref{prop:pertubation_lower_instance},
\begin{equation*}
    R_n(f_n) \gtrsim \bar r_{\per}(D, c_n, \theta).
\end{equation*}

When $\bar r_{\per} \le \bar r_{\str}$, the latent lower bound alone suffices. Combining the two cases, we obtain
\begin{equation*}
    R_n(f_n) \gtrsim \bar r_{\str}(D, c_n) + \bar r_{\per}(D, c_n, \theta).
\end{equation*}
Since the implicit constant is uniform over all deterministic spectral functions, taking the infimum over the spectral estimator class completes the proof.
\end{proof}

\subsection{Upper bound}

The upper bound argument follows the minimax upper bound argument in \Cref{app:minimax_upper_proofs}, with the instance-specific bounds on the bias obtained from \Cref{lem:instance-upper-sum-bounds}.

\begin{proof}[Proof of the upper bound in
\Cref{thm:optimal_spectral_rate}] Throughout the proof, let $\lambda_n = A \max\{t_{D, n}, c_n\}$ and $\eta_n = N_D(2t_{D, n}) / n$. We apply the helper lemmas from the minimax upper bound proof in \Cref{app:technical_lemmas} to the singleton covariance class $\{D\}$ with auxiliary radius $R = 1$, so that the corresponding crossover scale is $t_{D, n}$ and the latent functional is $\bar r_{\str}(D, c_n)$. In particular, by \Cref{lem:crossover_properties,lem:clean-crossover}, we have $t_{D, n} \to 0$, $t_{D, n} \gtrsim n^{-1 / \nu}$, $\eta_n \lesssim t_{D, n}^\nu$, and $\bar r_{\str}(D, c_n) \gtrsim n^{-1}$. Recall also that $\|\beta\|_2 \le \|\theta\|_2 \lesssim 1$ under the fixed-instance assumptions and that $\|\Sigma\|_{\op}$ is uniformly bounded.

\textbf{Step 1:} Bias upper bound of the unthresholded $q$-fold iterated Tikhonov estimator.

For a fixed integer $q > \nu / 2$, we show that
\begin{equation*}
    \E\bigl\|\Sigma^{1 / 2} \lambda_n^q Q^{-q} \beta\bigr\|^2
    \lesssim
    \bar r_{\str}(D, c_n) + \bar r_{\per}(D, c_n, \theta).
\end{equation*}
By \Cref{lem:concentration_koltchinskii}, the concentration event $\mathcal E_{\lambda_n} = \{\|\Gamma\|_{\op} \le 1 / 2\}$ holds with probability at least $1 - e^{-\delta n}$ for some fixed $\delta > 0$. The concentration argument leading to \eqref{eq:minimax_bias_apply_word} applies here without change and gives
\begin{align*}
    \E\Bigl[
    \bigl\|\Sigma^{1 / 2} \lambda_n^q Q^{-q} \beta\bigr\|^2
    \ind_{\mathcal E_{\lambda_n}}
    \Bigr]
    &\lesssim
    \|B^{1 / 2} L^q z\|^2
    +
    \biggl(\eta_n + \frac{c_n^2}{\lambda_n^2}\biggr)
    \|Lz\|^2 \\
    &=
    S_q(\lambda_n)
    +
    \biggl(\eta_n + \frac{c_n^2}{\lambda_n^2}\biggr)
    \widetilde S_1(\lambda_n),
\end{align*}
where $z = P^{1 / 2} \beta$, and $S_q(\lambda_n)$ and $\widetilde S_1(\lambda_n)$ are defined in \Cref{lem:instance-upper-sum-bounds}.

We bound these two sums using \Cref{lem:instance-upper-sum-bounds}. If $c_n \le t_{D, n}$, then $\lambda_n = A t_{D, n}$, and the lemma gives
\begin{equation*}
    S_q(\lambda_n) \lesssim t_{D, n}^{\nu},
    \qquad
    \widetilde S_1(\lambda_n) \lesssim \lambda_n,
    \qquad
    \frac{c_n^2}{\lambda_n^2} \widetilde S_1(\lambda_n)
    \le \bar r_{\per}(D, c_n, \theta).
\end{equation*}
With $\eta_n \lesssim t_{D, n}^{\nu}$, we further have $\eta_n \widetilde S_1(\lambda_n) \lesssim \eta_n \lambda_n \lesssim t_{D, n}^{\nu + 1} \lesssim t_{D, n}^{\nu}$. Since $\bar r_{\str}(D, c_n) \asymp t_{D, n}^{\nu}$ by \Cref{lem:clean-crossover}, we thus obtain
\begin{equation*}
    S_q(\lambda_n)
    +
    \biggl(\eta_n + \frac{c_n^2}{\lambda_n^2}\biggr)
    \widetilde S_1(\lambda_n)
    \lesssim
    \bar r_{\str}(D, c_n) + \bar r_{\per}(D, c_n, \theta).
\end{equation*}

If $c_n > t_{D, n}$, then $\lambda_n = A c_n$. By \Cref{lem:instance-upper-sum-bounds}, both $S_q(\lambda_n)$ and $\widetilde S_1(\lambda_n)$ are bounded by a constant multiple of $\bar r_{\per}(D, c_n, \theta)$. Since $\eta_n = o(1)$ and $c_n / \lambda_n = 1 / A$, we have
\begin{equation*}
    S_q(\lambda_n)
    +
    \biggl(\eta_n + \frac{c_n^2}{\lambda_n^2}\biggr)
    \widetilde S_1(\lambda_n)
    \lesssim
    \bar r_{\per}(D, c_n, \theta).
\end{equation*}
Combining the two cases yields
\begin{equation*}
    \E\Bigl[
    \bigl\|\Sigma^{1 / 2} \lambda_n^q Q^{-q} \beta\bigr\|^2
    \ind_{\mathcal E_{\lambda_n}}
    \Bigr]
    \lesssim
    \bar r_{\str}(D, c_n) + \bar r_{\per}(D, c_n, \theta).
\end{equation*}

It remains to control the complement event $\mathcal E_{\lambda_n}^c$. Since $0 \preceq \lambda_n Q^{-1} \preceq I_p$, we have $\|\Sigma^{1 / 2} \lambda_n^q Q^{-q} \beta\|^2 \le \|\Sigma\|_{\op}\|\beta\|^2 \lesssim 1$. Thus, the contribution from the complement event is $O(e^{-\delta n}) = o(\bar r_{\str}(D, c_n))$, which proves the desired bias bound.

\textbf{Step 2:} Bias cost of the thresholding step.

For $c_n = 0$, the additional bias due to thresholding vanishes. We therefore take $c_n > 0$ in this step. We show that
\begin{equation*}
    \E\bigl\|\Sigma^{1 / 2} h(S) \beta\bigr\|^2
    \lesssim
    \bar r_{\str}(D, c_n) + \bar r_{\per}(D, c_n, \theta),
\end{equation*}
where $h(x) := \ind_{\{x < b c_n\}} H_{q, \lambda_n}(x)$.

Let $\gamma > 0$ and $\delta_\star > 0$ be the fixed constants from \Cref{lem:measurement_scale_comparison}, and recall the normalized effective dimension
\begin{equation*}
    \Psi_D(c_n)
    := \frac{1}{n} d_{\eff, \Sigma}(\gamma c_n)
    = \frac{1}{n} \sum_{j = 1}^p
    \frac{c_n + d_j}{(1 + \gamma) c_n + d_j}.
\end{equation*}
As in Step 2 of the minimax upper bound proof, we consider two cases depending on the size of $\Psi_D(c_n)$.

If $\Psi_D(c_n) \le \delta_\star$, then on the concentration event $\mathcal E_{c_n}$ defined in \Cref{lem:measurement_scale_comparison}, which holds with probability at least $1 - e^{-\delta_\star n}$, the same matrix comparison argument as in the minimax proof gives $h(S) \Sigma h(S) \preceq 4(b + \gamma)^2 c_n^2 \Sigma^{-1}$. On $\mathcal E_{c_n}$, we therefore obtain
\begin{align}
    \bigl\|\Sigma^{1 / 2} h(S) \beta\bigr\|^2
    &=
    \beta^\top h(S) \Sigma h(S) \beta
    \lesssim
    c_n^2 \beta^\top \Sigma^{-1} \beta \notag\\
    &=
    c_n^2 \sum_i \frac{\beta_i^2}{c_n + d_i}
    =
    \sum_i \frac{c_n^2 d_i^2 \theta_i^2}{(c_n + d_i)^3}
    =
    \bar r_{\per}(D, c_n, \theta).
    \label{eq:spectral_threshold_reduce}
\end{align}

To control the complement event $\mathcal E_{c_n}^c$, recall that $\|h\|_\infty \le qb c_n / \lambda_n$ and
\begin{equation*}
    c_n^2\|\beta\|^2
    \le
    (c_n + \bar d) c_n^2
    \sum_i \frac{\beta_i^2}{c_n + d_i}
    =
    (c_n + \bar d) \bar r_{\per}(D, c_n, \theta).
\end{equation*}
Together with the uniform bound on $\|\Sigma\|_{\op}$, this gives
\begin{align*}
    \E\Bigl[
    \|\Sigma^{1 / 2} h(S) \beta\|^2
    \ind_{\mathcal E_{c_n}^c}
    \Bigr]
    &\lesssim
    \|h\|_\infty^2\|\beta\|^2
    \Pr(\mathcal E_{c_n}^c)\\
    &\lesssim
    \bar r_{\per}(D, c_n, \theta)
    \lambda_n^{-2} e^{-\delta_\star n}
    =
    o(\bar r_{\per}(D, c_n, \theta)),
\end{align*}
where the last equality follows from $\lambda_n \ge A t_{D, n}$ and $t_{D, n}^{-1} \lesssim n^{1 / \nu}$. Together with \eqref{eq:spectral_threshold_reduce}, this proves that $\E\|\Sigma^{1 / 2} h(S) \beta\|^2 \lesssim \bar r_{\per}(D, c_n, \theta)$ when $\Psi_D(c_n) \le \delta_\star$.

On the other hand, if $\Psi_D(c_n) > \delta_\star$, then \Cref{lem:measurement_scale_comparison} gives $c_n \le t_{D, n}$ for sufficiently large $n$, so that $\lambda_n = A t_{D, n}$. Since $\|h\|_\infty \le qb c_n / \lambda_n$, it follows that
\begin{equation*}
    \bigl\|\Sigma^{1 / 2} h(S) \beta\bigr\|^2
    \le
    \|\Sigma\|_{\op}\|h(S)\|_{\op}^2\|\beta\|^2
    \lesssim
    \Bigl(\frac{c_n}{t_{D, n}}\Bigr)^2
    =
    o(t_{D, n}^{\nu})
    =
    o(\bar r_{\str}(D, c_n)),
\end{equation*}
where the first equality follows from \Cref{lem:measurement_scale_comparison} and the last equality follows from $\bar r_{\str}(D, c_n) \asymp t_{D, n}^{\nu}$ by \Cref{lem:clean-crossover}. This proves the desired bound in both cases.

Recall that the residual of the proposed estimator decomposes as $I - G_n^*(S) = \lambda_n^q Q^{-q} + h(S)$. Combining the bounds from Steps 1 and 2 gives the following bound on its total bias:
\begin{equation*}
    \E B_X(f_n^*)
    \lesssim
    \E\|\Sigma^{1 / 2} \lambda_n^q Q^{-q} \beta\|^2
    +
    \E\|\Sigma^{1 / 2} h(S) \beta\|^2
    \lesssim
    \bar r_{\str}(D, c_n) + \bar r_{\per}(D, c_n, \theta).
\end{equation*}

\textbf{Step 3:} Variance of the proposed estimator.

We now show that
\begin{equation*}
    \E V_X(f_n^*)
    \lesssim
    \frac{N_D(\lambda_n)}{n}
    \lesssim
    \bar r_{\str}(D, c_n).
\end{equation*}
Since $\tau^2 = \sigma_0^2 + \Delta \lesssim 1$ under the fixed-instance assumptions, the variance bound in Step 3 of the proof of \Cref{thm:minimax_matching} applies without change. Therefore,
\begin{equation*}
    \E V_X(f_n^*)
    \lesssim
    \frac{N_D(\lambda_n)}{n}.
\end{equation*}

If $c_n \le t_{D, n}$, then $\lambda_n = A t_{D, n} \ge 2t_{D, n}$, and \Cref{lem:clean-crossover} gives
\begin{equation*}
    \frac{N_D(\lambda_n)}{n}
    \le
    \frac{N_D(2t_{D, n})}{n}
    =
    \eta_n
    \lesssim
    t_{D, n}^{\nu}
    \asymp
    \bar r_{\str}(D, c_n).
\end{equation*}
If $c_n > t_{D, n}$, then $\lambda_n = A c_n$. By monotonicity of $N_D$ and \Cref{lem:clean-crossover}, we have
\begin{equation*}
    \frac{N_D(\lambda_n)}{n}
    \le
    \frac{N_D(c_n)}{n}
    \lesssim
    \bar r_{\str}(D, c_n).
\end{equation*}

Combining the bounds on the total bias and variance from Steps 1--3 gives
\begin{equation*}
    R_n(f_n^*)
    \lesssim
    \bar r_{\str}(D, c_n) + \bar r_{\per}(D, c_n, \theta),
\end{equation*}
which proves the desired spectral upper bound.
\end{proof}

\subsection{Helper lemmas}

\begin{lemma}[Instance sum bounds]
\label{lem:instance-upper-sum-bounds}
For $\lambda > 0$, define
\begin{align*}
    S_q(\lambda)
    &:=
    \sum_i
    (c_n + d_i) \beta_i^2
    \Bigl(
        \frac{\lambda}{c_n + d_i + \lambda}
    \Bigr)^{2q},\\
    \widetilde S_1(\lambda)
    &:=
    \sum_i
    \frac{\lambda^2 \beta_i^2}{c_n + d_i + \lambda}.
\end{align*}
Under the fixed-instance assumptions, fix $q > \nu / 2$ and $A \ge 2$.
At $\lambda_n := A \max\{t_{D, n}, c_n\}$, we have
\begin{equation}
    \widetilde S_1(\lambda_n) \lesssim \lambda_n,
    \qquad
    \frac{c_n^2}{\lambda_n^2} \widetilde S_1(\lambda_n)
    \le \bar r_{\per}(D, c_n, \theta),
    \label{eq:instance-S1-bounds}
\end{equation}
and when $c_n > t_{D, n}$, we have $\widetilde S_1(\lambda_n) \lesssim \bar r_{\per}(D, c_n, \theta)$. Furthermore, the following bounds hold:
\begin{align}
    S_q(A t_{D, n})
    &\lesssim
    t_{D, n}^{\nu}
    \lesssim
    \bar r_{\str}(D, c_n),
    && c_n \le t_{D, n},
    \label{eq:instance-Sq-clean}\\
    S_q(A c_n)
    &\lesssim
    \bar r_{\per}(D, c_n, \theta),
    && c_n > 0.
    \label{eq:instance-Sq-floor}
\end{align}
Consequently, $S_q(\lambda_n) \lesssim \bar r_{\str}(D, c_n) + \bar r_{\per}(D, c_n, \theta)$.
\end{lemma}

\begin{proof}
Write $s_i := c_n + d_i$. In the eigenbasis of $D$, for $d_i > 0$, we have $\beta_i = d_i \theta_i / (c_n + d_i) = d_i \theta_i / s_i$, while $\beta_i = 0$ for $d_i = 0$. Since the attenuation map $(D + c_n I_p)^\dagger D$ is a contraction and the latent signal norm is uniformly bounded, we have $\|\beta\|_2 \le \|\theta\|_2 \lesssim 1$. Using $\lambda_n^2 / (c_n + d_i + \lambda_n) \le \lambda_n$, we obtain $\widetilde S_1(\lambda_n) \le \lambda_n\|\beta\|_2^2 \lesssim \lambda_n$. We also have
\begin{align*}
    \frac{c_n^2}{\lambda_n^2} \widetilde S_1(\lambda_n)
    &=
    c_n^2
    \sum_{i : d_i > 0}
    \frac{\beta_i^2}{c_n + d_i + \lambda_n}\\
    &\le
    c_n^2
    \sum_{i : d_i > 0}
    \frac{\beta_i^2}{c_n + d_i}
    =
    \bar r_{\per}(D, c_n, \theta),
\end{align*}
which proves \eqref{eq:instance-S1-bounds}. If $c_n > t_{D, n}$, then $\lambda_n = A c_n$, and hence $\widetilde S_1(\lambda_n) \le A^2 \bar r_{\per}(D, c_n, \theta)$.

We next prove \eqref{eq:instance-Sq-clean}. Suppose that $c_n \le t_{D, n}$, so that $\lambda_n = A t_{D, n}$. For every $d_i > 0$, we have $s_i \beta_i^2 = d_i^2 \theta_i^2 / s_i \le d_i \theta_i^2$ and $A t_{D, n} / (s_i + A t_{D, n}) \le A t_{D, n} / (d_i + t_{D, n})$. Hence
\begin{equation}
    S_q(A t_{D, n})
    \lesssim
    \sum_{d_i > 0}
    d_i \theta_i^2
    \Bigl(
        \frac{t_{D, n}}{d_i + t_{D, n}}
    \Bigr)^{2q}.
    \label{eq:instance-source-reduction}
\end{equation}
We show that
\begin{equation}
    \sum_{d_i > 0}
    d_i \theta_i^2
    \Bigl(
        \frac{t_{D, n}}{d_i + t_{D, n}}
    \Bigr)^{2q}
    \lesssim
    t_{D, n}^{\nu}.
    \label{eq:instance-source-sum}
\end{equation}
Set $m := N_D(t_{D, n})$ and $\kappa := 2q - \nu > 0$. For sufficiently large $n$, we have $t_{D, n} \le \min\{t_1, 1\}$. We consider three ranges of the latent eigenvalues.

First, for $d_i > t_1$, the uniform norm bound gives
\begin{equation*}
    \sum_{d_i > t_1}
    d_i \theta_i^2
    \Bigl(
        \frac{t_{D, n}}{d_i + t_{D, n}}
    \Bigr)^{2q}
    \lesssim
    t_{D, n}^{2q}\|\theta\|_2^2
    \lesssim
    t_{D, n}^{\nu}.
\end{equation*}

Next, for $t_{D, n} \le d_i \le t_1$, the upper bound in the two-sided source condition \eqref{eq:me_two_sided_source} gives $d_i \theta_i^2 \lesssim d_i^\nu / N_D(d_i)$. Hence
\begin{equation*}
    d_i \theta_i^2
    \Bigl(
        \frac{t_{D, n}}{d_i + t_{D, n}}
    \Bigr)^{2q}
    \lesssim
    t_{D, n}^{2q}
    \frac{d_i^{-\kappa}}{N_D(d_i)}.
\end{equation*}
By the scale regularity property \eqref{eq:scale_regularity}, $t_{D, n} m \lesssim d_i N_D(d_i)$, so $d_i^{-\kappa} \lesssim t_{D, n}^{-\kappa} m^{-\kappa} N_D(d_i)^\kappa$.
It follows that
\begin{equation*}
    d_i \theta_i^2
    \Bigl(
        \frac{t_{D, n}}{d_i + t_{D, n}}
    \Bigr)^{2q}
    \lesssim
    t_{D, n}^{\nu}
    m^{-\kappa} N_D(d_i)^{\kappa - 1}.
\end{equation*}
Since $i \le N_D(d_i) \le m$ on this range, we have
\begin{equation*}
    \sum_{t_{D, n} \le d_i \le t_1}
    N_D(d_i)^{\kappa - 1}
    \le
    \begin{cases}
        \displaystyle\sum_{i = 1}^m i^{\kappa - 1},
        & 0 < \kappa < 1,\\
        m^\kappa,
        & \kappa \ge 1,
    \end{cases}
    \lesssim m^\kappa.
\end{equation*}
Consequently,
\begin{equation*}
    \sum_{t_{D, n} \le d_i \le t_1}
    d_i \theta_i^2
    \Bigl(
        \frac{t_{D, n}}{d_i + t_{D, n}}
    \Bigr)^{2q}
    \lesssim
    t_{D, n}^{\nu}.
\end{equation*}

Finally, for $0 < d_i < t_{D, n}$, the scale regularity property \eqref{eq:scale_regularity} gives $d_i N_D(d_i) \lesssim t_{D, n} N_D(t_{D, n}) = t_{D, n} m$. Combining this with the upper bound in the two-sided source condition gives
\begin{equation*}
    d_i \theta_i^2
    \lesssim
    \frac{d_i^\nu}{N_D(d_i)}
    \lesssim
    t_{D, n}^{\nu} m^\nu N_D(d_i)^{-\nu - 1}.
\end{equation*}
Since $i > m$ and $N_D(d_i) \ge i$, we obtain
\begin{equation*}
    \sum_{0 < d_i < t_{D, n}}
    d_i \theta_i^2
    \lesssim
    t_{D, n}^{\nu} m^\nu
    \sum_{i > m} i^{-\nu - 1}
    \lesssim
    t_{D, n}^{\nu}.
\end{equation*}
Together with $t_{D, n} / (d_i + t_{D, n}) \le 1$, this bounds the contribution from $0 < d_i < t_{D, n}$ and completes the proof of \eqref{eq:instance-source-sum}.

Combining \eqref{eq:instance-source-reduction} and \eqref{eq:instance-source-sum} gives
\begin{equation*}
    S_q(A t_{D, n})
    \lesssim t_{D, n}^{\nu}
    \asymp \bar r_{\str}(D, c_n),
\end{equation*}
where the last relation follows from applying \Cref{lem:clean-crossover} to the singleton covariance class $\{D\}$ with auxiliary radius $R = 1$, since $c_n \le t_{D, n}$. This proves \eqref{eq:instance-Sq-clean}.

Finally, suppose $c_n > 0$ and set $\lambda = A c_n$. Since $q \ge 1$, we have
\begin{equation*}
    s_i
    \Bigl(
        \frac{A c_n}{s_i + A c_n}
    \Bigr)^{2q}
    \le
    s_i
    \Bigl(
        \frac{A c_n}{s_i + A c_n}
    \Bigr)^2
    \le
    \frac{A^2 c_n^2}{s_i}.
\end{equation*}
It follows that
\begin{equation*}
    S_q(A c_n)
    \le
    A^2 c_n^2
    \sum_i \frac{\beta_i^2}{c_n + d_i}
    =
    A^2 \bar r_{\per}(D, c_n, \theta),
\end{equation*}
which proves \eqref{eq:instance-Sq-floor}.
\end{proof}

\section{Proofs in \Cref{sec:comparison_optimality}}
\label{app:proof_covariance_corollaries}

Let $d_1 \ge \cdots \ge d_p \ge 0$ denote the eigenvalues of $D$ with corresponding orthonormal eigenvectors $v_1, \ldots, v_p$, and write $\theta_j := \langle\theta, v_j\rangle$ for the coordinates of the latent signal in this eigenbasis, $j \in [p]$. Throughout this section, we replace the crossover scales $t_n$ and $t_{D, n}$ by explicit sequences of the same asymptotic order, which preserves the optimal rates for a sufficiently large fixed $A$.

\subsection{Proof of \Cref{cor:polynomial-learning}}
\label{app:proof-polynomial-learning}
\begin{proof}[Proof of \Cref{cor:polynomial-learning}]
By \Cref{app:covariance_verification}, the following estimates hold uniformly over the polynomial covariance family:
\begin{equation*}
    N_D(t) \asymp \min\{p, t^{-1 / a}\},
    \quad
    t_n \asymp t_{D, n} \asymp n^{-a / (a \nu + 1)}.
\end{equation*}

\textbf{Part 1:} Minimax rate.

We first establish preliminary bounds on the noise functional that will be used frequently in this proof. Recall that
\begin{equation*}
    r_{\per}(D, c_n)
    =
    R^2 \max_{j : d_j > 0}
    \frac{c_n^2 d_j^{\nu + 1}}{(c_n + d_j)^3}.
\end{equation*}
For $1 \le \nu < 2$, we have
\begin{equation*}
    \frac{c_n^2 d_j^{\nu + 1}}{(c_n + d_j)^3}
    =
    \frac{c_n^2}{(c_n + d_j)^{2 - \nu}}
    \cdot
    \frac{d_j^{\nu + 1}}{(c_n + d_j)^{\nu + 1}}
    \le c_n^\nu,
\end{equation*}
and hence $r_{\per}(D, c_n) \lesssim c_n^\nu$. For $\nu \ge 2$, the bound $d_j \lesssim 1$ gives
\begin{equation*}
    \frac{c_n^2 d_j^{\nu + 1}}{(c_n + d_j)^3}
    \le
    c_n^2 d_j^{\nu - 2}
    \lesssim c_n^2.
\end{equation*}
For the reverse bound, evaluate the noise functional at $d_1$.
Since $d_1 \asymp 1$ and $c_n \to 0$, this gives $r_{\per}(D, c_n) \gtrsim c_n^2$ when $\nu \ge 2$.
Thus
\begin{equation}
    \label{eq:poly_noisy_upper}
    r_{\per}(D, c_n)
    \lesssim
    \begin{cases}
    c_n^\nu, & 1 \le \nu < 2,\\
    c_n^2, & \nu \ge 2,
    \end{cases}
\end{equation}
and $r_{\per}(D, c_n) \asymp c_n^2$ when $\nu \ge 2$.

\emph{Case 1: $c_n \le t_n$.} By \Cref{lem:clean-crossover} and the uniform equivalence $t_n \asymp t_{D, n}$, we have
\begin{equation*}
    r_{\str}(D, c_n)
    \asymp
    t_n^\nu \asymp n^{-a \nu / (a \nu + 1)}.
\end{equation*}
When $1 \le \nu < 2$, \eqref{eq:poly_noisy_upper} and $c_n \le t_n$ give $r_{\per}(D, c_n) \lesssim c_n^\nu \le t_n^\nu$. Hence the latent term determines the rate in this regime and we can write $\cR_n^\star (\mathcal D_{\pow}, c_n, \nu, R) \asymp n^{-\frac{a \nu}{a \nu + 1}} + c_n^{\nu}$.

When $\nu \ge 2$, we obtain from \eqref{eq:poly_noisy_upper}
\begin{equation*}
    r_{\str}(D, c_n)
    +
    r_{\per}(D, c_n)
    \asymp
    t_n^\nu + c_n^2.
\end{equation*}

\emph{Case 2: $c_n > t_n$.} Since $t_n \asymp n^{-a / (a \nu + 1)} \gg n^{-a} \asymp d_p$, we have $c_n \gg d_p \asymp p^{-a}$. Thus there exists an index $j_n \asymp c_n^{-1 / a}$ (for example, $j_n = \lceil c_n^{-1 / a} \rceil$) such that $d_{j_n} \asymp c_n$. For $1 \le \nu < 2$, evaluating the noise functional at this eigenvalue gives
\begin{equation*}
    r_{\per}(D, c_n)
    \gtrsim
    \frac{c_n^2 c_n^{\nu + 1}}{c_n^3}
    =
    c_n^\nu.
\end{equation*}
Together with \eqref{eq:poly_noisy_upper}, $r_{\per}(D, c_n) \asymp c_n^\nu$ when $1 \le \nu < 2$. Thus $r_{\per}(D, c_n) \asymp c_n^{\min(\nu, 2)}$. Moreover, the latent functional is always bounded by its value at $c_n = 0$, so
\begin{equation*}
    r_{\str}(D, c_n) \le r_{\str}(D, 0)
    \lesssim t_n^\nu
    \le c_n^{\min(\nu, 2)}
    \asymp r_{\per}(D, c_n),
\end{equation*}
for all sufficiently large $n$ because $c_n > t_n$ and $t_n \to 0$. Hence the noise term dominates the latent benchmark whenever $c_n > t_n$. The minimax rate is thus proved in both cases.

\textbf{Part 2:} Spectral instance rate.

Applying \Cref{lem:clean-crossover} to the fixed covariance $D$ with auxiliary radius $R = 1$ gives $\bar r_{\str}(D, c_n) \asymp t_{D, n}^\nu$ when $c_n \le t_{D, n}$.
Since the latent functional is nonincreasing in $c_n$, we have $\bar r_{\str}(D, c_n) \le \bar r_{\str}(D, 0) \asymp t_{D, n}^\nu$ for every $c_n \ge 0$.

Under the two-sided source condition $d_j \theta_j^2 \asymp \frac{d_j^\nu}{N_D(d_j)}$, since $d_j \asymp j^{-a}$ and $N_D(d_j) \asymp j$, we obtain $d_j \theta_j^2 \asymp j^{-(a \nu + 1)}$. It follows that
\begin{equation*}
    \bar r_{\per}(D, c_n, \theta)
    =
    c_n^2 \sum_{j = 1}^p
    \frac{d_j^2 \theta_j^2}{(c_n + d_j)^3}
    \asymp
    c_n^2 \sum_{j = 1}^p
    \frac{d_j^{\nu + 1}}
    {N_D(d_j) (c_n + d_j)^3}.
\end{equation*}

\emph{Case 1: $c_n \le t_{D, n}$.} We further distinguish two subcases depending on whether $c_n$ is above or below the smallest latent eigenvalue $d_p$.

\emph{Case 1a: $d_p \le c_n \le t_{D, n}$.} Let $m = N_D(c_n) \asymp c_n^{-1 / a}$. Splitting the sum at $m$ gives
\begin{equation*}
    \bar r_{\per}(D, c_n, \theta)
    \asymp
    c_n^2
    \sum_{j \le m}
    \frac{d_j^{\nu + 1}}
    {N_D(d_j) (c_n + d_j)^3}
    +
    c_n^2
    \sum_{j > m}
    \frac{d_j^{\nu + 1}}
    {N_D(d_j) (c_n + d_j)^3}.
\end{equation*}
For $j \le m$, we have $d_j \ge c_n$, so $c_n + d_j \asymp d_j$. Using $d_j \asymp j^{-a}$ and $N_D(d_j) \asymp j$ gives
\begin{equation*}
    c_n^2
    \frac{d_j^{\nu + 1}}
    {N_D(d_j) (c_n + d_j)^3}
    \asymp
    c_n^2 \frac{d_j^{\nu - 2}}{j}
    \asymp
    c_n^2 j^{a(2 - \nu) - 1}.
\end{equation*}
Hence
\begin{equation*}
    c_n^2 \sum_{j \le m} j^{a(2 - \nu) - 1}
    \asymp
    \begin{cases}
    c_n^2 m^{a(2 - \nu)}, & 1 < \nu < 2,\\
    c_n^2 \log m, & \nu = 2,\\
    c_n^2, & \nu > 2.
    \end{cases}
\end{equation*}
Since $m \asymp c_n^{-1 / a}$, we have $c_n^2 m^{a(2 - \nu)} \asymp c_n^\nu$ and $\log m \asymp \log(e / c_n)$. Therefore,
\begin{equation*}
    c_n^2
    \sum_{j \le m}
    \frac{d_j^{\nu + 1}}
    {N_D(d_j) (c_n + d_j)^3}
    \asymp
    \begin{cases}
    c_n^\nu, & 1 < \nu < 2,\\
    c_n^2 \log(e / c_n), & \nu = 2,\\
    c_n^2, & \nu > 2.
    \end{cases}
\end{equation*}

For $j > m$, we have $d_j \le c_n$, so $c_n + d_j \asymp c_n$. Thus
\begin{equation*}
    c_n^2
    \frac{d_j^{\nu + 1}}
    {N_D(d_j) (c_n + d_j)^3}
    \asymp
    \frac{1}{c_n} j^{-a(\nu + 1) - 1}.
\end{equation*}
An integral comparison gives
\begin{equation*}
    \frac{1}{c_n} \sum_{j > m} j^{-a(\nu + 1) - 1}
    \lesssim \frac{1}{c_n} m^{-a(\nu + 1)}
    \asymp c_n^\nu.
\end{equation*}
This is at most of the same order as the sum over the head indices when $1 < \nu < 2$, and is of smaller order when $\nu \geq 2$. Combining the two sums gives
\begin{equation}
    \label{eq:poly_instance_noise}
    \bar r_{\per}(D, c_n, \theta)
    \asymp
    \begin{cases}
    c_n^\nu, & 1 < \nu < 2,\\
    c_n^2 \log(e / c_n), & \nu = 2,\\
    c_n^2, & \nu > 2.
    \end{cases}
\end{equation}

\emph{Case 1b: $c_n < d_p$.} There are no indices with $d_j < c_n$. Hence the whole sum of the noise term is in the regime $c_n + d_j \asymp d_j$, and
\begin{equation*}
    \bar r_{\per}(D, c_n, \theta)
    \asymp
    c_n^2 \sum_{j = 1}^p j^{a(2 - \nu) - 1} \asymp
    \begin{cases}
    c_n^2 p^{a(2 - \nu)}, & 1 < \nu < 2,\\
    c_n^2 \log p, & \nu = 2,\\
    c_n^2, & \nu > 2
    \end{cases}
    \lesssim
    \begin{cases}
    c_n^\nu, & 1 < \nu < 2,\\
    c_n^2 \log(e / c_n), & \nu = 2,\\
    c_n^2, & \nu > 2,
    \end{cases}
\end{equation*}
because $c_n \le d_p \asymp p^{-a}$, where we interpret $c_n^2 \log(e / c_n)$ as zero when $c_n = 0$. Moreover, since $c_n \le d_p \ll t_{D, n}$, the RHS is negligible compared with the error-free rate $t_{D, n}^\nu$.

Combining the results of Cases 1a and 1b with $\bar r_{\str}(D, c_n) \asymp t_{D, n}^\nu$ gives
\begin{equation*}
    \bar r_{\str}(D, c_n)
    + \bar r_{\per}(D, c_n, \theta)
    \asymp
    t_{D, n}^\nu
    +
    \begin{cases}
    c_n^\nu, & 1 < \nu < 2,\\
    c_n^2 \log(e / c_n), & \nu = 2,\\
    c_n^2, & \nu > 2.
    \end{cases}
\end{equation*}

\emph{Case 2: $c_n > t_{D, n}$.} Since $t_{D, n} \gg d_p$, we have $d_p < c_n$. The calculation of the noise functional in Case 1a only requires $c_n \ge d_p$ and therefore also applies in this case, giving \eqref{eq:poly_instance_noise}. Moreover, $\bar r_{\str}(D, c_n) \lesssim t_{D, n}^\nu$ and the noise term dominates this benchmark since $c_n > t_{D, n}$.

Combining Cases 1 and 2, we therefore obtain
\begin{equation*}
    \bar r_{\str}(D, c_n)
    + \bar r_{\per}(D, c_n, \theta)
    \asymp
    t_{D, n}^\nu
    +
    \begin{cases}
    c_n^\nu, & 1 < \nu < 2,\\
    c_n^2 \log(e / c_n), & \nu = 2,\\
    c_n^2, & \nu > 2.
    \end{cases}
\end{equation*}
Substituting $t_{D, n} \asymp n^{-a / (a \nu + 1)}$ gives the claimed spectral instance rate.

\textbf{Part 3:} Tuning of the proposed estimator.

The two crossover scales satisfy
\begin{equation*}
    t_n \asymp t_{D, n}
    \asymp
    \Bigl(\frac{\sigma_0^2}{n}\Bigr)^{a / (a \nu + 1)}
\end{equation*}
up to fixed multiplicative constants. Since $R$ is fixed in the minimax formulation, its contribution can be absorbed into the constant $A$. Hence the thresholded iterated Tikhonov estimator with
\begin{equation*}
    \lambda_n
    =
    A \max\biggl\{
    \Bigl(\frac{\sigma_0^2}{n}\Bigr)^{a / (a \nu + 1)},
    c_n
    \biggr\}
\end{equation*}
attains both rates.
\end{proof}

\subsection{Proof of \Cref{cor:polynomial-total}}
\begin{proof}[Proof of \Cref{cor:polynomial-total}]
Recall that $\Delta = c_n \theta^\top D(D + c_n I_p)^\dagger \theta$. For each $D$ in the polynomial family, writing $\theta = D^{(\nu - 1) / 2} w$ with $\|w\|_2 \le R$ gives
\begin{equation*}
    \sup_{\theta \in \mathcal B_\nu(R, D)} \Delta
    =
    R^2 c_n \max_{j : d_j > 0}
    \frac{d_j^\nu}{d_j + c_n}
    \asymp c_n,
\end{equation*}
since $d_1 \asymp 1$ uniformly over this family and $c_n \to 0$.

Let $\Delta_n^\star = \sup_{D, \theta} \Delta$ over the admissible covariances and signals, and let $\mathcal T_n^\star$ denote the minimax excess risk relative to the clean oracle. By \eqref{eq:excess_risk_clean_oracle}, we have
\begin{equation*}
    \max\{\Delta_n^\star, \cR_n^\star\}
    \le \mathcal T_n^\star
    \le \Delta_n^\star + \cR_n^\star.
\end{equation*}
Since $\Delta_n^\star \asymp c_n$ and the noise contribution to $\cR_n^\star$ in \Cref{cor:polynomial-learning} is $O(c_n)$, we obtain
\begin{equation*}
    \mathcal T_n^\star
    \asymp n^{-a \nu / (a \nu + 1)} + c_n.
\end{equation*}

For a fixed two-sided source instance, the measurement loss satisfies
\begin{equation*}
    \Delta
    =
    c_n \sum_j \frac{d_j \theta_j^2}{d_j + c_n}
    \le c_n\|\theta\|_2^2
    \lesssim c_n.
\end{equation*}
On the other hand, since $d_1 \asymp 1$ and $N_D(d_1) \asymp 1$, the two-sided source condition \eqref{eq:me_two_sided_source} gives $\theta_1^2 \gtrsim 1$. The first term in the sum therefore gives $\Delta \gtrsim c_n$.

For this fixed instance, $\Delta$ is independent of the filter and can be taken outside the infimum. Thus, by \Cref{cor:polynomial-learning}, we obtain
\begin{equation*}
    \Delta + \cR_{\spec, n}^\star
    \asymp n^{-a \nu / (a \nu + 1)} + c_n.
\end{equation*}
The same estimator and tuning as in \Cref{cor:polynomial-learning} attain both rates, since the additional measurement loss is $O(c_n)$ in both formulations.
\end{proof}

\subsection{Proof of \Cref{prop:unthresholded_lower_bound}}

\begin{proof}[Proof of \Cref{prop:unthresholded_lower_bound}]
Fix any $D \in \mathcal D_{\pow}$ and write $\gamma := 2 \nu / (\nu + 2)$. We work in the population eigenbasis of $D$.

\emph{Case 1: $c_n^\gamma \le n^{-a \nu / (a \nu + 1)}$.} In this case, we have
\begin{equation*}
    c_n
    \le n^{-a(\nu + 2) / (2(a \nu + 1))}
    \ll n^{-a / (a \nu + 1)}
    \asymp t_{D, n}.
\end{equation*}
Applying \Cref{lem:clean-crossover} to the singleton covariance class $\{D\}$ with source radius $R$ (whose crossover scale is of order $t_{D, n}$ since $R$ is fixed) gives $r_{\str}(D, c_n) \asymp t_{D, n}^\nu \asymp n^{-a \nu / (a \nu + 1)}$ uniformly over the polynomial covariance family. By the fixed-covariance minimax lower bound in \Cref{prop:known_covariance_minimax}, we have
\begin{equation*}
    \inf_{\lambda > 0}
    \sup_{\theta \in \mathcal B_\nu(R, D),
    P_\varepsilon \in \mathcal E_n(\sigma_0^2)}
    R_n(\widehat\beta_{q, \lambda}; D, \theta, c_n)
    \gtrsim n^{-a \nu / (a \nu + 1)}
    \asymp n^{-a \nu / (a \nu + 1)} + c_n^\gamma.
\end{equation*}

\emph{Case 2: $c_n^\gamma > n^{-a \nu / (a \nu + 1)}$.} We establish the desired lower bound by separately lower bounding the variance and bias of the unthresholded iterated Tikhonov estimator.

Recall from \eqref{eq:clean_variance_lower_short} that
\begin{equation*}
    \E V_X(f_n)
    \ge \frac{\tau^2}{n} \sum_{j = 1}^p g_j^2,
    \qquad
    g_j := \E[e_j^\top G_n(S) e_j].
\end{equation*}
Applying the Cauchy--Schwarz inequality to the variance lower bound \eqref{eq:clean_variance_lower_short}, and using $\tau^2 \ge \sigma_0^2$, we obtain
\begin{equation*}
    \E V_X(f_n)
    \ge \frac{\sigma_0^2}{np}
    \bigl(\E\tr G_n(S)\bigr)^2.
\end{equation*}
For the unthresholded iterated Tikhonov estimator, $G_n(t) = H_{q, \lambda}(t) \ge t / (t + \lambda)$. Write $X = W \Sigma^{1 / 2}$, where $W$ has i.i.d.\ standard Gaussian entries, and let $K = W^\top W / n$. Since $\Sigma \succeq c_n I_p$, we have $X X^\top / n \succeq c_n W W^\top / n$. By eigenvalue monotonicity and the fact that $X X^\top / n$ and $S$ share the same nonzero eigenvalues, we have
\begin{equation*}
    \E\tr [G_n(S)]
    \ge
    \E\tr\bigl\{K(K + \lambda / c_n I_p)^{-1}\bigr\}.
\end{equation*}
Applying the Cauchy--Schwarz inequality to the eigenvalues of $K$ gives
\begin{equation*}
    \tr\bigl\{K(K + \lambda / c_n I_p)^{-1}\bigr\}
    \ge
    \frac{(\tr K)^2}
    {\tr K^2 + (\lambda / c_n) \tr K}.
\end{equation*}
Applying the Cauchy--Schwarz inequality again and using the Gaussian sample covariance moments $\E\tr[K] = p$ and $\E\tr[K^2] = p(1 + (p + 1) / n)$, we obtain
\begin{align*}
    \E\tr G_n(S)
    \ge
    \frac{(\E\tr K)^2}
    {\E\tr K^2 + (\lambda / c_n)\E\tr K}
    =
    \frac{p}{1 + (p + 1) / n + \lambda / c_n}
    \gtrsim
    \frac{p c_n}{c_n + \lambda}.
\end{align*}
Since $p \asymp n$, it follows that
\begin{equation}
    \E V_X(f_n)
    \gtrsim
    \Bigl(\frac{c_n}{c_n + \lambda}\Bigr)^2.
    \label{eq:it_variance_lower}
\end{equation}

Recall the bias lower bound in \eqref{eq:clean_bias_lower_short}:
\begin{equation*}
    \E B_X(f_n)
    \ge
    \sum_{j = 1}^p(c_n + d_j) \beta_j^2(1 - g_j)^2.
\end{equation*}
The residual function $r_\lambda(t) = (\lambda / (t + \lambda))^q$ is convex. Applying Jensen's inequality to the spectral decomposition of $S$ and then to the expectation, and using $\E(S) = \Sigma$, gives
\begin{equation*}
    1 - g_j
    = \E[e_j^\top r_\lambda(S) e_j]
    \ge
    \Bigl(\frac{\lambda}{c_n + d_j + \lambda}\Bigr)^q.
\end{equation*}
Maximizing the resulting bias lower bound over the source ball gives
\begin{equation}
    \sup_{\theta \in \mathcal B_\nu(R, D)}
    \E B_X(f_n)
    \ge
    R^2 \max_{j : d_j > 0}
    \frac{d_j^{\nu + 1}}{c_n + d_j}
    \Bigl(\frac{\lambda}{c_n + d_j + \lambda}\Bigr)^{2q}.
    \label{eq:it_bias_lower}
\end{equation}

Now we combine the bias and variance bounds. Let $\lambda_c := c_n^{2 / (\nu + 2)}$.

\emph{Case 2a: $\lambda \le \lambda_c$.} By \eqref{eq:it_variance_lower}, we have
\begin{equation*}
    \E V_X(f_n)
    \gtrsim
    \Bigl(\frac{c_n}{c_n + \lambda_c}\Bigr)^2
    \asymp c_n^\gamma.
\end{equation*}

\emph{Case 2b: $\lambda > \lambda_c$.} Since $c_n^\gamma > n^{-a \nu / (a \nu + 1)}$ and $c_n \to 0$, we have
\begin{equation*}
    d_p
    \ll n^{-a / (a \nu + 1)}
    < \lambda_c
    \ll d_1.
\end{equation*}
Since $d_j \asymp j^{-a}$ implies $d_j / d_{j + 1} \lesssim 1$, there exists an index $j$ such that $d_j \asymp \lambda_c$. Evaluating \eqref{eq:it_bias_lower} at this index and using $c_n \le \lambda_c < \lambda$ gives
\begin{equation*}
    \sup_{\theta \in \mathcal B_\nu(R, D)}
    \E B_X(f_n)
    \gtrsim \lambda_c^\nu = c_n^\gamma.
\end{equation*}

Combining Cases 2a and 2b, the following lower bound holds uniformly over $\lambda > 0$:
\begin{equation*}
    \sup_{\theta \in \mathcal B_\nu(R, D),
    \,P_\varepsilon \in \mathcal E_n(\sigma_0^2)}
    R_n(\widehat\beta_{q, \lambda}; D, \theta, c_n)
    \gtrsim c_n^\gamma.
\end{equation*}
Since $c_n^\gamma > n^{-a \nu / (a \nu + 1)}$, taking the infimum over $\lambda > 0$ gives
\begin{equation*}
    \inf_{\lambda > 0}
    \sup_{\theta \in \mathcal B_\nu(R, D),
    \,P_\varepsilon \in \mathcal E_n(\sigma_0^2)}
    R_n(\widehat\beta_{q, \lambda}; D, \theta, c_n)
    \gtrsim
    n^{-a \nu / (a \nu + 1)} + c_n^\gamma.
\end{equation*}
Together with Case 1, this completes the proof.
\end{proof}

\subsection{Proof of \Cref{cor:exponential-learning}}
\label{app:proof-exponential-learning}

\begin{proof}[Proof of \Cref{cor:exponential-learning}]
By \Cref{app:covariance_verification}, the following estimates hold uniformly over the exponential covariance family with $d_j \asymp e^{-\eta j}$:
\begin{equation*}
    N_D(t) \asymp \min\{p, \log(e / t)\},
    \qquad
    t_n \asymp t_{D, n}
    \asymp \biggl(\frac{\sigma_0^2 \log n}{n}\biggr)^{1 / \nu}.
\end{equation*}
Since $p \asymp n$, we have $d_p \asymp e^{-\eta p} \ll t_n \asymp t_{D, n}$.

\textbf{Part 1:} Minimax rate.

We first establish preliminary bounds on the noise functional that will be used frequently in this proof. Recall that
\begin{equation*}
    r_{\per}(D, c_n)
    =
    R^2 \max_{j : d_j > 0}
    \frac{c_n^2 d_j^{\nu + 1}}{(c_n + d_j)^3}.
\end{equation*}
As in the polynomial case in \Cref{app:proof-polynomial-learning}, using $d_j \lesssim 1$ yields
\begin{equation*}
    r_{\per}(D, c_n)
    \lesssim
    \begin{cases}
        c_n^\nu,&1 \le \nu < 2,\\
        c_n^2,&\nu \ge 2.
    \end{cases}
\end{equation*}
Moreover, since $d_1 \asymp 1$ and $c_n \to 0$, evaluating the noise functional at $d_1$ gives $r_{\per}(D, c_n) \asymp c_n^2$ for $\nu \ge 2$.

\emph{Case 1: $c_n \le t_n$.} By \Cref{lem:clean-crossover} and the uniform counting function estimate $N_D(t_n) / n \asymp t_n^\nu$, we have
\begin{equation*}
    r_{\str}(D, c_n)
    \asymp t_n^\nu
    \asymp \frac{\log n}{n}.
\end{equation*}
For $1 \le \nu < 2$, the noise term is at most of order $c_n^\nu \le t_n^\nu$. For $\nu \ge 2$, it is of order $c_n^2$. It follows that
\begin{equation*}
    r_{\str}(D, c_n) + r_{\per}(D, c_n)
    \asymp t_n^\nu + c_n^{\min\{\nu, 2\}}.
\end{equation*}

\emph{Case 2: $c_n > t_n$.} Since $t_n \gg d_p$, we have $c_n \gg d_p$. Taking
\begin{equation*}
    j_n = \Bigl\lceil\frac{1}{\eta}
    \log\frac{1}{c_n}\Bigr\rceil,
\end{equation*}
we obtain $j_n \le p$ for all sufficiently large $n$, and $d_{j_n} \asymp c_n$. For $1 \le \nu < 2$, evaluating the noise functional at this eigenvalue gives
\begin{equation*}
    r_{\per}(D, c_n)
    \gtrsim
    \frac{c_n^2 d_{j_n}^{\nu + 1}}
         {(c_n + d_{j_n})^3}
    \asymp c_n^\nu.
\end{equation*}
Together with the preliminary bounds, this gives $r_{\per}(D, c_n) \asymp c_n^{\min\{\nu, 2\}}$ for all $\nu \ge 1$. Moreover, by monotonicity of the latent functional in $c_n$, we have
\begin{equation*}
    r_{\str}(D, c_n)
    \le r_{\str}(D, 0)
    \lesssim t_n^\nu
    \le c_n^{\min\{\nu, 2\}}
    \asymp r_{\per}(D, c_n).
\end{equation*}
Hence the noise term dominates the latent benchmark whenever $c_n > t_n$.

Combining Cases 1 and 2 gives the claimed minimax rate:
\begin{equation*}
    \cR_n^\star(\mathcal D_{\exp}, c_n, \nu, R)
    \asymp
    \frac{\log n}{n} + c_n^{\min\{\nu, 2\}}.
\end{equation*}

\textbf{Part 2:} Spectral instance rate.

Applying \Cref{lem:clean-crossover} to the fixed covariance $D$ with auxiliary radius $R = 1$ gives $\bar r_{\str}(D, c_n) \asymp t_{D, n}^\nu$ when $c_n \le t_{D, n}$.
Since the latent functional is nonincreasing in $c_n$, we have $\bar r_{\str}(D, c_n) \le \bar r_{\str}(D, 0) \asymp t_{D, n}^\nu$ for every $c_n \ge 0$.

Under the two-sided source condition $d_j \theta_j^2 \asymp d_j^\nu / N_D(d_j)$, since $d_j \asymp e^{-\eta j}$ and $N_D(d_j) \asymp j$, we obtain $d_j \theta_j^2 \asymp e^{-\eta \nu j} / j$. It follows that
\begin{equation*}
    \bar r_{\per}(D, c_n, \theta)
    =
    c_n^2 \sum_{j = 1}^p
    \frac{d_j^2 \theta_j^2}{(c_n + d_j)^3}
    \asymp
    c_n^2 \sum_{j = 1}^p
    \frac{e^{-\eta(\nu + 1) j}}
         {j(c_n + d_j)^3}.
\end{equation*}

\emph{Case 1: $c_n \le t_{D, n}$.} We further distinguish two subcases depending on whether $c_n$ is above or below the smallest latent eigenvalue $d_p$.

\emph{Case 1a: $d_p \le c_n \le t_{D, n}$.} Let $m = N_D(c_n) \asymp \log(e / c_n)$. By the bounded ratios of successive exponential eigenvalues, we have $d_m \asymp c_n$. Splitting the sum at $m$ and using $c_n + d_j \asymp d_j$ for $j \le m$ and $c_n + d_j \asymp c_n$ for $j > m$ gives
\begin{equation*}
    \bar r_{\per}(D, c_n, \theta)
    \asymp
    c_n^2 \sum_{j \le m}
    \frac{e^{-\eta(\nu - 2) j}}{j}
    +
    \frac{1}{c_n} \sum_{j > m}
    \frac{e^{-\eta(\nu + 1) j}}{j}.
\end{equation*}
For the first sum, geometric series estimates give
\begin{equation*}
    c_n^2 \sum_{j \le m}
    \frac{e^{-\eta(\nu - 2) j}}{j}
    \asymp
    \begin{cases}
        c_n^2 e^{\eta(2 - \nu) m} / m,&1 < \nu < 2,\\
        c_n^2 \log m,&\nu = 2,\\
        c_n^2,&\nu > 2
    \end{cases}
    \asymp
    \begin{cases}
        \dfrac{c_n^\nu}{\log(e / c_n)},&1 < \nu < 2, \\[5pt]
        c_n^2 \log\log(e^e / c_n),&\nu = 2,\\
        c_n^2,&\nu > 2,
    \end{cases}
\end{equation*}
since $e^{-\eta m} \asymp c_n$ and $m \asymp \log(e / c_n)$. The second sum satisfies
\begin{equation*}
    \frac{1}{c_n} \sum_{j > m}
    \frac{e^{-\eta(\nu + 1) j}}{j}
    \lesssim
    \frac{e^{-\eta(\nu + 1) m}}{c_n m}
    \asymp
    \frac{c_n^\nu}{\log(e / c_n)},
\end{equation*}
which is at most of the same order as the first sum when $1 < \nu < 2$, and is of smaller order when $\nu \ge 2$. Combining the two contributions gives
\begin{equation}
    \label{eq:exp_instance_noise}
    \bar r_{\per}(D, c_n, \theta)
    \asymp
    \begin{cases}
        \dfrac{c_n^\nu}{\log(e / c_n)},&1 < \nu < 2, \\[5pt]
        c_n^2 \log\log(e^e / c_n),&\nu = 2,\\
        c_n^2,&\nu > 2.
    \end{cases}
\end{equation}

\emph{Case 1b: $c_n < d_p$.} There are no indices with $d_j < c_n$. Hence all indices satisfy $c_n + d_j \asymp d_j$, giving
\begin{equation*}
    \bar r_{\per}(D, c_n, \theta)
    \asymp
    c_n^2 \sum_{j = 1}^p
    \frac{e^{-\eta(\nu - 2) j}}{j}
    \asymp
    \begin{cases}
        c_n^2 d_p^{\nu - 2} / p,&1 < \nu < 2,\\
        c_n^2 \log p,&\nu = 2,\\
        c_n^2,&\nu > 2
    \end{cases}
    \lesssim
    \begin{cases}
        \dfrac{c_n^\nu}{\log(e / c_n)},&1 < \nu < 2, \\[5pt]
        c_n^2 \log\log(e^e / c_n),&\nu = 2,\\
        c_n^2,&\nu > 2.
    \end{cases}
\end{equation*}
For $1 < \nu < 2$, the last inequality follows from the fact that $x^{2 - \nu} \log(e / x)$ is increasing for sufficiently small $x > 0$, so that $c_n^{2 - \nu} \log(e / c_n) \le d_p^{2 - \nu} \log(e / d_p)$, together with $\log(e / d_p) \asymp p$. For $\nu = 2$, it follows directly from $c_n < d_p \asymp e^{-\eta p}$. Here and below, the logarithmic noise terms at $c_n = 0$ are interpreted as zero by continuity. Since $c_n < d_p \asymp e^{-\eta p}$ and $p \asymp n$, the RHS is negligible compared with the error-free rate $t_{D, n}^\nu \asymp \log n / n$.

Combining the results of Cases 1a and 1b with $\bar r_{\str}(D, c_n) \asymp t_{D, n}^\nu$ gives
\begin{equation*}
    \bar r_{\str}(D, c_n) + \bar r_{\per}(D, c_n, \theta)
    \asymp
    t_{D, n}^\nu +
    \begin{cases}
        \dfrac{c_n^\nu}{\log(e / c_n)},&1 < \nu < 2, \\[5pt]
        c_n^2 \log\log(e^e / c_n),&\nu = 2,\\
        c_n^2,&\nu > 2.
    \end{cases}
\end{equation*}

\emph{Case 2: $c_n > t_{D, n}$.} Since $t_{D, n} \gg d_p$, we have $d_p < c_n$. The calculation of the noise functional in Case 1a only requires $c_n \ge d_p$ and therefore also applies in this case, giving \eqref{eq:exp_instance_noise}.

Unlike the polynomial case, the matching lower bound for the latent functional continues to hold when $c_n > t_{D, n}$. Indeed, let $s_n = (c_n t_{D, n}^\nu)^{1 / (\nu + 1)}$. Since $t_{D, n} < c_n \lesssim 1$, we have $t_{D, n} < s_n \le c_n$, and hence
\begin{equation*}
    \frac{s_n^{\nu + 1}}{s_n + c_n}
    \asymp t_{D, n}^\nu.
\end{equation*}
Moreover, since $t_{D, n} < s_n \lesssim t_{D, n}^{\nu / (\nu + 1)}$, we have $\log(e / s_n) \asymp \log n$. Together with $p \asymp n$, this gives $N_D(s_n) \asymp \log n$. Evaluating the latent functional at $t = s_n$ therefore gives
\begin{equation*}
    \bar r_{\str}(D, c_n)
    \gtrsim
    \min\biggl\{
        \frac{s_n^{\nu + 1}}{s_n + c_n},
        \frac{\sigma_0^2 N_D(s_n)}{n}
    \biggr\}
    \asymp t_{D, n}^\nu.
\end{equation*}
Together with the preliminary upper bound $\bar r_{\str}(D, c_n) \lesssim t_{D, n}^\nu$, this yields $\bar r_{\str}(D, c_n) \asymp t_{D, n}^\nu$.

Combining Cases 1 and 2 and using $t_{D, n}^\nu \asymp \log n / n$, we therefore obtain
\begin{equation*}
    \bar r_{\str}(D, c_n) + \bar r_{\per}(D, c_n, \theta)
    \asymp
    \frac{\log n}{n}
    +
    \begin{cases}
        \dfrac{c_n^\nu}{\log(e / c_n)},&1 < \nu < 2, \\[5pt]
        c_n^2 \log\log(e^e / c_n),&\nu = 2,\\
        c_n^2,&\nu > 2.
    \end{cases}
\end{equation*}
This gives the claimed spectral instance rate.

\textbf{Part 3:} Tuning of the proposed estimator.

The two crossover scales satisfy $t_n \asymp t_{D, n} \asymp (\sigma_0^2 \log n / (\eta n))^{1 / \nu}$, since $R$ and $\eta$ are fixed. Hence the thresholded iterated Tikhonov estimator with
\begin{equation*}
    \lambda_n
    = A \max\biggl\{
        \Bigl(\frac{\sigma_0^2 \log n}{\eta n}\Bigr)^{1 / \nu},
        c_n
    \biggr\}
\end{equation*}
attains both rates for a sufficiently large fixed $A$.
\end{proof}

\subsection{Proof of \Cref{cor:gaussian-learning}}
\begin{proof}[Proof of \Cref{cor:gaussian-learning}]
By \Cref{app:covariance_verification}, the following estimates hold uniformly over the Gaussian decay covariance family with $d_j \asymp e^{-\eta j^2}$:
\begin{equation*}
    N_D(t) \asymp
    \min\bigl\{p, \sqrt{\log(e / t)}\bigr\},
    \qquad
    t_n^\nu \asymp t_{D, n}^\nu
    \asymp \frac{\sqrt{\log n}}{n},
\end{equation*}
where the counting function estimate holds for all sufficiently small $t > 0$. Since $p \asymp n$, we have $d_p \asymp e^{-\eta p^2} \ll t_n \asymp t_{D, n}$.

\textbf{Part 1:} Minimax rate.

We first consider the latent functional. By monotonicity in $c_n$, we have
\begin{equation*}
    r_{\str}(D, c_n)
    \le r_{\str}(D, 0)
    \lesssim t_n^\nu.
\end{equation*}

\emph{Case 1: $c_n \le t_n$.} By \Cref{lem:clean-crossover} and the uniform counting function estimate $N_D(t_n) / n \asymp t_n^\nu$, we have
\begin{equation*}
    r_{\str}(D, c_n)
    \asymp t_n^\nu
    \asymp \frac{\sqrt{\log n}}{n}.
\end{equation*}

\emph{Case 2: $c_n > t_n$.} As in the exponential decay case, the latent functional remains of the same order in this regime. Let $s_n = (c_n t_n^\nu)^{1 / (\nu + 1)}$. Since $t_n < c_n \lesssim 1$, we have $t_n < s_n \le c_n$, giving
\begin{equation*}
    \frac{s_n^{\nu + 1}}{s_n + c_n}
    \asymp t_n^\nu.
\end{equation*}
Moreover, since $t_n < s_n \lesssim t_n^{\nu / (\nu + 1)}$, we have $\log(e / s_n) \asymp \log n$ and hence $N_D(s_n) \asymp \sqrt{\log n}$. Evaluating the latent functional at $s_n$ gives
\begin{equation*}
    r_{\str}(D, c_n)
    \gtrsim
    \min\biggl\{
        \frac{R^2 s_n^{\nu + 1}}{s_n + c_n},
        \frac{\sigma_0^2 N_D(s_n)}{n}
    \biggr\}
    \asymp t_n^\nu.
\end{equation*}
Together with the upper bound, this shows that $r_{\str}(D, c_n) \asymp t_n^\nu$ also when $c_n > t_n$.

Combining the two cases, we obtain $ r_{\str}(D, c_n) \asymp \frac{\sqrt{\log n}}{n}$. We next consider the noise functional
\begin{equation*}
    r_{\per}(D, c_n)
    =
    R^2 \max_{j : d_j > 0}
    \frac{c_n^2 d_j^{\nu + 1}}{(c_n + d_j)^3}.
\end{equation*}
As in the polynomial and exponential decay cases,
\begin{equation*}
    r_{\per}(D, c_n)
    \lesssim
    \begin{cases}
        c_n^\nu,&1 \le \nu < 2,\\
        c_n^2,&\nu \ge 2.
    \end{cases}
\end{equation*}
For $1 \le \nu < 2$, evaluating the noise functional at the index $j_n$ satisfying $d_{j_n} \asymp c_n$ gives
\begin{equation*}
    r_{\per}(D, c_n)
    \gtrsim
    \frac{c_n^2 d_{j_n}^{\nu + 1}}
         {(c_n + d_{j_n})^3}
    \asymp c_n^\nu.
\end{equation*}
For $\nu \ge 2$, evaluating at $j = 1$, where $d_1 \asymp 1$, gives the matching lower bound of order $c_n^2$. Thus, under the alignment condition, we have
\begin{equation*}
    r_{\per}(D, c_n)
    \asymp c_n^{\min\{\nu, 2\}}.
\end{equation*}
When $c_n = 0$, the noise functional is zero.

Combining the latent and noise functionals and applying \Cref{thm:minimax_matching} gives the claimed minimax rate:
\begin{equation*}
    \cR_n^\star(\cD_{\gau}, c_n, \nu, R)
    \asymp
    \frac{\sqrt{\log n}}{n}
    + c_n^{\min\{\nu, 2\}}.
\end{equation*}

\textbf{Part 2:} Spectral instance rate.

The same argument for the latent functional in Part 1, applied to the singleton covariance class $\{D\}$ with auxiliary radius $R = 1$, gives
\begin{equation*}
    \bar r_{\str}(D, c_n)
    \asymp t_{D, n}^\nu
    \asymp \frac{\sqrt{\log n}}{n}.
\end{equation*}

Under the two-sided source condition, we have
\begin{equation*}
    \theta_j^2
    \asymp
    \frac{d_j^{\nu - 1}}{N_D(d_j)}
    \asymp
    \frac{d_j^{\nu - 1}}{j}.
\end{equation*}
Substituting this relation into the noise functional gives
\begin{equation*}
    \bar r_{\per}(D, c_n, \theta)
    \asymp
    c_n^2 \sum_{j = 1}^p
    \frac{d_j^{\nu + 1}}{j(c_n + d_j)^3}.
\end{equation*}

Suppose that $c_n > 0$. By the alignment condition, $c_n \asymp d_{j_n} \asymp e^{-\eta j_n^2}$, and hence $j_n \asymp \sqrt{\log(e / c_n)}$. For $j \le j_n$, we have $c_n + d_j \asymp d_j$, while for $j > j_n$, we have $c_n + d_j \asymp c_n$. Splitting the sum at $j_n$ therefore gives
\begin{equation*}
    \bar r_{\per}(D, c_n, \theta)
    \asymp
    c_n^2 \sum_{j \le j_n} \frac{d_j^{\nu - 2}}{j}
    +
    \frac{1}{c_n} \sum_{j > j_n} \frac{d_j^{\nu + 1}}{j}.
\end{equation*}

Using $d_j \asymp e^{-\eta j^2}$, the first sum is dominated by its last term when $1 < \nu < 2$, is harmonic when $\nu = 2$, and is uniformly summable when $\nu > 2$. Consequently,
\begin{equation*}
    c_n^2 \sum_{j \le j_n} \frac{d_j^{\nu - 2}}{j}
    \asymp
    \begin{cases}
        c_n^2 d_{j_n}^{\nu - 2} / j_n,&1 < \nu < 2, \\[5pt]
        c_n^2 \log(e j_n),&\nu = 2,\\
        c_n^2,&\nu > 2
    \end{cases}
    \asymp
    \begin{cases}
        \dfrac{c_n^\nu}{\sqrt{\log(e / c_n)}},
            &1 < \nu < 2, \\[6pt]
        c_n^2 \log\log(e^e / c_n),&\nu = 2,\\
        c_n^2,&\nu > 2.
    \end{cases}
\end{equation*}
For the second sum, geometric series estimates give
\begin{equation*}
    \frac{1}{c_n} \sum_{j > j_n} \frac{d_j^{\nu + 1}}{j}
    \lesssim
    \frac{d_{j_n}^{\nu + 1}}{c_n j_n}
    \asymp
    \frac{c_n^\nu}{\sqrt{\log(e / c_n)}}.
\end{equation*}
This is at most of the same order as the first contribution when $1 < \nu < 2$, and is of smaller order when $\nu \ge 2$.

Combining the two contributions gives
\begin{equation*}
    \bar r_{\per}(D, c_n, \theta)
    \asymp
    \begin{cases}
        \dfrac{c_n^\nu}{\sqrt{\log(e / c_n)}},
            &1 < \nu < 2, \\[6pt]
        c_n^2 \log\log(e^e / c_n),&\nu = 2,\\
        c_n^2,&\nu > 2.
    \end{cases}
\end{equation*}
When $c_n = 0$, the noise functional is zero, and the above expressions are interpreted by continuity.

Combining the latent and noise functionals and applying \Cref{thm:optimal_spectral_rate} gives the claimed spectral instance rate:
\begin{equation*}
    \cR_{\spec, n}^\star(D, \theta, c_n)
    \asymp
    \frac{\sqrt{\log n}}{n}
    +
    \begin{cases}
        \dfrac{c_n^\nu}{\sqrt{\log(e / c_n)}},
            &1 < \nu < 2, \\[6pt]
        c_n^2 \log\log(e^e / c_n),&\nu = 2,\\
        c_n^2,&\nu > 2.
    \end{cases}
\end{equation*}

\textbf{Part 3:} Tuning of the proposed estimator.

Since $t_n \asymp t_{D, n} \asymp (\sigma_0^2 \sqrt{\log n} / (\sqrt{\eta}\,n))^{1 / \nu}$, the thresholded iterated Tikhonov estimator with
\begin{equation*}
    \lambda_n
    =
    A \max\biggl\{
        \Bigl(\frac{\sigma_0^2 \sqrt{\log n}}{\sqrt{\eta} n}\Bigr)^{1 / \nu},
        c_n
    \biggr\}
\end{equation*}
attains both rates for a sufficiently large fixed $A$, as in Part 3 of \Cref{app:proof-exponential-learning}.
\end{proof}

\subsection{Proof of \Cref{cor:finite-rank-learning}}

\begin{proof}[Proof of \Cref{cor:finite-rank-learning}]
The uniformly bounded rank assumption gives $1 \le r(D) \le \bar r_n \le r_{\max} < \infty$. Since $d_j \asymp 1$ for $1 \le j \le r(D)$, the counting function satisfies $N_D(t) = r(D)$ for all sufficiently small $t > 0$. The crossover scales therefore satisfy
\begin{equation*}
    t_n^\nu \asymp \frac{\sigma_0^2 \bar r_n}{n},
    \qquad
    t_{D, n}^\nu \asymp \frac{\sigma_0^2 r(D)}{n}.
\end{equation*}
Evaluating the latent functionals at a sufficiently small fixed $t > 0$ gives the lower bounds, while $N_D(t) \le r(D)$ gives the upper bounds. Hence $r_{\str}(D, c_n) \asymp \bar r_{\str}(D, c_n) \asymp r(D) / n$.

For the minimax noise functional, since $d_j \asymp 1$ for $1 \le j \le r(D)$ and $c_n \to 0$, we obtain
\begin{equation*}
    r_{\per}(D, c_n)
    = R^2 \max_{j : d_j > 0}
    \frac{c_n^2 d_j^{\nu + 1}}{(c_n + d_j)^3}
    \asymp c_n^2.
\end{equation*}

For a fixed admissible instance, the noise functional satisfies
\begin{equation*}
    \bar r_{\per}(D, c_n, \theta)
    = c_n^2 \sum_{j \le r(D)}
    \frac{d_j^2 \theta_j^2}{(c_n + d_j)^3}
    \asymp c_n^2 \sum_{j \le r(D)} \theta_j^2.
\end{equation*}
By the two-sided source condition and $d_j \asymp 1$, we have
\begin{equation*}
    \sum_{j \le r(D)} \theta_j^2
    \asymp
    \sum_{j \le r(D)}
    \frac{d_j^{\nu - 1}}{N_D(d_j)}
    \asymp
    \sum_{j \le r(D)} \frac{1}{N_D(d_j)}.
\end{equation*}
Since $1 \le N_D(d_j) \le r(D) \le r_{\max}$, the last sum lies between $1$ and $r_{\max}$.
Thus $\bar r_{\per}(D, c_n, \theta) \asymp c_n^2$.
Any component of $\theta$ in $\ker(D)$ does not contribute to these functionals or to the prediction risk.

Combining the latent and noise functionals and applying \Cref{thm:minimax_matching,thm:optimal_spectral_rate} gives both rates. The stated tuning parameters follow from the corresponding crossover scales.
\end{proof}

\section{Minimax rate with fixed covariance}
\label{app:known_covariance}

We now consider the minimax problem with a fixed latent covariance $D$, where the estimator is allowed to depend on both $D$ and $c_n$. This setting is closely related to the minimax framework of \citet{pathak2024noisy} for random linear observations under elliptical constraints with fixed geometries. To see this connection, suppose that $D$ is positive definite. The source ball constraint on $\theta$ then becomes the following ellipsoidal constraint:
\begin{equation*}
    \beta^\top \Sigma^2 D^{-(\nu + 1)} \beta
    \leq R^2.
\end{equation*}
Thus, in the notation of \cite{pathak2024noisy}, our observed regression model corresponds to the random observation operator $T_\xi = X$, the loss matrix $K_e = \Sigma$, the constraint matrix $K_c = D^{\nu + 1} \Sigma^{-2}$, and the constraint radius $\varrho = R$. 


For positive definite $D$, the resulting fixed-covariance minimax rate agrees, up to constant factors, with the rate obtained by specializing their framework to our setting. We provide a direct proof that also covers singular $D$.

\begin{proposition}[Minimax rate for a fixed covariance]
\label{prop:known_covariance_minimax}
Fix $\nu \geq 1$ and $R > 0$. For every $D \in \mathcal D_0$ and $c_n \geq 0$, the fixed-covariance minimax risk satisfies
\begin{equation*}
    \inf_{\widehat\beta}
    \sup_{\substack{
        \theta \in \mathcal B_\nu(R, D),\\
        P_\varepsilon \in \mathcal E_n(\sigma_0^2)}}
    R_n(\widehat\beta; D, \theta, c_n)
    \asymp r_{\str}(D, c_n),
\end{equation*}
where the infimum is taken over all measurable estimators that are allowed to depend on $D$ and $c_n$.
\end{proposition}

We note that although the latent functional is the same in both the fixed-covariance and varying-covariance settings, the fixed-covariance minimax characterization does not require \Cref{ass:latent_complexity,ass:effective_dimension}, since the estimator can directly exploit the population eigendirections without having to learn the covariance geometry from the data.

\begin{proof}[Proof of \Cref{prop:known_covariance_minimax}]
The lower bound follows from the proof of \Cref{prop:general_minimax_clean}, since all hypotheses in the testing construction share the same covariance $D$ and measurement error level $c_n$. The construction only uses eigendirections with $d_j \geq t > 0$ (hence those $d_j = 0$ does not change the construction). Thus, the exact same lower bound applies to singular $D$ and arbitrary $c_n \geq 0$.

For the upper bound, we divide the proof into three steps.

\textbf{Step 1:} Reduction to a whitened regression model.

We whiten the design on the range of $D$. Let $m = \operatorname{rank}(D)$, $V_+= (v_1, \ldots, v_m) \in \RR^{p \times m}$, and
\begin{equation*}
    \Sigma_+
    := V_+^\top \Sigma V_+
    = \diag(d_1 + c_n, \ldots, d_m + c_n) \in \RR^{m \times m}.
\end{equation*}
By \eqref{eq:me_predictive_coefficient}, we have $\beta = V_+V_+^\top \beta$. Since $\Sigma_+$ is positive definite even when $c_n = 0$, we can define
\begin{equation*}
    W := X V_+\Sigma_+^{-1 / 2} \in \RR^{n \times m},
    \qquad
    b := \Sigma_+^{1 / 2} V_+^\top \beta \in \RR^{m}.
\end{equation*}
Then the observed regression model becomes
\begin{equation*}
    y = Wb + \xi,
    \qquad
    \E[\xi \mid W] = 0,
    \qquad
    \operatorname{Cov}(\xi \mid W) = \tau^2 I_n,
\end{equation*}
where the rows of $W$ are independent $\mathcal N(0, I_m)$ vectors. Indeed, $Wb = X \beta$, and the conditional moments follow from \eqref{eq:me_observed_regression} by iterated expectation.

For any estimator $\widehat b$ of $b$, define $\widehat\beta = V_+\Sigma_+^{-1 / 2} \widehat b$. The prediction loss in the original model can be expressed as the Euclidean loss in the whitened model:
\begin{equation*}
    \|\widehat\beta - \beta\|_\Sigma^2
    =
    \|\Sigma^{1 / 2}(\widehat\beta - \beta)\|_2^2
    =
    \|\widehat b - b\|_2^2.
\end{equation*}

Under the source ball condition \eqref{eq:latent_source_ball}, we can write $\theta = D^{(\nu - 1) / 2} w$ with $\|w\|_2 \leq R$. By \eqref{eq:me_predictive_coefficient}, for $j \in [m]$, we have that
\begin{equation*}
    b_j
    =
    \sqrt{d_j + c_n}\,\langle\beta, v_j\rangle
    =
    \sqrt{k_j}\,\langle w, v_j\rangle,
    \qquad
    k_j := \frac{d_j^{\nu + 1}}{d_j + c_n}.
\end{equation*}
Thus, the source ball for $\theta$ induces the following ellipsoid for $b$:
\begin{equation*}
    \biggl\{
        b \in \mathbb R^m :
        \sum_{j = 1}^m \frac{b_j^2}{k_j} \leq R^2
    \biggr\}.
\end{equation*}

\textbf{Step 2:} Construction of the estimator.

Since the whitened design has identity covariance, $n^{-1} W^\top y$ is an unbiased estimator of $b$, with estimation error of order $1 / n$ per coordinate, as shown below. On the other hand, the maximum squared signal magnitude along coordinate $j$ over the ellipsoid is $R^2 k_j$. This suggests a spectral cutoff estimator that retains the coordinates with sufficiently large $k_j$. We choose the cutoff so that both the approximation error from the discarded coordinates and the estimation error from the retained coordinates are of order at most $r_{\str}(D, c_n)$.

Write $r := r_{\str}(D, c_n)$ for brevity. Recall from \eqref{eq:r_clean_noisy_def} that
\begin{equation*}
    r
    =
    \sup_{t > 0}
    \min\biggl\{
        R^2 \frac{t^{\nu + 1}}{t + c_n},
        \frac{\sigma_0^2 N_D(t)}{n}
    \biggr\}.
\end{equation*}

We retain coordinate $j$ if the maximum of $b_j^2$ over the ellipsoid exceeds $r$. Specifically, define
\begin{equation*}
    T := \{j \in [m] : R^2 k_j > r\}.
\end{equation*}
Using the identity $\E[W_{ij} y_i] = b_j$, we construct the estimator
\begin{equation*}
    \widehat b_j
    =
    \ind\{j \in T\}
    \frac{1}{n} \sum_{i = 1}^n W_{ij} y_i,
    \qquad j \in [m].
\end{equation*}
The squared error decomposes as
\begin{equation}
    \E\|\widehat b - b\|_2^2
    = \sum_{j \notin T} b_j^2
    + \sum_{j \in T}
        \E(\widehat b_j - b_j)^2    \label{eq:known_covariance_error_decomposition}
\end{equation}

By the definition of $T$, we have $k_j \leq r / R^2$ for every $j \notin T$. Hence, we have the target upper bound for those not in $T$,
\begin{equation*}
    \sum_{j \notin T} b_j^2
    =
    \sum_{j \notin T} k_j \langle w, v_j\rangle^2
    \leq
    \frac{r}{R^2}\|w\|_2^2
    \leq r.
\end{equation*}

Next, we bound the number of retained coordinates. If $T = \varnothing$, the bound is immediate. Otherwise, let $t_T := \min_{j \in T} d_j$. By the definition of $T$, we have $R^2 t_T^{\nu + 1} / (t_T + c_n) > r$. On the other hand, evaluating the latent functional at $t = t_T$ gives
\begin{equation*}
    \min\biggl\{
        R^2 \frac{t_T^{\nu + 1}}{t_T + c_n},
        \frac{\sigma_0^2 N_D(t_T)}{n}
    \biggr\}
    \leq r.
\end{equation*}
Since the first term in the minimum is strictly larger than $r$, we necessarily have $\sigma_0^2 N_D(t_T) / n \leq r$. By construction, every retained coordinate satisfies $d_j \geq t_T$, so $|T|\leq N_D(t_T)$. Therefore,
\begin{equation}
    \frac{\sigma_0^2|T|}{n} \leq r.
    \label{eq:known_covariance_dimension_bound}
\end{equation}

\textbf{Step 3:} Control of estimation error.

We now bound the estimation error over the retained coordinates $j \in T$. Substituting $y = Wb + \xi$ into the estimator, we have
\begin{equation*}
    \widehat b_j - b_j
    =
    \biggl(\frac{1}{n} W_{\cdot j}^\top Wb - b_j\biggr)
    +
    \frac{1}{n} W_{\cdot j}^\top \xi,
\end{equation*}
where $W_{\cdot j}$ denotes the $j$th column of $W$. Thus, note that $\E[\xi \mid W] = 0$,
\begin{equation*}
    \E(\widehat b_j - b_j)^2
    =
    \E\biggl(
        \frac{1}{n} W_{\cdot j}^\top Wb - b_j
    \biggr)^2
    +
    \frac{1}{n^2} \E(W_{\cdot j}^\top \xi)^2.
\end{equation*}

For the response noise contribution, using $\operatorname{Cov}(\xi \mid W) = \tau^2 I_n$ and $\E\|W_{\cdot j}\|_2^2 = n$, we obtain
\begin{equation*}
    \frac{1}{n^2} \E(W_{\cdot j}^\top \xi)^2
    =
    \frac{\tau^2}{n^2} \E\|W_{\cdot j}\|_2^2
    =
    \frac{\tau^2}{n}.
\end{equation*}

For the design contribution, recall that the rows of $W$ are independent standard Gaussian vectors and $\E[W_{ij} W_{i \cdot} b] = b_j$. Hence,
\begin{align*}
    \E\biggl(
        \frac{1}{n} W_{\cdot j}^\top Wb - b_j
    \biggr)^2
    =
    \operatorname{Var}\biggl(
        \frac{1}{n} \sum_{i = 1}^n W_{ij} W_{i \cdot} b
    \biggr)
    =
    \frac{1}{n}
    \operatorname{Var}(W_{ij} W_{i \cdot} b).
\end{align*}
Using the Gaussian fourth-order identity in the proof of \Cref{lem:gaussian_fourth_compute} with $B = I_m$ and $K = b b^\top$, we obtain
\begin{equation*}
    \E[W_{i \cdot}^\top W_{i \cdot}
        b b^\top W_{i \cdot}^\top W_{i \cdot}]
    =
    \|b\|_2^2 I_m + 2b b^\top.
\end{equation*}
Taking the $j$th diagonal entry gives $\E[W_{ij}^2(W_{i \cdot} b)^2] = \|b\|_2^2 + 2b_j^2$. Since $\E[W_{ij} W_{i \cdot} b] = b_j$, it follows that
\begin{equation*}
    \operatorname{Var}(W_{ij} W_{i \cdot} b)
    =
    \|b\|_2^2 + b_j^2.
\end{equation*}

Combining the design and response noise contributions, we obtain
\begin{equation*}
    \E(\widehat b_j - b_j)^2
    =
    \frac{\|b\|_2^2 + b_j^2 + \tau^2}{n}.
\end{equation*}
To bound the numerator uniformly over the source ball, recall that
\begin{align*}
    \|b\|_2^2 + \tau^2
    =
    \beta^\top \Sigma \beta + \sigma_0^2 + \Delta
    =
    \theta^\top D \theta + \sigma_0^2
    \leq R^2 \bar d^\nu + \sigma_0^2,
\end{align*}
where the last inequality follows from the source ball condition and the bounded operator norm of $D$. Since $b_j^2 \leq \|b\|_2^2$, each retained coordinate contributes at most $O(1 / n)$ to the estimation error. Summing over all retained coordinates gives
\begin{equation*}
    \sum_{j \in T} \E(\widehat b_j - b_j)^2
    \lesssim
    \frac{|T|}{n}
    \lesssim r,
\end{equation*}
where the last inequality follows from the bound on the number of retained coordinates in \eqref{eq:known_covariance_dimension_bound}.

Finally, combining the approximation and estimation error bounds in \eqref{eq:known_covariance_error_decomposition} gives
\begin{equation*}
    \E\|\widehat\beta - \beta\|_\Sigma^2
    =
    \E\|\widehat b - b\|_2^2
    \lesssim r_{\str}(D, c_n).
\end{equation*}
Since all bounds are uniform over the source ball and the admissible response noise laws, this proves the desired upper bound and completes the proof.
\end{proof}

\end{document}